%% file: main.tex
\documentclass[12pt]{amsart}

\title{A duality theorem for infinite tree-width}
\author{Nathan Bowler}
\author{Nicola Lorenz}
\author{Max Pitz}
\author{Jacob Stegemann}

\address{Universit\"at Hamburg, Department of Mathematics, Bundesstrasse 55 (Geomatikum), 20146 Hamburg, Germany}
\email{\{nathan.bowler, nicola.lorenz, max.pitz, jacob.stegemann\}@uni-hamburg.de}

\date{}



\usepackage{amsmath,amssymb,amsthm}
\usepackage{mathtools}
\usepackage{comment}
\input{tikzstyle}

\usepackage{float} % for H

\usepackage{xcolor}
\usepackage[unicode]{hyperref}
\usepackage[capitalise, nameinlink]{cleveref}
\hypersetup{
    colorlinks,
    linkcolor={red!60!black},
    citecolor={green!60!black},
    urlcolor={blue!60!black},
}
\usepackage[abbrev, msc-links]{amsrefs}

\usepackage[utf8]{inputenc}
\usepackage[T1]{fontenc}
\usepackage{lmodern}
\usepackage[babel]{microtype}
\usepackage[english]{babel}

\usepackage{geometry}
\usepackage{enumitem}

\let\polishlcross=\l
\def\l{\ifmmode\ell\else\polishlcross\fi}

\let\emptyset=\varnothing

\let\theta=\vartheta
\let\rho=\varrho
\let\phi=\varphi

\def\NN{\mathbb N}

\def\cB{{\mathcal B}}
\def\cC{{\mathcal C}}

\def\cP{{\mathcal P}}

\def\cV{{\mathcal V}}
\def\cW{{\mathcal W}}
\def\cX{{\mathcal X}}

\newcommand{\Set}[1]{{\left\lbrace {#1} \right\rbrace}}
\newcommand{\set}[2]{{\Set{{#1} \colon {#2}}}}
\newcommand{\then}{\ \Rightarrow \ }

\def\upcl#1{\lfloor{#1}\rfloor}
\def\downcl#1{\lceil{#1}\rceil}

\DeclareFontFamily{U}  {MnSymbolC}{}
\DeclareSymbolFont{MnSyC}         {U}  {MnSymbolC}{m}{n}
\DeclareFontShape{U}{MnSymbolC}{m}{n}{
    <-6>  MnSymbolC5
   <6-7>  MnSymbolC6
   <7-8>  MnSymbolC7
   <8-9>  MnSymbolC8
   <9-10> MnSymbolC9
  <10-12> MnSymbolC10
  <12->   MnSymbolC12}{}
\DeclareMathSymbol{\powerset}{\mathord}{MnSyC}{180}

\theoremstyle{plain}
\newtheorem{thm}{Theorem}[section]
\newtheorem{clm}{Claim}
\newtheorem{prop}[thm]{Proposition}
\newtheorem{cor}[thm]{Corollary}
\newtheorem{lemma}[thm]{Lemma}
\newtheorem{exmp}[thm]{Example}
\theoremstyle{definition}
\newtheorem{rem}[thm]{Remark}
\newtheorem{defn}[thm]{Definition}

\newenvironment{proofofclaim}[1][Proof of claim]
    {\pushQED{\qed}\noindent\textit{#1.}\hspace\labelsep\ignorespaces}
    {\popQED\par\medskip}

\usepackage{etoolbox}
\AtBeginEnvironment{proof}{\setcounter{clm}{0}}

\DeclareMathOperator{\cf}{cf}
\DeclareMathOperator{\tw}{tw}
\DeclareMathOperator{\height}{ht} % height in tree

\begin{document}

\begin{abstract}
    We investigate how the known characterisation of graphs of tree-width $\leq \aleph_0$ extends to larger infinite cardinals $\tau$ that are regular.
    For these cases, we introduce explicit $\tau$-obstructions and show, assuming GCH, that a graph has tree-width $\leq \tau$ exactly when it is $\tau$-unobstructed, that is, when it contains none of these obstructions as minors.

    One implication, that every $\tau$-unobstructed graph has tree-width $\leq \tau$, holds in ZFC, and the converse holds if and only if $\tau^{\aleph_0} = \tau$.
\end{abstract}

\maketitle

\section{Introduction}

\noindent
The \textbf{width} of a tree-decomposition is the minimal cardinal $\tau$ such that all its bags have size $< \tau$, and the \textbf{tree-width} $\boldsymbol{\tw(G)}$ of a graph $G$ is the minimal width of a tree-decomposition of $G$.\footnote{
This notion of tree-width for infinite $\tau$ is chosen as to distinguish between graphs of tree-width $\aleph_0$ (graphs with a tree-decomposition into finite bags) and graphs of tree-width $\aleph_1$ (graphs with a tree-decomposition into countable bags, but not into finite bags).
However, under this convention, a tree has tree-width~3, whereas the usual definition of tree-width for finite graphs is normalised so that trees have tree-width 1.}
Since the property of having tree-width $ \leq \tau$ is closed under taking minors (\cref{lem:tw-minor-monotone}), it seems reasonable to search for the forbidden minors witnessing that a graph has tree-width $> \tau$.

As an example of what we are aspiring to, consider first the following results that describe the forbidden minors for having a \textbf{rayless} tree-decomposition\footnote{A rayless tree-decomposition $(T, \cV)$ is a tree-decomposition in which the decomposition tree is rayless.} of width $\leq \tau$.

\begin{itemize}
    \item \emph{A graph $G$ has a rayless tree-decomposition of width $\leq \aleph_0$ if and only if $G$ contains  no ray} (Halin 1966 \cite{halin1966graphen}, Jung 1969 \cite{jung1969wurzelbaume}).
    \item \emph{For $\tau > \aleph_0$, a graph $G$ has a rayless tree-decomposition of width $\leq \tau$ if and only if $G$ contains no $T_\tau$-minor, where $T_\tau$ is the $\tau$-regular tree} (Seymour \& Thomas 1993 \cite{seymour1993excluding}).
\end{itemize}

However, when allowing tree-decompositions whose decomposition trees contain rays, then already characterising the graphs that admit a tree-decomposition into finite bags is substantially more difficult.
For $\tau = \aleph_0$, this problem is related to the colouring number of infinite graphs.
Recall that a graph $G$ has \textbf{colouring number $\boldsymbol{\mu}$} if there is a well-order $\leq^*$ on $V(G)$ such that every vertex of $G$ has $< \mu$ neighbours preceding it in $\leq^*$ and $\mu$ is minimal with this property.

It is not hard to see that (every minor of) a graph of tree-width $\leq \tau$ has colouring number~${\leq \tau}$.
For $\tau = \aleph_0$, combining results of the recent literature yields the following converse:

\noindent
\emph{For a connected graph $G$, the following assertions are equivalent.
\begin{enumerate}[label=(\roman*)]
    \item $\tw(G) \leq \aleph_0$;
    \item $G$ has a normal spanning tree;
    \item all minors of $G$ have colouring number $\leq \aleph_0$;
    \item $G$ contains no $\aleph_0$-barricade and no $\aleph_0$-ladder as a minor.
\end{enumerate}
}
Here, for an infinite cardinal $\mu$, a \textbf{$\boldsymbol{\mu}$-barricade} is a bipartite graph with sides $A$ and $B$ where $|A| < |B|$ and every vertex of $B$ has at least $\mu$ neighbours in $A$.
A \textbf{$\boldsymbol{\mu}$-ladder} is a graph on a regular cardinal $\kappa > \mu$ in which the vertices $s$ whose neighbours before $s$ are cofinal in $s$ and at least $\mu$ in number form a stationary subset of~$\kappa$.
The equivalence of (i) and (ii) is easy and observed in \cite[Theorem~2.2]{albrechtsen2024linked}.
The equivalence of (ii) and (iii) is due to Pitz \cite{pitz2021proof}.
The equivalence of (iii) and (iv) follows from the characterisation of Bowler, Carmesin, Komj\'ath and Reiher, who showed that a graph has colouring number $\leq \mu$ if and only if it contains neither a $\mu$-barricade nor a $\mu$-ladder as a subgraph \cite{bowler2015colouring}.\footnote{Bowler, Carmesin, Komj\'ath and Reiher ask of a $\mu$-ladder only for at least $\mu$ neighbours before $s$, not for cofinally many.
Their characterisation holds for our ladders as well: ours are among theirs, and their obstructions of type~II have cofinally many neighbours before $s$, so are ladders in our sense.}
For additional background on tree-decomposition of infinite graphs and a textbook account of the equivalences above see \cite{pitzbook}.

Does this characterisation generalise to tree-width $\leq \tau$ for larger cardinals $\tau > \aleph_0$?
One might hope that a graph has tree-width $\leq \tau$ if and only if all its minors have colouring number $\leq \tau$, and hence that the $\tau$-barricades and $\tau$-ladders are the forbidden minors for tree-width at most~$\tau$.
But this fails already for the complete graph $K_\tau$ when $\cf(\tau) > \omega$: like every graph of size $\tau$, all its minors have colouring number $\leq \tau$, yet $\tw(K_\tau) = \tau^+$ by \cref{exmp:complete}.
In fact, this gap between tree-width and colouring number can be made arbitrarily large: the graphs of K{\v r}{\'i}{\v z} and Thomas \cite[Section~4]{krizthomas1990} have arbitrarily large prescribed tree-width but no $K_{\omega_1}$ minor, so all their minors have colouring number $\leq \aleph_1$ by a result of Halin \cite{halin1967unterteilungen}.

So forbidding the $\tau$-barricades and $\tau$-ladders does not suffice to bound the tree-width of a graph to $\leq \tau$, and it is natural to determine which barricades and ladders, of any parameter, have tree-width $> \tau$.
A ladder on vertex set $\kappa$ has tree-width $\kappa^+$, whatever its parameter $\mu$ (see the proof of \cref{prop:typeII}), so for ladders, the size determines the tree-width.
For barricades, $|A| \geq \tau$ is necessary but not sufficient: the disjoint union of $\tau$ copies of $K_{\aleph_0, \tau^+}$ is an $\aleph_0$-barricade with $|A| = \tau$ in which every vertex of $A$ has $\tau^+$ neighbours, and yet it decomposes into countable bags.
In this example, the vertices in $B$ share their neighbourhoods, and the economical way
to forbid this is to consider barricades in which no two $B$-vertices share the same neighbourhood.

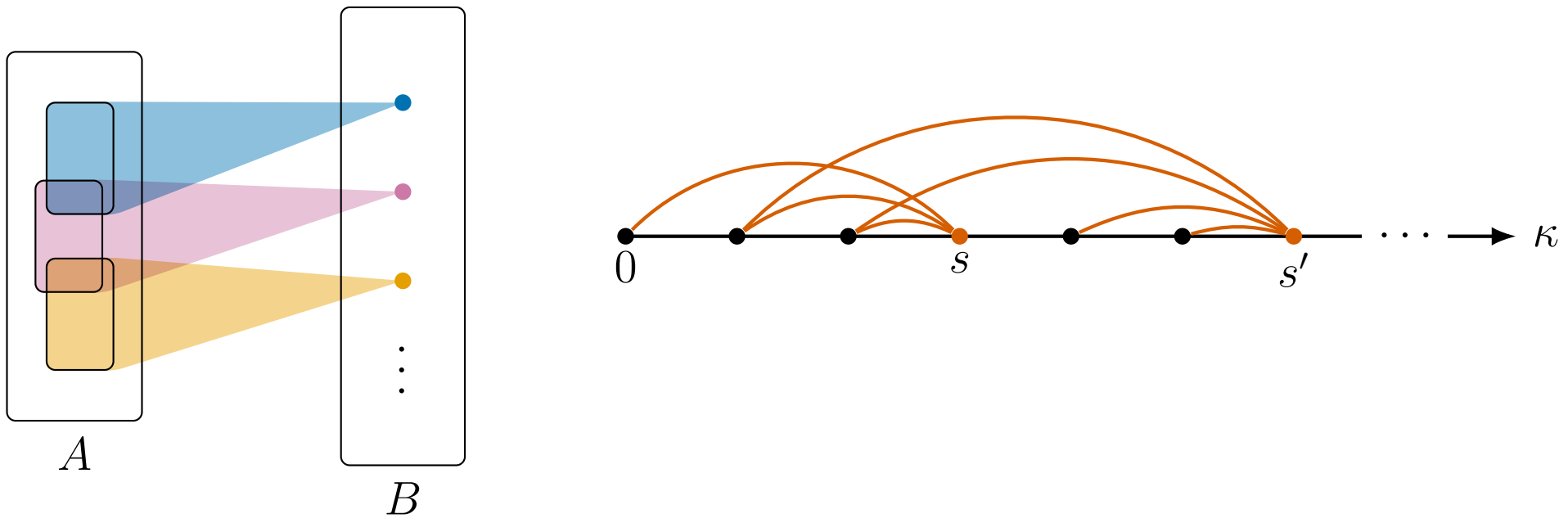
\begin{figure}[htb]
    \centering
    \input{figures/obstructions}
    \caption{Left: a type~I obstruction with distinct countably infinite neighbourhoods $N(b) \subseteq A$ for $b \in B$. On the right, a type~II obstruction on $\kappa$ with stationarily many vertices $s$ of cofinality $\omega$ and with lower neighbours cofinal below them.}
    \label{fig:obstructions}
\end{figure}

So which obstructions should we take?
For the colouring number, the obstructions were the $\tau$-barricades
and $\tau$-ladders.
For tree-width, perhaps surprisingly, sufficiently sparse
$\aleph_0$-barricades and $\aleph_0$-ladders suffice, and $\tau$
enters only through their sizes.
Let us define these two classes formally (see \cref{fig:obstructions}).
Let $\tau$ be an infinite cardinal.
\begin{enumerate}
    \item A \textbf{type~I $\boldsymbol{\tau}$-obstruction} is a bipartite graph $H$ with bipartition $(A, B)$ such that
        \begin{itemize}
            \item $\tau \leq |A| < |B|$,
            \item all vertices of $B$ have degree $\omega$ and
            \item no two vertices of $B$ have the same neighbourhood in $A$.\footnote{Under GCH, type~I $\tau$-obstructions exist only when $|A|$ has countable cofinality. Indeed, since $b \mapsto N(b)$ injects $B$ into the set of countably infinite subsets of $A$, we have $|A| < |B| \leq |A|^{\aleph_0}$, while GCH implies $|A|^{\aleph_0} = |A|$ whenever $\cf(|A|) > \omega$, see \cite[Theorem~5.15]{jech2003settheory}.}
        \end{itemize}
    \item A \textbf{type~II $\boldsymbol{\tau}$-obstruction} is a graph $G$ such that
        \begin{itemize}
            \item $V(G) = \kappa$ for a regular cardinal $\kappa \geq \tau$ and
            \item the vertices $s \in \kappa$ of cofinality $\omega$ for which $N(s) \cap s$ is cofinal below $s$ form a stationary subset of $\kappa$.
        \end{itemize}
\end{enumerate}

 A graph is \textbf{type~I $\boldsymbol{\tau}$-unobstructed} (\textbf{type~II $\boldsymbol{\tau}$-unobstructed}), if it does not contain a type~I $\tau$-obstruction (type~II $\tau$-obstruction) as a minor, and \textbf{$\boldsymbol{\tau}$-unobstructed} if it contains neither type of $\tau$-obstructions as a minor. With these concepts, our main results are the following.

\begin{thm}\label{main-theorem}
    Assume that GCH holds and let $\tau$ be a regular uncountable cardinal.
    Then a graph $G$ has tree-width $\leq \tau$ if and only if $G$ is $\tau$-unobstructed.
\end{thm}

Of the two implications in \cref{main-theorem}, one holds in ZFC; and the other needs the cardinal assumption $\tau^{\aleph_0} = \tau$.

\begin{thm}\label{thm:unobstructed-implies-small}
    Let $\tau$ be a regular uncountable cardinal.
    Then every $\tau$-unobstructed graph has tree-width $\leq \tau$.
\end{thm}

\begin{thm}\label{thm:obstructions}
    Let $\tau$ be a regular uncountable cardinal.
    Then every type~II $\tau$-obstruction has tree-width $> \tau$.
    Moreover, all type~I $\tau$-obstructions have tree-width $> \tau$ if and only if $\tau^{\aleph_0} = \tau$.
\end{thm}

Under GCH, the assumption $\tau^{\aleph_0} = \tau$ holds for every regular uncountable $\tau$, but sometimes it also holds in ZFC, for instance at $(\nu^{\aleph_0})^+$ for every infinite cardinal $\nu$, by Hausdorff's formula~\cite[(5.22)]{jech2003settheory}.

Moreover, for graphs of size $\tau$, the characterisation in \cref{main-theorem} holds in ZFC outright:

\begin{cor}\label{cor:size-tau}
    Let $\tau$ be a regular uncountable cardinal.
    Then a graph $G$ with $|G| = \tau$ has tree-width $\leq \tau$ if and only if $G$ is type~II $\tau$-unobstructed.
\end{cor}

\begin{proof}
    Every minor of a graph of size $\tau$ has size at most $\tau$, while every type~I $\tau$-obstruction has size $> \tau$.
    So for such graphs, being $\tau$-unobstructed is the same as being type~II $\tau$-unobstructed.
    Now apply \cref{thm:unobstructed-implies-small} and the first assertion of \cref{thm:obstructions}.
\end{proof}

Although $\tau$ is regular throughout, the graphs $G$ themselves may well have singular size $|G| > \tau$, and for these the proof of \cref{thm:unobstructed-implies-small} relies on a singular compactness argument.
In fact, if $\tau^{\aleph_0} = \tau$, our characterisation implies, as for normal spanning trees \cites{pitz2021proof, pitz2021obstruction}, that a graph $G$ of singular size has tree-width $\leq \tau$ as soon as all its subgraphs of smaller size do, since type~II obstructions have regular size, and every type~I obstruction contains one with $|B| = |A|^+$, which has regular size $|A|^+$ (see the proof of \cref{prop:typeI}).
For regular sizes, this compactness phenomenon may fail completely: for a regular $\kappa > \tau$ for which a non-reflecting stationary set $S \subseteq \kappa$ of cofinality-$\omega$ ordinals exists, the graph $G_\kappa(S)$ of \cite[Theorem~5.1]{pitz2021obstruction} is, suitably enumerated, a type~II $\tau$-obstruction, and hence has tree-width $\kappa^+$ by \cref{prop:typeII}, while all its minors of size $< \kappa$ have (normal spanning trees and hence) tree-width $\leq \aleph_0$.

It is natural to ask whether a result as in \cref{main-theorem} holds for singular $\tau$.
For $\cf(\tau) = \omega$ we give a positive answer (again under GCH and with a slightly widened class of type~I obstructions) in the forthcoming paper \cite{BLPSsingular}.
For singular $\tau$ of uncountable cofinality the problem remains open.
There, no set of forbidden minors of regular size can be the answer, and type~II obstructions, as well as type~I obstructions with $|B| = |A|^+$, all have regular size.
Indeed, for singular $\tau$ of uncountable cofinality, a graph of regular size that is a minor of $K_\tau$ is also a minor of the disjoint union $\bigsqcup_{\mu < \tau} K_\mu$. Yet $\tw(K_\tau) = \tau^+$, while $\bigsqcup_{\mu < \tau} K_\mu$ has tree-width $\tau$ (again by \cref{exmp:complete}).

This paper is organised as follows.
We begin with some preliminaries about tree-decompositions in \cref{sec_td_prelims}.
Afterwards, we prove the forwards implication of our main theorem, namely that our obstructions indeed have large tree-width: specifically, \cref{thm:obstructions} is proved in \cref{sec:typeII,sec:typeI}.
The second half of the paper is devoted to the other implication. First, in \cref{sec:reduction-to-T-graphs} we reduce the problem to a specific class of graphs known as $T$-graphs for an order-theoretic tree $T$. \cref{sec_proofsketch} then gives a motivated proof sketch explaining the role of the two types of obstructions in our proof.
\cref{thm:unobstructed-implies-small} is then proven from an auxiliary statement in \cref{sec:lollipop}, which in turn is proven in \cref{sec:lollipop-proof}.

\subsection*{Acknowledgements and use of AI}
The results of this paper (under GCH) were obtained by the authors in the summer of 2024, and a first draft of the manuscript was completed by the summer of 2025, when we also had a proof for the $\cf(\tau) = \omega$ case.
The observation that on the class of $T$-graphs, our forbidden minor characterisation is in fact a forbidden subgraph characterisation is due to Christian Reiher.

We used the AI assistant Claude (Anthropic) in the summer of 2026 to proofread our manuscript, to debate how to split our methods between the regular and singular $\tau$ case (this paper and the forthcoming \cite{BLPSsingular}), and to provide language and grammar corrections. Claude also observed that our arguments under GCH only ever used the assumption $\tau^{\aleph_0} = \tau$.

\section{Tree-decompositions}
\label{sec_td_prelims}

\begin{defn}
    Let $G$ be a graph, $Q$ a (graph-theoretic) tree and $\cW = (W_q)_{q \in V(Q)}$ a family of \textbf{bags} $W_q \subseteq V(G)$ for $q \in V(Q)$.
    The pair $(Q, \mathcal{W})$ is a \textbf{tree-decomposition} of $G$ if
    \begin{enumerate}[label=(T\arabic*)]
        \item\label{it:TD1} $V(G) = \bigcup_{q \in V(Q)}W_q$,
        \item\label{it:TD2} for all $xy \in E(G)$ there is a $q \in V(Q)$ such that $x, y \in W_q$ and
        \item\label{it:TD3} for all $q_1, q_2, q_3 \in V(Q)$ with $q_2 \in q_1Qq_3$ we have $W_{q_1} \cap W_{q_3} \subseteq W_{q_2}$.
    \end{enumerate}
    The induced subgraphs $G[W_q]$ for $q \in V(Q)$ are the \textbf{parts} of the tree-decomposition.
    An equivalent way to state \ref{it:TD3} is
    \begin{enumerate}[label=(T$3'$)]
        \item\label{it:TD3a} for all $v \in V(G)$, the set $Q(v) \coloneq \set{q \in V(Q)}{v \in W_q}$ is connected in $Q$.
    \end{enumerate}

    For a subset $X \subseteq V(Q)$ we introduce the shorthand notation $G(X) \coloneq G[\bigcup_{x \in X} W_x]$.
\end{defn}

If $Q$ is a graph-theoretic tree with root $r$, we write $x \leq y$ for vertices $x, y \in Q$ if $x$ lies on the unique $r$-$y$ path in $Q$.

\begin{defn}
    %Let $\tau$ be an infinite cardinal and $G$ be a graph.
    %We define
    For a graph $G$ we define 
    \[
        \tw(G) \coloneq \min \set{\tau \text{ cardinal}}{\text{$G$ has a tree-decomposition with all bags of size $< \tau$}}.
    \]
\end{defn}

Recall that tree-width is preserved under taking minors. For finite graphs, the argument is given in the textbook from in \cite[Lemmas 12.3.2 and 12.3.3]{diestel2025book}. For completeness, we briefly verify that it holds for infinite graphs, too.

\begin{lemma}\label{lem:tw-minor-monotone}
    If $H$ is a minor of $G$, then $\tw(H) \leq \tw(G)$.
\end{lemma}

\begin{proof}
    Let $(B_h)_{h \in V(H)}$ be branch sets of $H$ in $G$, and let $(Q, \cW)$ be a tree-decomposition of $G$ with all bags of size $< \tw(G)$.
    For $q \in V(Q)$ let $W'_q \coloneq \set{h \in V(H)}{B_h \cap W_q \neq \emptyset}$. Then $|W'_q| \leq |W_q|$, as the branch sets are disjoint.
    We claim that $(Q, (W'_q)_{q \in V(Q)})$ is a tree-decomposition of $H$.
    Property \ref{it:TD1} holds as every $B_h$ is non-empty.
    Property \ref{it:TD2} holds as every edge $hh' \in E(H)$ comes from a $B_h$--$B_{h'}$ edge of $G$, whose endvertices lie in a common bag $W_q$.
    For \ref{it:TD3a}, $Q(h) = \bigcup_{v \in B_h} Q(v)$, where each $Q(v)$ is connected and $Q(v) \cap Q(v') \neq \emptyset$ for adjacent $v, v' \in B_h$ by \ref{it:TD2}. Since $B_h$ is connected, so is $Q(h)$.
\end{proof}

\begin{lemma}\label{lem:chains-of-bounded-sets}
Let $(Q, \cW)$ be a tree-decomposition of a graph $G$.
    Suppose $(U_i \colon i < \ell)$ is an increasing sequence of vertex sets of $G$, such that each $U_i$ is included in some bag.
    Then $\bigcup_{i < \ell} U_i$ is included in some bag, provided that $\cf(\ell) \neq \omega$.
\end{lemma}

\begin{proof}
    If $\ell$ is a successor ordinal, then $\bigcup_{i < \ell} U_i = U_{\ell - 1}$ and there is nothing to show.
    Otherwise $\kappa \coloneq \cf(\ell)$ is a regular uncountable cardinal, and passing to a cofinal subsequence we may assume that $\ell = \kappa$.
    Let us root $Q$ in an arbitrary vertex, and choose for each $i < \kappa$ a node $q_i$ of minimal height in $Q$ satisfying $U_i \subseteq W_{q_i}$.
    Since $\kappa$ is regular and uncountable, there are a height $h \in \NN_0$ and a cofinal set $I \subseteq \kappa$ such that $q_i$ has height $h$ for all $i \in I$.

    We claim that $q_i = q_j$ for all $i, j \in I$. Then $q \coloneq q_i$ satisfies $\bigcup_{i < \kappa} U_i = \bigcup_{i \in I} U_i \subseteq W_q$, and we are done.
    Suppose for a contradiction that $q_i \neq q_j$ for some $i < j$ in $I$.
    Then the meet $m$ of $q_i$ and $q_j$ in the tree order of $Q$ has height less than $h$, as $q_i$ and $q_j$ are distinct nodes of height $h$.
    But $U_i \subseteq U_j \subseteq W_{q_j}$, so $U_i \subseteq W_{q_i} \cap W_{q_j} \subseteq W_m$ by \ref{it:TD3}, contradicting the choice of $q_i$ as a node of minimal height whose bag contains $U_i$.
\end{proof}

\section{Proof of the forward implication}

Our first order of business is to prove \cref{thm:obstructions}: the $\tau$-obstructions have tree-width $> \tau$ and hence, by \cref{lem:tw-minor-monotone}, no graph of tree-width $\leq \tau$ has one as a minor.
For the type~I $\tau$-obstructions, we will additionally assume that $\tau^{\aleph_0} = \tau$.

\begin{defn}
    Let $\kappa$ be an infinite cardinal. We say that a graph $G$ is $\boldsymbol{\kappa}$\textbf{-bulky}, if there exists a set $\cX \subseteq \cP(V(G))$, such that
    \begin{enumerate}[label=(B\arabic*)]
        \item\label{it:kappa-bulky-1} $\emptyset \notin \cX$;
        \item\label{it:kappa-bulky-2} For any decomposition of $V(G) = \bigcup_{n < \omega} U_n$ there is an $n < \omega$ such that $U_n \in \cX$;
        \item\label{it:kappa-bulky-3} For any $A \subseteq V(G)$ with $|A| < \kappa$ and any $X \in \cX$, there is a component $C$ of $G \setminus A$ with $C \cap X \in \cX$.
    \end{enumerate}
\end{defn}

\begin{prop}\label{kappa-bulky-then-tw}
    If a graph $G$ is $\kappa$-bulky, then $\tw(G) > \kappa$.
\end{prop}
\begin{proof}
    Assume for a contradiction that $G$ has a tree-decomposition $(Q, \cW)$ into bags of size $< \kappa$.
    Let $q_0 \in V(Q)$ be a root.
    For all $n < \omega$ we denote with $Q^n$ the nodes of $Q$ at height $n$.
    Then, $V(G) = \bigcup_{n < \omega} (\bigcup_{q \in Q^n} W_q)$.
    By property \ref{it:kappa-bulky-2}, there is an $n < \omega$ such that
    \[
        X \coloneq \bigcup_{q \in Q^n} W_q \in \cX.
    \]

    In the following, for some graph $H$ we denote the set of components of $H$ as $\cC(H)$.
    By property \ref{it:kappa-bulky-3}, we find a component $C_0 \in \cC(G - W_{q_0})$ such that $X_0 \coloneq C_0 \cap X \in \cX$.
    By the properties of a tree-decomposition, there is a unique child $q_1 \in V(Q)$ of $q_0$ such that $C_0 \subseteq G(\upcl{q_1}) \setminus W_{q_0}$.

    Again, by property \ref{it:kappa-bulky-3}, we find a component $C_1 \in \cC(G - (W_{q_0} \cup W_{q_1}))$ such that $X_1 \coloneq C_1 \cap X_0 \in \cX$.
    As $C_1$ meets $X_0 \subseteq C_0$, we in particular have that $C_1 \subseteq C_0$.
    By the properties of a tree-decomposition and since $C_1 \subseteq C_0$, there is a unique child $q_2 \in V(Q)$ of $q_1$ such that $C_1 \subseteq G(\upcl{q_2}) \setminus (W_{q_0} \cup W_{q_1})$.

    We continue this procedure until we have a rooted path $q_0 q_1 \ldots q_{n + 1} \in Q$ and a decreasing sequence of subsets $X \supseteq X_0 \supseteq X_1 \supseteq \cdots \supseteq X_n$ of sets in $\cX$ with $X_i \subseteq C_i \subseteq G(\upcl{q_{i + 1}}) \setminus(W_{q_0} \cup \cdots \cup W_{q_i})$.

    By the properties of a tree-decomposition, $W_{q_n}$ separates $G(\upcl{q_{n + 1}})$ and $G(Q^n)$, so in particular $G(Q^n) \cap (G(\upcl{q_{n + 1}}) \setminus W_{q_n}) = \emptyset$.
    Hence,
    \begin{align*}
        \cX \ni X_n
        &\subseteq X \cap C_n
        \subseteq G(Q^n) \cap \big( G(\upcl{q_{n + 1}}) \setminus (W_{q_0} \cup \dots \cup W_{q_n}) \big) \\
    &\subseteq G(Q^n) \cap \big( G(\upcl{q_{n + 1}}) \setminus W_{q_n} \big) = \emptyset,
    \end{align*}
    where the first inclusion follows since $X_n \subseteq X$ and $X_n \subseteq C_n$ and the second since $X = \bigcup_{q \in Q^n} W_q$ and $G[\bigcup_{q \in Q^n} W_q] = G(Q^n)$.
    But this is a contradiction to \ref{it:kappa-bulky-1}.
\end{proof}

\subsection{Type~II \texorpdfstring{$\boldsymbol{\tau}$}{tau}-obstructions}\label{sec:typeII}

We use the following standard facts about a regular uncountable cardinal $\kappa$, see \cite[Chapter~8]{jech2003settheory}.
\begin{enumerate}[label=(S\arabic*)]
    \item\label{S1} The set of all ordinals of cofinality $\omega$ below $\kappa$ is stationary in $\kappa$.
    \item\label{S2} If a stationary subset of $\kappa$ is the union of fewer than $\kappa$ sets, then one of them is stationary.
    \item\label{S3} (Fodor) If $S \subseteq \kappa$ is stationary and $f \colon S \to \kappa$ satisfies $f(s) < s$ for all $s \in S$, then $f$ is constant on a stationary subset of $S$.
    \item\label{S4} For every $S \subseteq \kappa$ and every $f \colon S \to \kappa$, the set $\set{j < \kappa}{f(s) < j \text{ for all } s \in S \cap j}$ is club in $\kappa$.
\end{enumerate}

The following result holds in ZFC:

\begin{prop}\label{prop:typeII}
   Every $\tau$-obstruction $G$ \emph{of type~II} has tree-width $|G|^+ \geq \tau^+$.
\end{prop}
\begin{proof}
    Let $G$ be a graph with $V(G) = \kappa$ and let $S \subseteq \kappa$ be a stationary subset such that each $s \in S$ has cofinally many neighbours preceding it.

    It is clear that $\tw(G) \leq |G|^+$.
    For the reverse inequality, $\tw(G) \geq |G|^+ = \kappa^+$, it suffices by \cref{kappa-bulky-then-tw} to show that $G$ is $\kappa$-bulky.
    We define
    \[
        \cX \coloneq \set{X \subseteq V(G)}{X \cap S \subseteq \kappa \text{ is stationary}}.
    \]

    As the empty set is not stationary in $\kappa$, \ref{it:kappa-bulky-1} is satisfied.
    For \ref{it:kappa-bulky-2}, let $V(G) = \bigcup_{n < \omega} U_n$.
    Then, $S = \bigcup_{n < \omega} (S \cap U_n)$.
    As $S$ is stationary and $\kappa$ is regular uncountable, there exists $n < \omega$ such that $S \cap U_n$ is stationary, by \ref{S2}.
    Thus, $U_n \in \cX$.

    Finally, for \ref{it:kappa-bulky-3} let $A \subseteq V(G)$ with $|A| < \kappa$ and $X \in \cX$.
    By definition of $X \in \cX$, we have that $S' \coloneq X \cap S \subseteq \kappa$ is stationary.
    Since $|A| < \kappa$, it is bounded in $\kappa$ by $i_A$ say.
    Then for all $s \in S'$ with $s > i_A$ pick a neighbour $f(s)$ with $i_A < f(s) < s$.
    Now, $S' \cap (i_A, \kappa)$ is stationary in $\kappa$.
    So, we can apply Fodor's lemma \ref{S3} and get a stationary set $S'_c \subseteq S' \cap (i_A, \kappa)$ such that $f \restriction S'_c$ is constant with value $c$.
    Then $\Set{c} \cup S'_c$ induces a connected subgraph of $G$ that avoids $A$, and hence must be included in a component $C$ of $G - A$.

    We are left to show that $C \cap X \in \cX$.
    As $(C \cap X) \cap S = C \cap S' \supseteq S'_c \cap S' = S'_c$ and $S'_c \subseteq \kappa$ is stationary, $(C \cap X) \cap S \subseteq \kappa$ is stationary as well, hence $C \cap X \in \cX$ as desired.
\end{proof}

\subsection{Type~I \texorpdfstring{$\boldsymbol{\tau}$}{tau}-obstructions}\label{sec:typeI}

To deal with type~I $\tau$-obstructions, we recall the following concept.

\begin{defn}
    Let $\lambda, \kappa$ be (finite or infinite) cardinals.
    A graph $G$ is \textbf{$\boldsymbol{(\lambda, \kappa)}$-connected} if $|G| \geq \lambda$ and for all $S \subseteq V(G)$ with $|S| < \lambda$, the graph $G - S$ has $< \kappa$ many components.
\end{defn}

\begin{lemma}\label{lem:kappa-cohesive-tree-width}
    Let $\lambda$ be an infinite cardinal and $G$ be a $(\lambda, \cf(|G|))$-connected graph with $\cf(|G|) > \omega$.
    Then $\tw(G) > \lambda$.
\end{lemma}
\begin{proof}
    By \cref{kappa-bulky-then-tw} it suffices to show that $G$ is $\lambda$-bulky.
    We define
    \[
        \cX \coloneq \set{X \subseteq V(G)}{|X| = |G|}.
    \]

    As $G$ is $(\lambda, \cf(|G|))$-connected, we have in particular that $|G| \geq \lambda > 0$, hence $\emptyset \notin \cX$, so \ref{it:kappa-bulky-1} is satisfied.
    For \ref{it:kappa-bulky-2}, let $V(G) = \bigcup_{n < \omega} U_n$.
    Assume for a contradiction that for all $n < \omega$, $|U_n| < |G|$.
    As $\cf(|G|) > \omega$ we get $|V(G)| = |\bigcup_{n < \omega} U_n| < |G|$, a contradiction.
    Thus, there is an $n < \omega$ such that $|U_n| = |G|$, so $U_n \in \cX$.

    Finally, for \ref{it:kappa-bulky-3} let $A \subseteq V(G)$ with $|A| < \lambda$ and $X \in \cX$.
    By definition of $X \in \cX$, we have that $|X| = |G|$.
    In particular $|X| = |X \setminus A|$.
    As $G$ is $(\lambda, \cf(|G|))$-connected and $|A| < \lambda$, we have that $G - A$ has less than $\cf(|G|)$ many components.
    Assume for a contradiction that for all $C \in \cC(G - A)$ we have $|C \cap X| < |G|$.
    As $\cf(|G|) > |\cC(G - A)|$ we get $|X| = |X \setminus A| = |\bigcup_{C \in \cC(G - A)} C \cap X| < |G| = |X|$, a contradiction.
    Thus, there is a $C \in \cC(G - A)$ such that $|C \cap X| = |G|$, so $C \cap X \in \cX$.
\end{proof}

\begin{exmp}\label{exmp:complete}
    The tree-widths of the infinite complete graphs $K_\lambda$ are classified by the following two cases.
    \begin{enumerate}[label=(\roman*)]
        \item\label{it-1-complete-classification} If $\cf(\lambda) > \omega$, then $\tw(K_\lambda) = \lambda^+$.
        \item\label{it-2-complete-classification} If $\cf(\lambda) = \omega$, then $\tw(K_\lambda) = \lambda$.
    \end{enumerate}
\end{exmp}

\begin{proof}
    We first show \ref{it-1-complete-classification}.
    As $\tw(K_\lambda) \leq \lambda^+$ is clear, it suffices to show $\tw(K_\lambda) \geq \lambda^+$.
    Let $\kappa \coloneq \cf(\lambda) > \omega$.
    The graph $K_\lambda$ is $(\lambda, \kappa)$-connected, as $|K_\lambda| \geq \lambda$ and for all $S \subseteq V(K_\lambda)$ with $|S| < \lambda$, $K_\lambda - S$ has only one component, so in particular $< \kappa$ many components.
    As $\kappa$ is a regular uncountable cardinal and $\kappa = \cf(\lambda) = \cf(|K_\lambda|)$, the claim follows from \cref{lem:kappa-cohesive-tree-width}.

    For $\tw(K_\lambda) \leq \lambda$ in \ref{it-2-complete-classification}, we take a ray decomposition of $K_\lambda$ as follows:
    let $(\lambda_n \colon n < \omega)$ be an increasing sequence of cardinals $\lambda_n < \lambda$ with $\lambda = \sup_{n < \omega} \lambda_n$.
    Then take the ray $q_0 q_1 \cdots$ with bags $W_{q_n} \coloneq \lambda_n$, the initial segments of $V(K_\lambda) = \lambda$.
    Then \ref{it:TD1} and \ref{it:TD2} are clear, and $\lambda_i \cap \lambda_k = \lambda_i \subseteq \lambda_j$ for all $i < j < k$ which shows \ref{it:TD3}.

    For $\tw(K_\lambda) \geq \lambda$ in \ref{it-2-complete-classification}, we argue as follows.
    If $\lambda = \omega$, then $K_\lambda$ contains $K_n$ for all $n < \omega$, so by \cref{lem:tw-minor-monotone} we get $\tw(K_\lambda) \geq \sup_{n < \omega} \tw(K_n) = \omega = \lambda$ as claimed.
    Hence, we assume that $\lambda > \omega$.
    Together with the assumption $\cf(\lambda) = \omega$, this implies that $\lambda$ is singular, so in particular $\sup_{\substack{\mu < \lambda\\\text{$\mu$ inf}}} \mu^{++} = \lambda$.
    Let $\mu < \lambda$ be an infinite cardinal.
    Then $\mu^+$ is regular and uncountable, so by \ref{it-1-complete-classification} we know that $\tw(K_{\mu^+}) = \mu^{++}$.
    By applying \cref{lem:tw-minor-monotone} as before, we get $\tw(K_\lambda) \geq \sup_{\substack{\mu < \lambda\\\text{$\mu$ inf}}} \tw(K_{\mu^+}) = \sup_{\substack{\mu < \lambda\\\text{$\mu$ inf}}} \mu^{++} = \lambda$ as claimed.
\end{proof}

Let us briefly motivate how the cardinal assumption $\tau^{\aleph_0} = \tau$ enters for the type~I obstructions:
Deleting a set $S$ of fewer than $\tau$ vertices from a type~I obstruction isolates exactly the vertices $b \in B$ with $N(b) \subseteq S$.
As their neighbourhoods are distinct countably infinite subsets of $S$, there are at most $|S|^{\aleph_0}$ of them, which is at most $\tau$ if $\mu^{\aleph_0} \leq \tau$ for every cardinal $\mu < \tau$.
For $\cf(\tau) > \omega$, this condition is equivalent to $\tau^{\aleph_0} = \tau$, as every countable subset of $\tau$ is bounded.

Under this condition, the obstruction minus $S$ therefore has at most $|A|$ components. Once we pass to $|B| = |A|^+$, this is fewer than the size $|A|^+$ of the obstruction, as \cref{lem:kappa-cohesive-tree-width} requires.
Note that by \cref{prop:necessity}, this cardinal assumption cannot be weakened.

\begin{prop}\label{prop:typeI}
    Let $\tau$ be an uncountable cardinal with $\mu^{\aleph_0} \leq \tau$ for every cardinal $\mu < \tau$.
    Then every type~I $\tau$-obstruction $H$ has $\tw(H) \geq \tau^+$.
\end{prop}

\begin{proof}
    Let $(A, B)$ be the bipartition of $H$ and let $\alpha \coloneq |A| \geq \tau$.
    We first may assume that $|B| = |A|^+$ by passing to a subset of $B$ if necessary (by \cref{lem:tw-minor-monotone} passing to a subgraph does not increase tree-width).

    As $|H| = |A| + |B| = |B| = \alpha^+$ is regular and uncountable, we have $\cf(|H|) = \alpha^+ > \omega$.
    By \cref{lem:kappa-cohesive-tree-width} it suffices to show that $H$ is $(\tau, \cf(|H|))$-connected.
    First, $|H| = \alpha^+ > \alpha \geq \tau$.

    Let $S \subseteq V(H)$ be a subset of the vertices with $|S| < \tau$ and let $\cC$ be the set of components of $H - S$.
    We need to show that $|\cC| < \alpha^+$, i.e.\ $|\cC| \leq \alpha$.
    Observe that $\cC$ can be written as a disjoint union of the following sets
    \begin{align*}
        \cC_A &\coloneq \set{C \in \cC}{C \cap A \neq \emptyset} \\
        \cC_B &\coloneq \set{C \in \cC}{C \subseteq B}.
    \end{align*}
    Now $|\cC_A| \leq |A| = \alpha$, so we are left to show that $|\cC_B| \leq \alpha$.
    As $B \setminus S$ is an independent set in $H$, the components in $\cC_B$ are singletons.
    Indeed, we have
    \[
        \cC_B = \set{\Set{b}}{b \in B \setminus S \text{ and } N(b) \subseteq S \cap A}.
    \]
    Consider the set $X \coloneq \set{b \in B}{N(b) \subseteq S \cap A}$ and note that $|\cC_B| \leq |X|$, so it suffices to show $|X| \leq \alpha$.
    Since all vertices of $B$ have degree $\omega$ and no two of them have the same neighbourhood in $A$, the map $b \mapsto N(b)$ injects $X$ into the set of countably infinite subsets of $S \cap A$.
    Applying the assumption of the proposition to $|S| < \tau$, we get $|X| \leq |S|^{\aleph_0} \leq \tau$.
    Together, this implies $|X| \leq \tau \leq \alpha$ and we are done.
\end{proof}

\begin{prop}\label{prop:necessity}
    Let $\tau$ be an uncountable cardinal.
    Suppose that every type~I $\tau$-obstruction has tree-width $> \tau$.
    Then for all cardinals $\mu < \tau$, we have $\mu^{\aleph_0} \leq \tau$.
\end{prop}
\begin{proof}
    Assume for a contradiction that there is a cardinal $\mu < \tau$ with $\mu^{\aleph_0} > \tau$.
    Without loss of generality we may assume that $\mu$ is infinite, otherwise we may replace $\mu$ by $\aleph_0$ as $\aleph_0 < \tau$ and $\aleph_0^{\aleph_0} \geq \mu^{\aleph_0} > \tau$.
    Let $H$ be the bipartite graph with bipartition $(A, B)$, where $A$ is the disjoint union of sets $A_0$ and $A_1$ of size $\mu$ and $\tau$ respectively, where $|B| = \tau^+$, and where the neighbourhoods of the vertices of $B$ are $\tau^+$ pairwise distinct countably infinite subsets of $A_0$. These exist because $\mu^{\aleph_0} > \tau$.
    Then $H$ is a type~I $\tau$-obstruction.
    But the star with centre bag $A_0$, a leaf bag $A_0 \cup \Set{b}$ for every $b \in B$ and a leaf bag $\Set{a}$ for every $a \in A_1$ is a tree-decomposition of $H$ into bags of size at most $\mu < \tau$, so $\tw(H) \leq \tau$, a contradiction.
\end{proof}

Together with \cref{prop:typeI}, this completes the proof of the second assertion of \cref{thm:obstructions}.

\section{Reduction to \texorpdfstring{$T$}{T}-graphs}\label{sec:reduction-to-T-graphs}

\subsection{Recalling \texorpdfstring{$\boldsymbol{T}$}{T}-graphs and normal partition trees}\label{section_npt}

\begin{defn}
    A partially ordered set $(T, \leq)$ is called an \textbf{order tree} if it has a unique minimal element (called the \textbf{root}) and for any $t \in T$ the set $\lceil t \rceil = \lceil t \rceil_{\leq} =\{t' \in T : t' \leq t\}$ (called the \textbf{down-closure} of $t$) is well-ordered by $\leq$.
    Let $t \in T$ and $X \subseteq T$.

    The subset $\downcl{\mathring{t}} \coloneq \downcl{\mathring{t}}_{\leq} \coloneq \set{t' \in T}{t' < t}$ (called the \textbf{strict down-closure} of $t$) is also well-ordered.

    The subset $\downcl{X} \coloneq \downcl{X}_{\leq} \coloneq \bigcup_{x \in X} \downcl{x}$ is called the \textbf{down-closure} of $X$.
    If $X = \downcl{X}$, we say that $X$ is \textbf{down-closed}.

    Similarly, we define $\upcl{t} \coloneq \upcl{t}_{\leq} \coloneq \set{t' \in T}{t' \geq t}$ (called the \textbf{up-closure} of $t$), $\upcl{\mathring{t}} \coloneq \upcl{\mathring{t}}_{\leq} \coloneq \set{t' \in T}{t' > t}$ (called the \textbf{strict up-closure} of $t$) and $\upcl{X} \coloneq \upcl{X}_{\leq} \coloneq \bigcup_{x \in X} \upcl{x}$ (called the \textbf{up-closure} of $X$).
\end{defn}

\begin{defn}
    Let $T$ be an order tree.
    A maximal chain in $T$ is called a \textbf{branch} of $T$.
    Every branch inherits a well-ordering from $T$.
    The \textbf{height} of $T$ is the supremum of the order types of its branches.
    The \textbf{height} $\height(t)$ of a node $t \in T$ is the order type of $\downcl{\mathring{t}}$.
\end{defn}

We will often refer to such an order tree simply as $T$. In such cases, we will denote the partial order by $\leq_T$.

\begin{lemma}\label{fact:wellorder}
 Let $\kappa$ be an infinite regular cardinal and $T$ an order tree with $|T| = \kappa$ all of whose chains have size $< \kappa$.
    Then there is a well-order $\leq^*$ of $T$ of order type $\kappa$ that extends $\leq_T$, i.e.\ $s \leq_T t$ implies $s \leq^* t$.
\end{lemma}

\begin{proof}
    Enumerate $T$ as $(t_i \colon i < \kappa)$ and let $T_{i} \coloneq \downcl{\set{t_j}{j < i}}$ for $i \leq \kappa$.
    These sets are down-closed and increase continuously with $i$, and each successive difference $T_{i + 1} \setminus T_{i} = \downcl{t_i} \setminus T_{i}$ is a chain.
    Define $\leq^*$ by ordering each successive difference  by $\leq_T$ and placing it after all earlier steps.
    Then $\leq^*$ is a well-order of $T$ that extends $\leq_T$.
    The order type of $\leq^*$ is $\kappa$ since every proper initial segment of $(T, \leq^*)$ is contained in some $T_{i + 1}$ with $i < \kappa$, which is a union of fewer than $\kappa$ chains of size $< \kappa$ and hence has size $< \kappa$ as $\kappa$ is regular.
\end{proof}

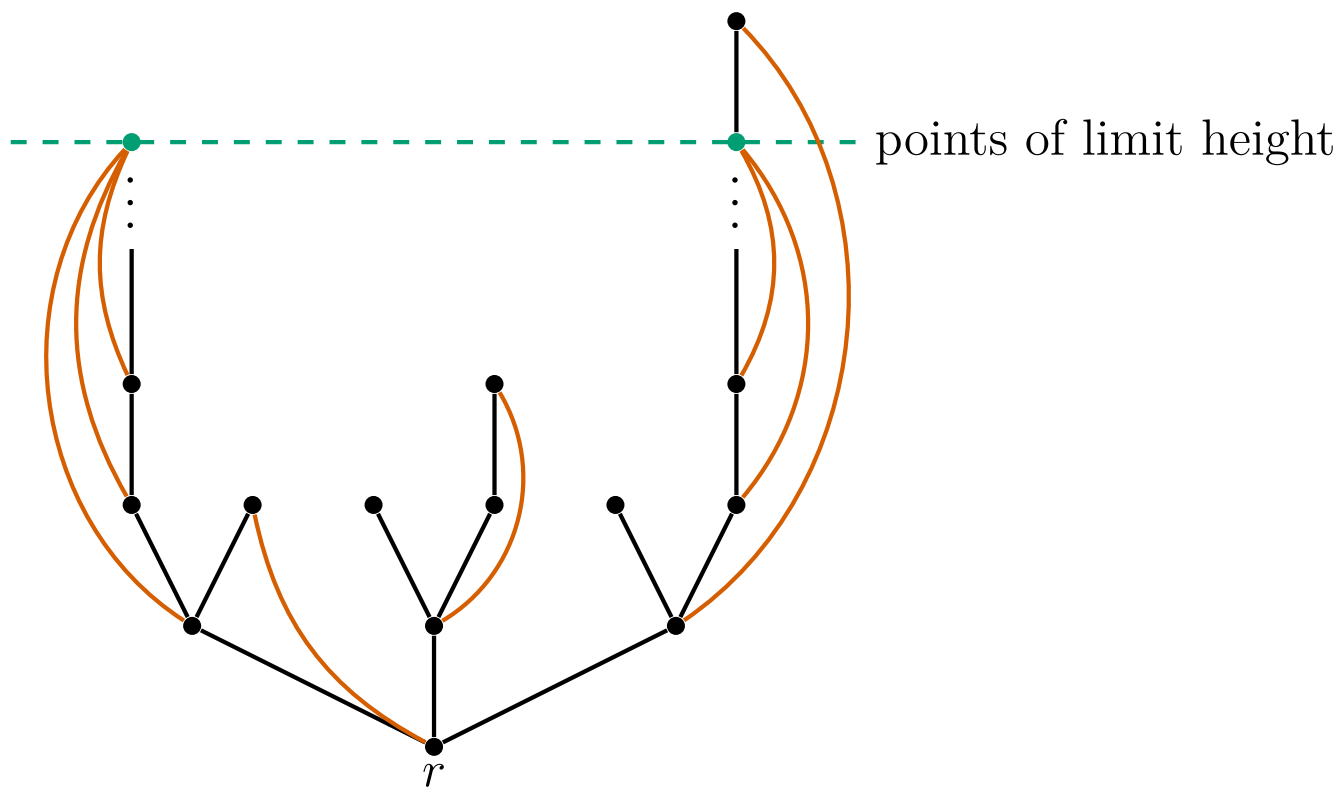
\begin{figure}[htb]
    \centering
    \input{figures/T-graph}
    \caption{A $T$-graph $G$ with root $r$. The order tree $T$ is drawn in black. Every other edge of $G$ is drawn in orange and joins two comparable nodes of $T$.}
    \label{fig:T-graph}
\end{figure}

\begin{defn}[See {\cite[\S~3]{brochetdiestel1994normaltreeorders}}]
    Let $T$ be an order tree.
    A graph $G$ is a \textbf{$\boldsymbol{T}$-graph} (see \cref{fig:T-graph}) if $V(G) = T$, the endvertices of all edges of $G$ are comparable in the tree order of $T$, and for all $t \in T$ the set of lower neighbours, i.e.\ $N(t) \cap \downcl{\mathring{t}}$, is cofinal in $\downcl{\mathring{t}}$.
    All $T$-graphs are connected.
    For more information on $T$-graphs, see \cites{brochetdiestel1994normaltreeorders, pitz2024applications}.
\end{defn}

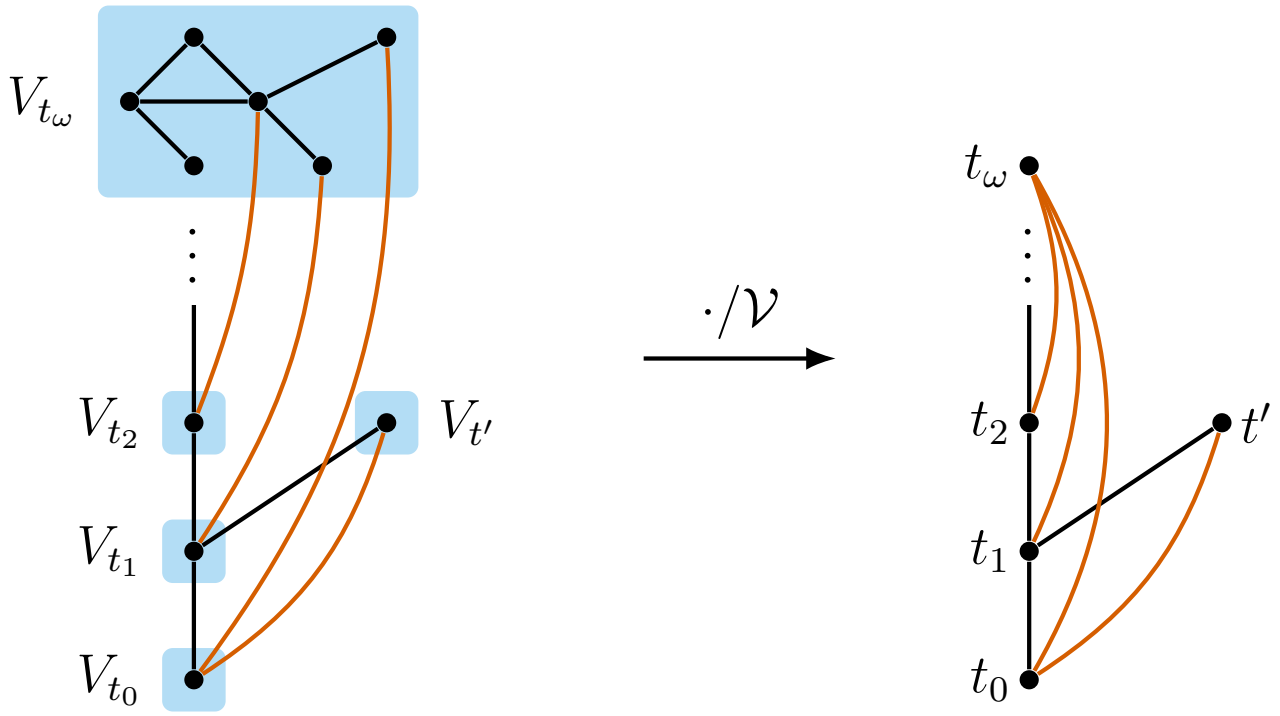
\begin{figure}[htb]
    \centering
    \input{figures/normal-partition-tree}
    \caption{A narrow normal partition tree $(T, \cV)$ of $G$ on the left and the corresponding $T$-graph $\dot{G} = G / \cV$ on the right.}
    \label{fig:normal-partition-tree}
\end{figure}

\begin{defn}[See {\cite[\S~4]{brochetdiestel1994normaltreeorders}}]
    Let $G$ be a graph, $T$ an order tree and $\cV = (V_t)_{t \in T}$ a family of non-empty \textbf{bags} $V_t \subseteq V(G)$ for $t \in T$.
    The pair $(T, \cV)$ is a \textbf{normal partition tree} (see \cref{fig:normal-partition-tree}) of $G$ if
    \begin{enumerate}[label=(N\arabic*)]
        \item\label{it:NPT1} $\cV$ forms a partition of $V(G)$,
        \item\label{it:NPT2} for all $t \in T$ the \textbf{part} $G[V_t]$ is connected and
        \item\label{it:NPT3} the contraction minor $\dot{G} \coloneq G / \cV$ (where we contract each $V_t \in \cV$ to a single vertex $t$, with all arising parallel edges and loops deleted) is a $T$-graph.
    \end{enumerate}
    
    For a subset $X \subseteq T$ we introduce the shorthand notation $G(X) \coloneq G[\bigcup_{x \in X} V_x]$.
    This notation coincides with the notation used for tree-decompositions, but since $X \subseteq T$, there is no confusion.

    The normal partition tree $(T, \cV)$ approximates $G$ best if the bags $(V_t)_{t \in T}$ are small.
    To capture this intuition, we say that $(T, \cV)$ is \textbf{narrow} if either $|V_t| = \cf(\height(t))$ or $|V_t| = 1$ for all $t \in T$.
    By \cite[Theorem 4.2]{brochetdiestel1994normaltreeorders}, every connected graph has a narrow normal partition tree.
\end{defn}

\begin{defn}
    Let $G$ be a $T$-graph and $(Q, \cW)$ be a tree-decomposition of $G$.
    We say that $(Q, \cW)$ \textbf{is down-closed (with respect to $\boldsymbol{T}$)} if all bags are down-closed subsets of $T$.
\end{defn}

\subsection{Reduction to \texorpdfstring{$\boldsymbol{T}$}{T}-graphs}

The two lemmas in this section show that it suffices to prove \cref{thm:unobstructed-implies-small} for $T$-graphs without $\tau$ chains.
For this step, our assumption on the regularity of $\tau$ is crucial.
Indeed, as \cref{lem:reduction_to_T-graphs_part2} will show, the proof simply de-contracts a tree-decomposition of $\dot G$ to one of $G$.
For singular $\tau$ a union of few sets smaller than $\tau$ can  easily have size $\tau$, so the same proof would fail in that case.

\begin{lemma}\label{lem:reduction_to_T-graphs_part1}
    Let $\tau$ be a regular uncountable cardinal and let $G$ be a connected type~II $\tau$-unobstructed graph.
    Then $G$ has a normal partition tree $(T, \cV)$ with bags of size $< \tau$ where $T$ has no $\tau$ chains.
\end{lemma}

\begin{proof}
    Let $(T, \cV)$ be a narrow normal partition tree of $G$.
    This exists by \cite[Theorem~4.2]{brochetdiestel1994normaltreeorders}.

    We first show that $T$ has no $\tau$ chains.
    Assume for a contradiction that $B \subseteq T$ is a branch of order type $\geq \tau$.
    Let $U$ be an initial segment of $B$ of order type exactly $\tau$, so that we can identify $(U, \leq_T) = \tau$.

    We will arrive at a contradiction by showing that $\dot{G}$ contains a type~II $\tau$-obstruction ($\dot{G}$ is a minor of $G$).
    Let $H \coloneq \dot{G}[U]$.
    Let $S \coloneq \set{i < \tau}{\cf(i) = \omega}$, which is a stationary subset of $\tau = U = V(H)$.
    As $\dot{G}$ is a $T$-graph, we have that for all $i \in S$, $N(i) \cap \downcl{\mathring{i}} \subseteq \downcl{\mathring{i}}$ is cofinal.
    Hence, $H$ is a type~II $\tau$-obstruction, so we arrive at the desired contradiction.

    Finally, we show that the branch sets of $(T, \cV)$ are of size $< \tau$.
    Let $t \in T$.
    Since $T$ is narrow, either $|V_t| = 1 < \tau$ or $|V_t| = \cf(\height(t)) \leq \height(t)$.
    As $T$ has no $\tau$ chains, we have $\height(t) < \tau$, so we get $|V_t| < \tau$ in both cases.
\end{proof}

\begin{lemma}\label{lem:reduction_to_T-graphs_part2}
    Let $\tau$ be a regular infinite cardinal.
    Let $G$ be a graph with normal partition tree $(T, \cV)$ with bags of size $< \tau$.
    If the $T$-graph satisfies $\tw(\dot{G}) \leq \tau$, then $\tw(G) \leq \tau$.
\end{lemma}

\begin{proof}
    Let $(Q, \cW')$ be a tree-decomposition of $\dot{G}$ into bags of size $< \tau$.
    We define a tree-decomposition $(Q, \cW)$ of $G$, where $W_q \coloneq \bigcup_{t \in W'_q} V_t$ for all $q \in V(Q)$.

    It is easy to see that $(Q, \cW)$ is a tree-decomposition of $G$.
    We are left to show that the bags have size $< \tau$.
    Let $q \in V(Q)$.
    As $(Q, \cW')$ is a tree-decomposition of $\dot{G}$ into bags of size $< \tau$, we have $|W'_q| < \tau$.
    As $(T, \cV)$ is normal partition tree with bags of size $< \tau$, we have $\forall t \in W'_q \colon |V_t| < \tau$.
    As $\tau$ is regular, these two statements imply $|W_q| = |\bigcup_{t \in W'_q} V_t| < \tau$.
\end{proof}

From the argument in \cref{lem:reduction_to_T-graphs_part1} we remember for later use:

\begin{rem}\label{rem:no-tau-chains}
    Let $\tau$ be a regular uncountable cardinal.
    If $G$ is a type~II $\tau$-unobstructed $T$-graph, then $T$ has no $\tau$-chain.
\end{rem}

\section{Proof sketch that unobstructed graphs have small tree-width}
\label{sec_proofsketch}

Let $\tau$ and $\kappa$ be cardinals and $G$ a graph of size $\kappa$.
When does $G$ have tree-width $\tau$?
Or, in other words, when does a graph $G$ have a tree-decomposition into bags of size $< \tau$ such that $\tau$ is minimal with this property?
Here, we would like to motivate our later arguments by exploring the cases where $\tau = \aleph_1$ (i.e.\ when a graph $G$ has a tree-decomposition into countable bags), and when $|G| = \kappa = \aleph_1$ or $\kappa = \aleph_2$.
Let us consider the case where $\tau = \kappa = \aleph_1$ first.
We show the following statement.

\begin{quote}
    \textit{A graph $G$ of size $\aleph_1$ has tree-width $\leq \aleph_1$ if it contains no type~II $\aleph_1$-obstruction as a minor.}
\end{quote}
As we noted in \cref{cor:size-tau}, since type~I $\aleph_1$-obstructions have size $\geq \aleph_2$, they cannot occur as a minor of an $\aleph_1$-sized graph and it suffices to exclude the type~II $\aleph_1$-obstruction as a minor.

By the reduction result explained in \cref{sec:reduction-to-T-graphs}, it suffices to prove the result for $T$-graphs without branches of size $\tau  = \aleph_1$.
So from now on, we will assume that our graph $G$ is such a $T$-graph.
For $T$-graphs, our proof even shows that it suffices to  exclude the obstructions as a subgraph.

We will show that there is a tree-decomposition of $G$ such that all bags are countable and, moreover, down-closed in $T$ (this latter property is no additional hurdle: given any tree-decomposition into countable bags, replacing all bags by their down-closure in $T$ keeps all bags countable and still yields a tree-decomposition into down-closed bags).

As mentioned above, note first that $T$ has no chain of size $\aleph_1$, since any such down-closed chain induces a type~II $\aleph_1$-obstruction as a subgraph.
By \cref{fact:wellorder}, there exists a well-order $\leq^*$ on $V(T)$ of order type $\omega_1$ that extends the tree-order $\leq_T$, i.e.\ $t \leq_T t'$ implies $t \leq^* t'$ for all $t, t' \in T$.
We identify $\omega_1$ with $(V(T), \leq^*)$.

Let us first consider the set
\[
    \Tilde{S} \coloneq \set{i < \omega_1}{\cf_{\leq^*}(i) = \omega \text{ and }i \text{ has $\leq^*$-cofinally many neighbours in } \downcl{\mathring{i}}_{\leq^*}}.
\]
Since $G$ is type~II $\aleph_1$-unobstructed, it is clear that the set $\Tilde{S}$ cannot be stationary.
For our applications, however, we need to consider the related set
\[
    S \coloneq \set{i < \omega_1}{\cf_{\leq^*}(i) = \omega \text{ and some } j \geq^* i \text{ has $\leq^*$-cofinally many neighbours in } \downcl{\mathring{i}}_{\leq^*}}.
\]
In fact, also $S$ is not stationary, see \cref{lem:S-stationary}.
It will become clear in the course of this proof sketch why we need the set $S$ (instead of the more natural set $\Tilde{S}$).

Now since $S$ is non-stationary, there exists a club set $D \subseteq \omega_1$ avoiding $S$.
We are now going to \textit{slice} $T$ along $D$ as follows.
First, we may assume $0 \in D$.
Enumerate $D$ as $(d_i \colon i < \omega_1)$ in $\leq^*$-increasing order.
This sequence is continuous, as $D$ is club.
Let $T_i \coloneq \downcl{\mathring{d_i}}_{\leq^*}$ for all $i < \omega_1$.
Then $(T_i \colon i < \omega_1)$ is an increasing, continuous sequence of subsets of $T$ (with $T_0 = \emptyset$).
Each $T_i$ is a down-closed countable rooted subtree of $T$.
Further, since $0 \in D$, we obtain a decomposition of $T = \bigsqcup_{i < \omega_1} (T_{i + 1} \setminus T_i)$ into pairwise disjoint \textit{slices}.
Define
\[
    X \coloneq \set{t \in T}{t \text{ is a } {\leq_T} \text{-minimal element of } T_{i + 1} \setminus T_i \text{ for some } i}.
\]
Surprisingly, $X$ is a graph-theoretic tree, meaning that $X$ contains no $\omega + 1$ chain with respect to the order $\leq_X$, the restriction of the tree-order $\leq_T$ to $X$.
How is this possible, when $T$ itself might have chains of arbitrarily large order type  $< \omega_1$?
The idea is the following (we show this formally below in \cref{clm:graph-theoretic} in the proof of \cref{thm:lollipop}).

Suppose for a contradiction that there exists a node $t^* \in X$ at height $\omega$ in~$(X, \leq_X)$.
Let $(t_n \colon n \in \NN)$ be a $\leq_{X}$-strictly increasing enumeration of $\downcl{\mathring{t^*}}_{\leq_{X}}$.
Then the $t_n$ are cofinal in $\downcl{\mathring{t^*}}_{\leq_T}$.
As we partitioned $T$ into slices, it follows that for each $n \in \NN$ there is a unique index $i_n \in \omega_1$ with $t_n \in T_{i_n + 1} \setminus T_{i_n}$.
Clearly, the sequence $(i_n \colon n \in \NN)$ is strictly increasing in $\omega_1$.
Consider the limit ordinal $i^* \coloneq \sup (i_n \colon n \in \NN) < \omega_1$.
This defines a node $d_{i^*} \in D$, and since $D$ is closed, we have $d_{i^*} = \lim_{n \rightarrow \infty} d_{i_n}$.

But now, as sketched in \cref{fig_Xgraphtheoretic} below, we can show that
\begin{enumerate}
    \item $t^* \geq^* d_{i^*}$,
    \item the $t_n$ are interlaced with the nodes $d_{i_n}$ in $\leq^*$, giving $d_{i^*} = \lim_{n \rightarrow \infty} d_{i_n} = \lim_{n \rightarrow \infty} t_n$, and
\item since $G$ is a $T$-graph, the limit node $t^*$ has a down-neighbour above every $t_n$ in the order $\leq_T$ (orange vertices in \cref{fig_Xgraphtheoretic}), and hence also in~$\leq^*$.
\end{enumerate}
But then this $t^* \geq^* d_{i^*}$ has $\leq^*$-cofinally many neighbours in $ \downcl{\mathring{d_{i^*}}}_{\leq^*}$, which places $d_{i^*}$ into $S$, contradicting that $S \cap D = \emptyset$.
Note that in general, we may have $d_{i^*} <^* t^* $, explaining our weakening in the definition of the set $S$ above.

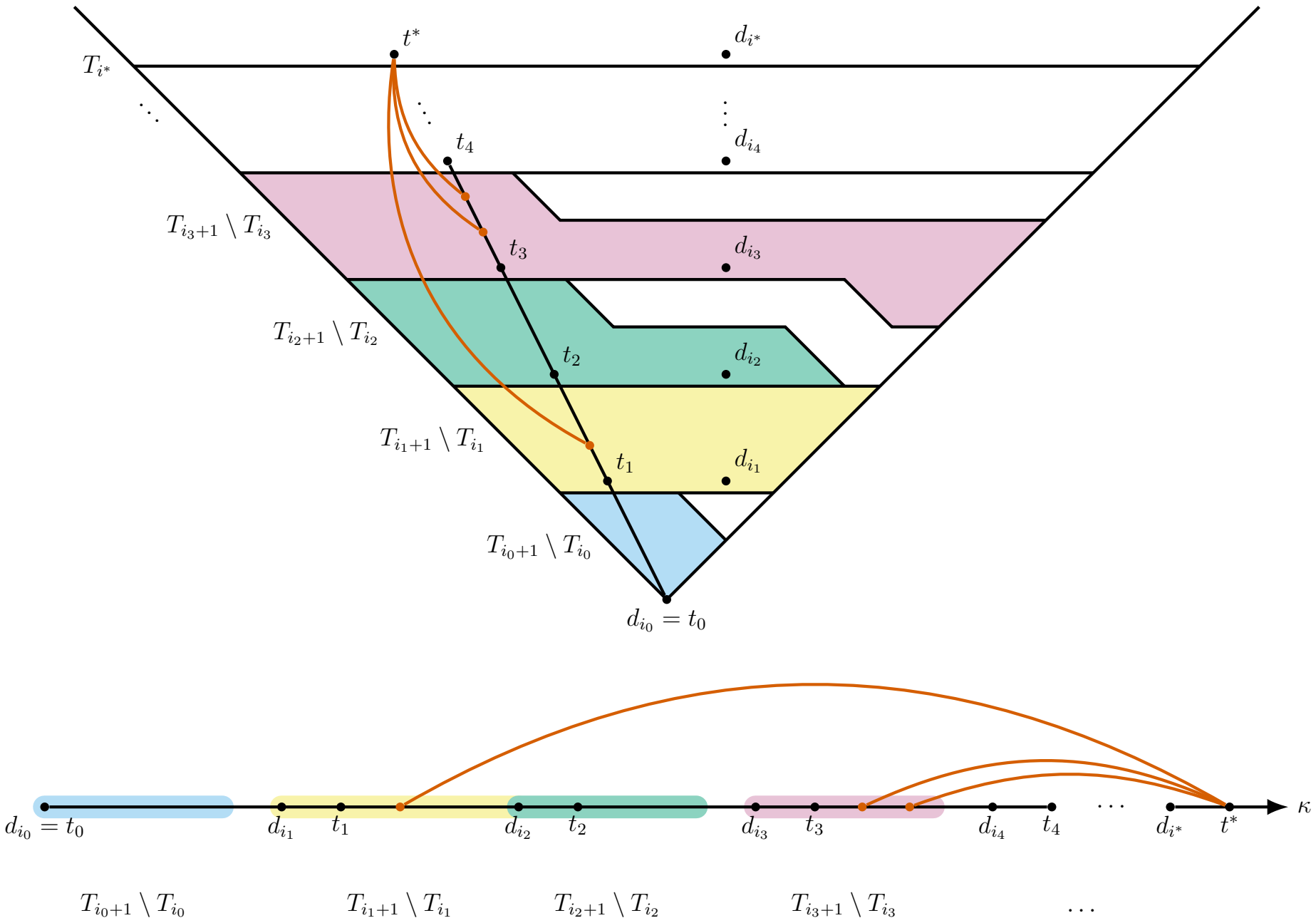
\begin{figure}[htb]
    \centering
    \input{figures/slices}
    \caption{The sequences $(t_n \colon n \in \NN)$, $(i_n \colon n \in \NN)$ and $(d_{i_n} \colon n \in \NN)$ in the tree order $\leq_T$ and in the well-order $\leq^*$.}
    \label{fig_Xgraphtheoretic}
\end{figure}

\begin{figure}[htb]
    \centering
    \input{figures/lollipop-decomposition}
    \caption{The components $W_t$ of the slices of $T$ on the left, and $L_t = \downcl{W_t}_T$ with these components as heads on the right.}
    \label{fig:lollipop-decomposition}
\end{figure}
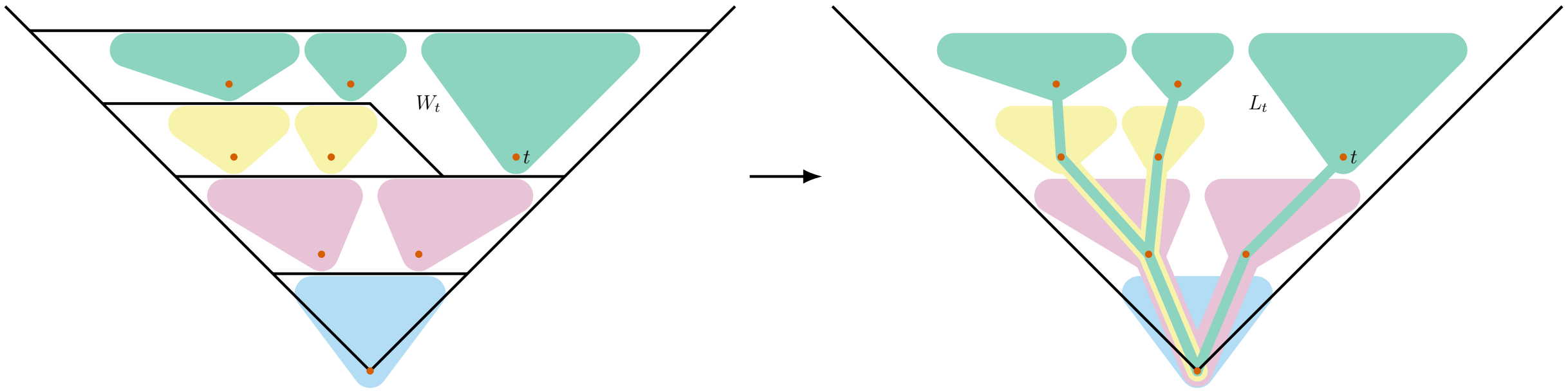

How does this graph-theoretic tree $X$ help with defining the desired tree-decomposition?
Each $t \in X \cap (T_{i + 1} \setminus T_i)$ spans a \textit{component} of $T_{i + 1} \setminus T_i$ of the form $W_t \coloneq \upcl{t}_{\leq_T} \cap T_{i + 1}$ (see \cref{fig:lollipop-decomposition}).
Then also their down-closures $L_t \coloneq \downcl{W_t}_T$ have size $|L_t| \leq |T_{i + 1}| < \aleph_1$, as $T_{i + 1}$ is down-closed.
Since $(W_t)_{t \in X}$ is a partition of $T$, it is then routine to verify that $(X, (L_t)_{t \in X})$ is the desired down-closed tree-decomposition of $G$ into countable bags.

Now we have understood the role of type~II obstructions.
To get an intuition for how type~I obstructions come into play, let us examine one more case of our main result.

\begin{quote}
    \textit{A graph $G$ of size $\aleph_2$ has tree-width $\leq \aleph_1$ if it contains no type~I/II $\aleph_1$-obstruction as a minor.}
\end{quote}

If we run the same argument as in the $\kappa = \aleph_1$ case (using just that $G$ is type~II unobstructed), then we find a sequence $(T_i \colon i < \omega_2)$.
Again, the sequence is an increasing, continuous sequence of down-closed subtrees of $T$ (with $T_0 = \emptyset$) such that $T = \bigcup_{i < \omega_2} T_i$ and such that $|T_i| < \aleph_2$ for all $i < \omega_2$.

Then define $X$ as before, which again is a graph-theoretic tree.
Again, for $t \in X \cap (T_{i + 1} \setminus T_i)$ let $W_t \coloneq \upcl{t} \cap T_{i + 1}$.
Then $|W_t| \leq |T_{i + 1}| < \aleph_2$.
Proceeding as before, we could define a tree-decomposition $(X, (L_t)_{t \in X})$ where again, each $L_t \coloneq \downcl{W_t}_T$ is defined as the down-closure of $W_t$.
However, since $|L_t| < \aleph_2$, this tree-decomposition only witnesses tree-width $\leq \aleph_2$.
As we need a tree-decomposition that witnesses tree-width $\leq \aleph_1$, we need to find a way to decrease the bag sizes even further from size $\aleph_1$ down to size $\aleph_0$.

\medskip
\textbf{Attempt 1:}
A first approach could be to apply the case $\kappa = \aleph_1$, which serves as our induction hypothesis, to all parts individually, and then refine our first tree-decomposition $(X, (L_t)_{t \in X})$ from above accordingly.
Indeed, since all bags $L_t$ have size at most $\aleph_1$, we know by the induction hypothesis that each part $G[L_t]$ (which is still unobstructed) has a tree-decomposition into bags of size $< \aleph_1$.
\begin{itemize}
    \item Hence, if $|L_t| < \aleph_1$, then let $(Q_t, \cW_t)$ be the trivial tree-decomposition of $G[L_t]$ into a single part.
    \item If $|L_t| =  \aleph_1$, then let $(Q_t, \cW_t)$ be a down-closed tree-decomposition of $G[L_t]$ into bags of size $< \aleph_1$ given by the induction hypothesis.
\end{itemize}
Now, we try to refine the tree-decomposition $(X, (L_t)_{t \in X})$ by the countable bags $\cW_t$: we wish to replace every node $t$ of $X$ by the tree $Q_t$, and every edge $x'x$ of $X$, where $x'$ is the predecessor of $x$ in $X$, by a single edge $pr$ with $p \in Q_{x'}$ and $r \in Q_x$.
Which node $p$ can we use?
As will become clear in the formal proof below, in order to satisfy \ref{it:TD3a}, the node $p \in Q_{x'}$ must be chosen so that its (down-closed) bag in $\cW_{x'}$ contains $\downcl{\mathring{x}}$ and hence all lower neighbours of $x$.

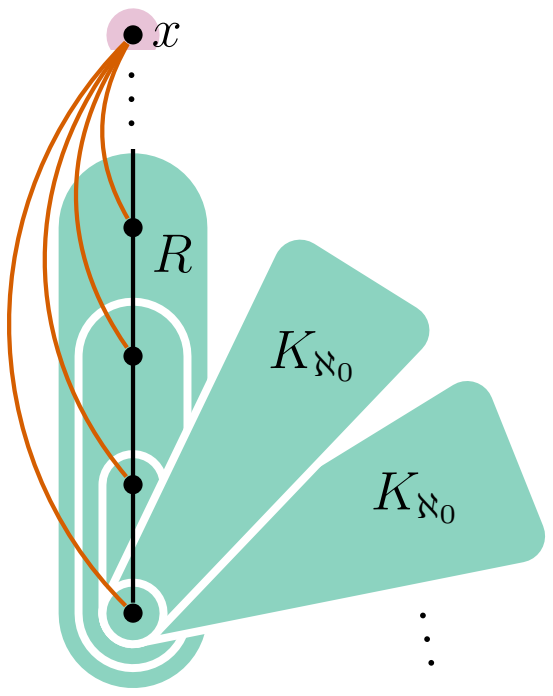
\begin{figure}[htb]
    \centering
    \input{figures/dominated-ray}
    \caption{The chain $R = \downcl{\mathring{x}}$ with $x$ above it. In green the bags of $\cW_{x'}$, each meeting $R$ in a finite initial segment, and in red the bag of $\cW_x$.}
    \label{fig:dominated-ray}
\end{figure}

But if we are not careful, then such a $p$ might not exist, as our next example shows.
Suppose that $x$ has height $\omega$ in $T$, so that $R \coloneq \downcl{\mathring{x}}$ is a chain $r_0 <_T r_1 <_T \dots$, that $x$ is joined to all $r_n$, and that no element of $L_{x'}$ lies above $R$.
Suppose further that $Q_{x'}$ contains a ray $q_0 q_1 \dots$ such that the bag of each $q_n$ meets $R$ only in $\Set{r_0, \dots, r_n}$, with the rest of $L_{x'}$ hanging off these bags, as in \cref{fig:dominated-ray}.
So $Q_{x'}$ is a down-closed tree-decomposition of $G[L_{x'}]$ into countable bags, just as the induction hypothesis provides, but none of its bags contains all of $R$.
Hence, we cannot glue $Q_x$ onto $Q_{x'}$ without violating \ref{it:TD3a}.

\textbf{Attempt 2:}
What went wrong in the example?
The tree-decomposition $Q_{x'}$ was chosen for $G[L_{x'}]$ without regard to $x$, so nothing guarantees that one of its bags contains $\downcl{\mathring{x}}$.
But note that everything would be fine if $L_{x'}$ contained a node $y$ whose down-closure contains all of $\downcl{\mathring{x}}$, as every bag of $Q_{x'}$ containing $y$ is down-closed (and here is the reason why it pays off to have down-closed parts in the induction hypothesis).
If $\downcl{\mathring{x}}$ has a maximum, this maximum is such a node~$y$.
Otherwise $\downcl{\mathring{x}}$ has cofinality $\omega$, as all nodes of $T$ have countable height.
If $L_{x'}$ contains no such $y$, the chain $\downcl{\mathring{x}}$ is a cofinality-$\omega$ branch of $L_{x'}$, but not a branch of $T$, as $x$ lies above it.
So we wish that $L_{x'}$ has no such branches, that is, that $L_{x'}$ is $\omega$-closed in the following sense.

We say that a subset $T' \subseteq T$ is \textbf{{$\boldsymbol{\omega}$-closed}} if
\begin{enumerate}
    \item $T' = \downcl{T'}$ is a down-closed subset of $T$, and
    \item every cofinality-$\omega$ branch of $T'$ is already a branch of $T$.
\end{enumerate}

The example shows that $L_{x'}$ need not be $\omega$-closed.
But we can grant our wish by slightly enlarging the set $L_{x'}$.
Specifically, we apply the induction hypothesis to an $\omega$-closed superset of $L_{x'}$ and afterwards delete the added nodes from all bags.
To make $L_t$ $\omega$-closed, consider the set
$$
\cB \coloneq \set{B \subseteq L_t}{\text{$B$ is a cofinality-$\omega$ branch of $L_t$, but not a branch of $T$}}.
$$
For every branch $B \in \cB$ there exists a (not necessarily unique) $\leq_T$-minimal element $t_B \in T \setminus L_t$ such that $B = \downcl{\mathring{t_B}}$.
We call the set
\[
    \overline{L_t} \coloneq L_t \cup \set{t_B}{B \in \cB}
\]
an \textbf{{$\boldsymbol{\omega}$-closure}} of $L_t$. It is $\omega$-closed by the proof of \cref{closure_lemma}.

The surprising property of $\overline{L_t}$ is that its size is $\leq \aleph_1$, so that we can still apply the induction hypothesis.
But how is this possible?
Clearly, $|L_t| \leq \aleph_1$, so suppose that $|L_t| = \aleph_1$ and that we have added $\aleph_2$ many nodes $t_B$.
As $G$ is a $T$-graph and $L_t$ is down-closed, the neighbours of $t_B$ in $L_t$ lie in $B$ and are cofinal in $B$.
As $B$ is countable and has no maximum, every $t_B$ has exactly $\aleph_0$ such neighbours.
So the edges between $L_t$ and $\set{t_B}{B \in \cB}$ form a bipartite graph in which every $t_B$ has degree $\omega$, and distinct $t_B$ have distinct neighbourhoods, as the down-closure of the neighbourhood of $t_B$ is $B$.
So $G$ contains a type~I $\aleph_1$-obstruction as a subgraph, contrary to our assumption.
Bounding the sizes of $\omega$-closures is exactly the way in which we use the non-existence of type~I obstructions in our proof.

We now choose the tree-decompositions $(Q_t, \cW_t)$ of $G[L_t]$ as follows.
\begin{itemize}
    \item As before, if $|L_t| < \aleph_1$, then let $(Q_t, \cW_t)$ be the trivial down-closed tree-decomposition of $G[L_t]$ into a single part.
    \item But if $|L_t| = \aleph_1$, then also $|\overline{L_t}| = \aleph_1$, and the induction hypothesis gives a down-closed tree-decomposition of $G[\overline{L_t}]$ into countable bags.
    Let $(Q_t, \cW_t)$ be its restriction to $L_t$, that is, we delete the added nodes $t_B$ from all bags.
\end{itemize}

We now claim that for every $x \in X$ other than the root, some bag of $Q_{x'}$ contains $\downcl{\mathring{x}}$.
If $|L_{x'}| < \aleph_1$, the single bag of $Q_{x'}$ contains $\downcl{\mathring{x}}$, and if $\downcl{\mathring{x}}$ has a maximum, we are done as above.
So let $|L_{x'}| = \aleph_1$ and let $\downcl{\mathring{x}}$ have cofinality $\omega$.
As $\downcl{\mathring{x}}$ is not a branch of $T$ and $\overline{L_{x'}}$ is $\omega$-closed, $\downcl{\mathring{x}}$ is not a branch of $\overline{L_{x'}}$ either, so some $y \in \overline{L_{x'}}$ lies above it.
A bag containing $y$ contains $\downcl{\mathring{x}}$, and it still does after we delete the added nodes.
Therefore, gluing the tree-decompositions $(Q_t, \cW_t)$ along $X$ as in Attempt~1 now gives the desired tree-decomposition of $G$.

\section{Lollipop decomposition and refinement}
\label{sec:lollipop}

In this section and the next we will show that if $\tau$ is a regular uncountable cardinal and $G$ a $\tau$-unobstructed graph, then $\tw(G) \leq \tau$, i.e.\ there exists a tree-decomposition of $G$ into bags of size $< \tau$ (see \cref{thm:unobstructed-implies-small}).
We will \textbf{not} use GCH for this proof.

\subsection{Lollipop decompositions}

\begin{figure}[htb]
    \centering
    \input{figures/lollipop}
    \caption{A lollipop $L_x$ in the order tree $T$.
    Its stick is the chain $\downcl{\mathring{x}}$ below $x$ and its head is the part $L_x \cap \upcl{x}$ lying above $x$.}
    \label{fig:lollipop}
\end{figure}
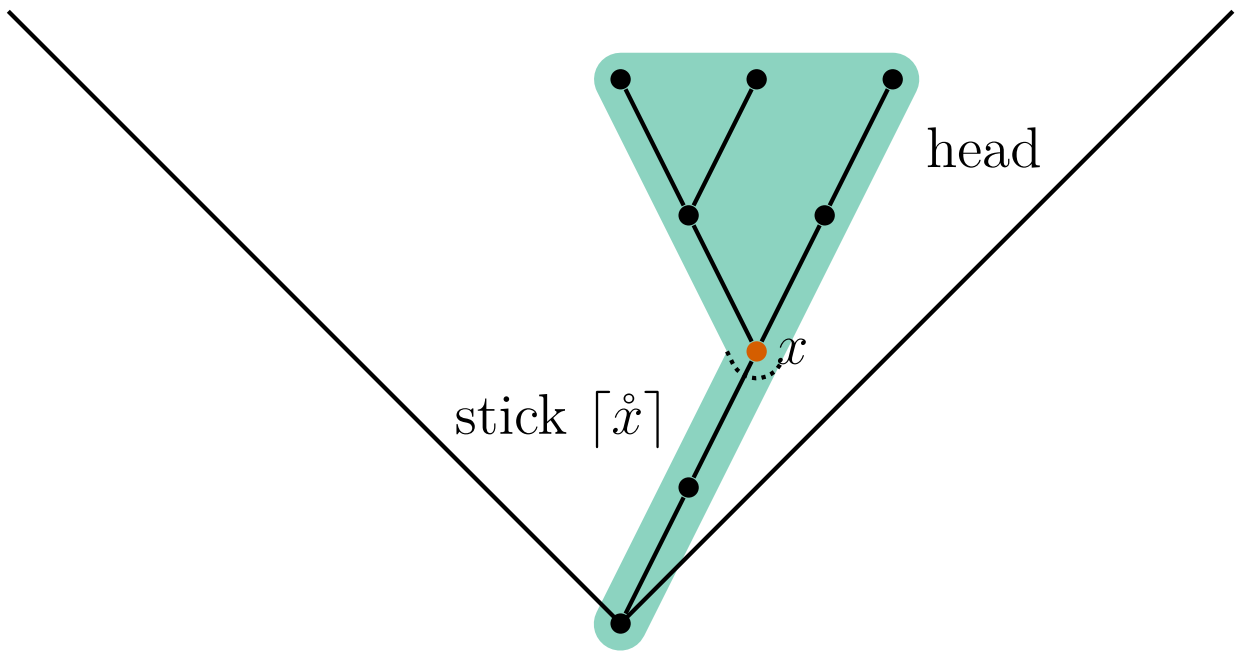

\begin{defn}\label{def:lollipop}
    Let $T$ be an order tree.
    A \textbf{lollipop} (see \cref{fig:lollipop}) in $T$ is a pair $(L, x)$ of a down-closed set $L \subseteq T$ and an element $x \in L$ that is comparable with every element of $L$.
    By abuse of notation we write $L_x$ for the lollipop $(L, x)$ as well as for its underlying set $L$.
    The \textbf{stick} of $L_x$ is $\downcl{\mathring{x}}$ and its \textbf{head} is $L_x \cap \upcl{x} = L_x \setminus \downcl{\mathring{x}}$. Thus $L_x$ is the disjoint union of stick and head.

    A \textbf{lollipop decomposition} of $T$ is a family $(L_x \colon x \in X)$ of lollipops, indexed by a set $X \subseteq T$, such that the heads of the $L_x$ partition $T$ and $(X, \leq_T)$ is a graph-theoretic tree.
\end{defn}

\begin{figure}[htb]
    \centering
    \input{figures/lollipop-decomposition2}
    \caption{A lollipop decomposition $(L_x \colon x \in X)$ of $T$ on the left and the corresponding tree-decomposition $(X,(L_x)_{x \in X})$ of $G$ on the right.}
    \label{fig:lollipop-decomposition2}
\end{figure}
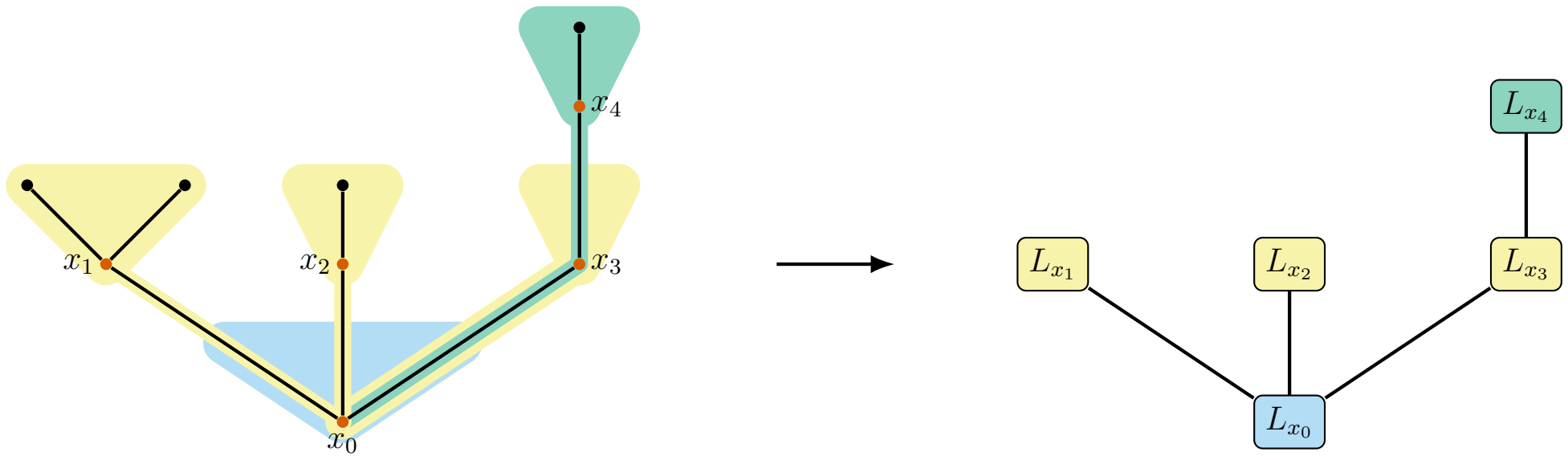

Let $G$ be any $T$-graph.
Then every lollipop decomposition $(L_x \colon x \in X)$ of $T$ yields a tree-decomposition $(X,(L_x)_{x \in X})$ of $G$ (see \cref{fig:lollipop-decomposition2}), and its adhesion sets are the sticks: both ends of an edge lie in the lollipop whose head contains its upper end, and the lollipops containing a given $t \in T$ are the one whose head contains $t$ together with the $L_x$ with $x$ above $t$, which span a subtree of $X$. We will verify this formally in the proof of \cref{thm_mainimplication} below.

We are now ready to introduce our main technical result, and then show immediately how it yields our main theorem. \cref{thm:lollipop} is proved in \cref{sec:lollipop-proof}.

\begin{thm}\label{thm:lollipop}
    Let $\tau$ be a regular uncountable cardinal and $G$ a $\tau$-unobstructed $T$-graph of size $\kappa \coloneq |G| \geq \tau$.
    Then $T$ has a lollipop decomposition $(L_x \colon x \in X)$ with $|L_x| < \kappa$ for all $x \in X$.
\end{thm}

\subsection{\texorpdfstring{$\boldsymbol{\omega}$}{omega}-closed sets and the closure lemma}

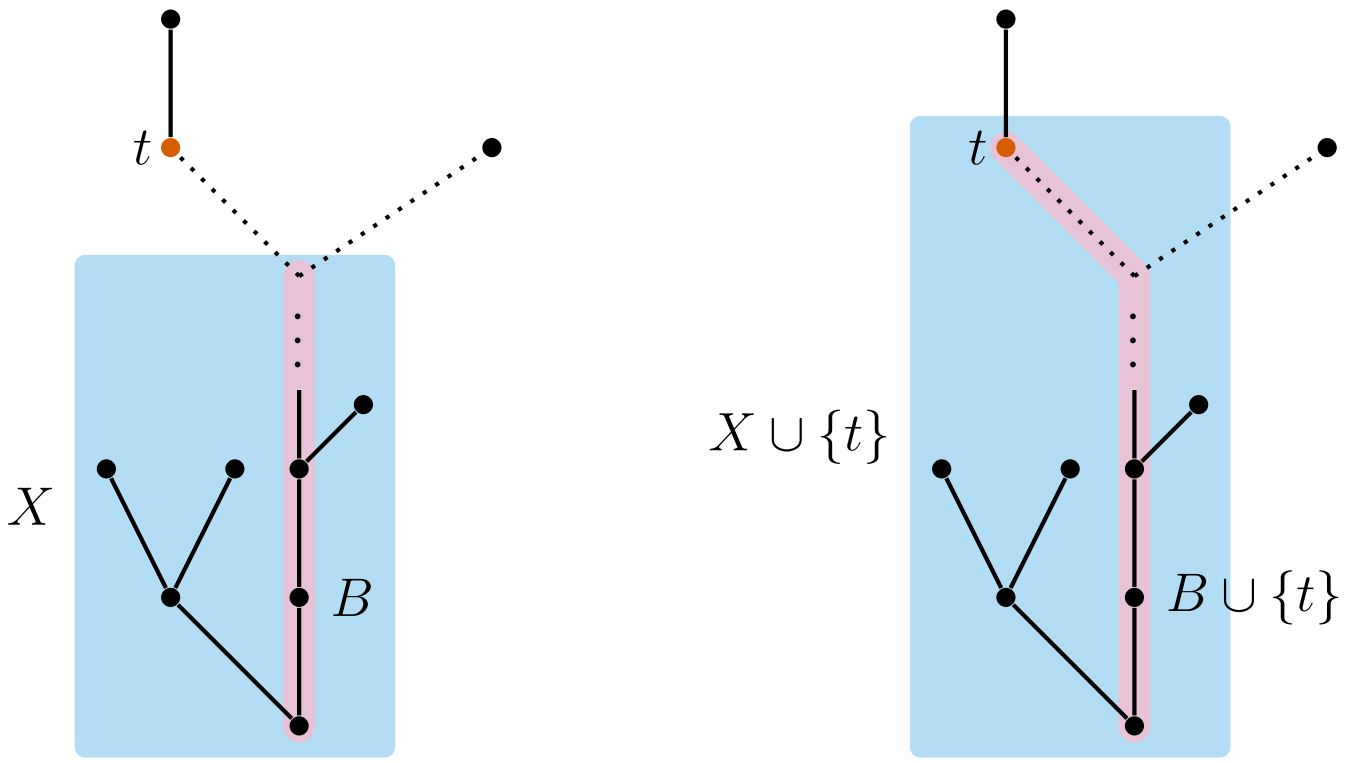
\begin{figure}[htb]
    \centering
    \input{figures/closed}
    \caption{On the left, $X$ is not $\omega$-closed in $T$, since the branch $B \subseteq X$ is of cofinality $\omega$ but is not a branch in $T$. On the right, $X \cup \Set{t}$ is $\omega$-closed in $T$ since the branch $B \cup \Set{t}$ now has cofinality $1$.}
    \label{fig:closed}
\end{figure}

\begin{defn}\label{def:closed}
    Let $T$ be an order tree.
    A subset $X \subseteq T$ is \textbf{$\boldsymbol{\omega}$-closed} (see \cref{fig:closed}) if
    \begin{enumerate}
        \item $X = \downcl{X}$ is a down-closed subset of $T$ and
        \item every cofinality-$\omega$ branch of $X$ is already a branch of $T$.
    \end{enumerate}

    Equivalently, $X$ is $\omega$-closed if it is down-closed in $T$ and every cofinality-$\omega$ chain of $X$ that has an element above it in $T$ also has an element above it in $X$.
\end{defn}

\begin{lemma}[Closure lemma]\label{closure_lemma}
    Let $\tau$ be a regular uncountable cardinal and
    let $G$ be a $\tau$-unobstructed $T$-graph.
    Then for every subset $U \subseteq T$ of size at least $\tau$,
    there exists an $\omega$-closed $T^* \subseteq T$ with $U \subseteq T^*$ and $|T^*| = |U|$.
\end{lemma}

\begin{proof}
    Let $T' \coloneq \downcl{U}$.
    As $T$ has no $\tau$ chains (\cref{rem:no-tau-chains}), we have $|\downcl{t}| < \tau$ for every $t \in T$, and hence $|T'| = |U|$.
    Let $\cB$ be the set of all cofinality-$\omega$ branches of $T'$ that are not branches of $T$.
    For $B \in \cB$ some $t \in T \setminus T'$ lies above $B$, and $t_B \coloneq \min (\downcl{t} \setminus B)$ satisfies $\downcl{\mathring{t_B}} = B$ (see \cref{fig:closure}).
    Let $T^* \coloneq T' \cup \set{t_B}{B \in \cB}$.

    \begin{figure}[htb]
        \centering
        \input{figures/closure}
        \caption{Finding a type~I $\tau$-obstruction.}
        \label{fig:closure}
    \end{figure}
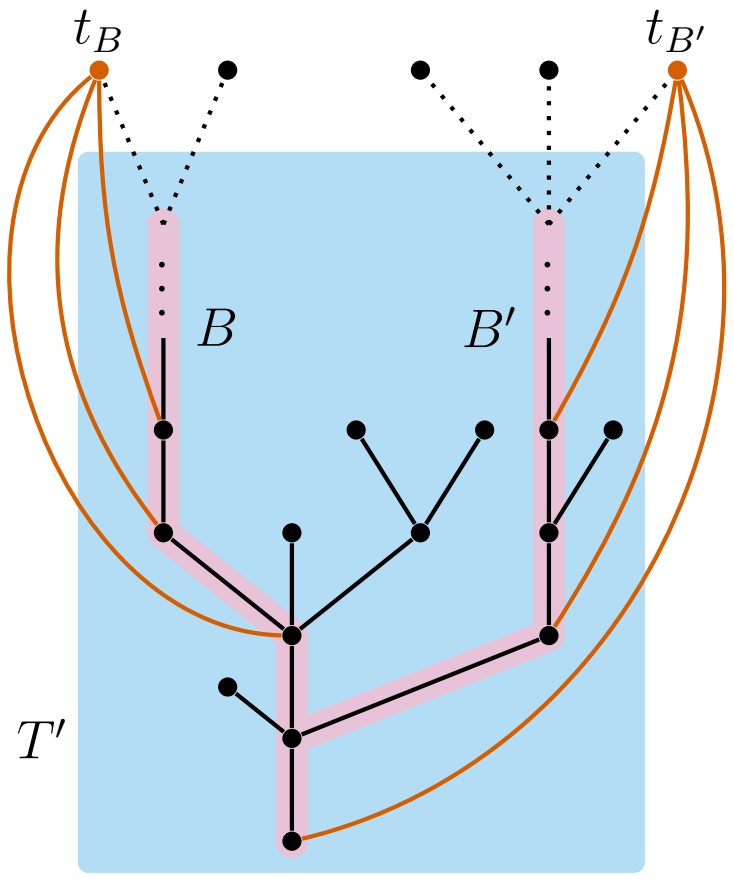

    Clearly, $T^*$ is down-closed, and every node of the form $t_B$ is a maximal element in $T^*$.
    Hence, a cofinality-$\omega$ branch of $T^*$ contains no $t_B$, so it is a cofinality-$\omega$ branch of $T'$.
    If it is not a branch of $T$, it is some $B \in \cB$, contradicting its maximality with $t_B \in T^*$.
    So $T^*$ is $\omega$-closed.

    It remains to show $|\cB| \leq |U|$, so suppose not.
    For $B \in \cB$ the set $N_G(t_B) \cap B$ is cofinal in $B$ as $G$ is a $T$-graph, so it contains a strictly increasing cofinal sequence $(v_{B, n} \colon n < \omega)$.
    The bipartite subgraph $H$ of $G$ with sides $T'$ and $\set{t_B}{B \in \cB}$ and edge set $\set{t_B v_{B, n}}{B \in \cB,\ n < \omega}$ is a type~I $\tau$-obstruction.
    This is because of
    $\tau \leq |T'| = |U| < |\cB|$ and every $t_B$ has degree $\omega$ in $H$.
    Also, $\downcl{N_H(t_B)} = B$, so distinct vertices $t_B$ have distinct neighbourhoods.
    This contradicts the assumption on $G$, and so $|T^*| \leq |T'| + |\cB| = |U|$.
\end{proof}

\subsection{The main theorem}

In this section we show that our main theorem is implied by the lollipop decomposition theorem.

\begin{thm}\label{thm_mainimplication}
    Let $\tau$ be a regular uncountable cardinal.
    Then every $\tau$-unobstructed $T$-graph $G$ has a down-closed tree-decomposition $(Q, \cW)$ into bags of size $< \tau$.
    In particular, $(Q, \cW)$ being down-closed implies that the non-empty parts are even connected.
\end{thm}

\begin{proof}
    The proof is by induction on $\kappa \coloneq |G|$.
    If $\kappa < \tau$, then the tree-decomposition with a single node whose bag is $V(G) = T$ is as desired.
    So suppose $\kappa \geq \tau$ and the claim is true for all graphs of size $< \kappa$.
    Let $(L_x \colon x \in X)$ be a lollipop decomposition of $T$ with $|L_x| < \kappa$ for all $x \in X$, which exists by \cref{thm:lollipop}.
    Further, write $W_x$ for the head of $L_x$, so that $L_x = W_x \sqcup \downcl{\mathring{x}}$.
    For $t \in T$ let $x_t \in X$ be the index with $t \in W_{x_t}$, and for every $x \in X$ other than the root let $x'$ denote its predecessor in the tree $X$.
    We will use the following two facts.
    \begin{enumerate}[label=(\roman*)]
        \item $x_t$ is the largest element of $X$ in $\downcl{t}$ (a $z \in X$ with $x_t <_T z \leq_T t$ would lie in $[x_t, t]_T \subseteq W_{x_t}$ as well as in $W_z$).
        In particular, it follows that the root of $T$ is the root of $X$, and the lollipops containing $t$ are $L_{x_t}$ and the $L_x$ with $x >_T t$.
        \item For every $x \in X$ other than the root, we have $\downcl{\mathring{x}} \subseteq L_{x'}$ (for $x' <_T y <_T x$ we have $x' \leq_T x_y$ by (i), as $x' \in X$ lies below $y$, and $x_y \leq_T x'$, as $x_y \in X$ lies below $x$; so $y \in W_{x'}$).
    \end{enumerate}

  Now as indicated in the proof sketch,
    for every $x \in X$ we choose a down-closed tree-decomposition $(Q_x, \cW_x)$ of $G[L_x]$ into bags $\cW_x = (W^x_q)_{q \in V(Q_x)}$ of size $< \tau$ as follows.
    If $|L_x| < \tau$, let $Q_x$ be the tree with a single node whose bag is $L_x$.
    Otherwise, by \cref{closure_lemma} there is an $\omega$-closed $\bar L_x \subseteq T$ with $L_x \subseteq \bar L_x$ and $|\bar L_x| = |L_x| < \kappa$.

    As $\bar L_x$ is down-closed in $T$, $G[\bar L_x]$ is an $\bar L_x$-graph.
    Moreover $G[\bar L_x]$ is $\tau$-unobstructed as it is a subgraph of $G$.
    So by the induction hypothesis, the graph $G[\bar L_x]$ has a down-closed tree-decomposition $(\bar Q_x, \bar\cW_x)$ into bags of size $< \tau$.
    Let $Q_x \coloneq \bar Q_x$ and $W^x_q \coloneq \bar W^x_q \cap L_x$ for $q \in V(Q_x)$.
    All bags are down-closed subsets of $T$ of size $< \tau$ (some of them may be empty or coincide, which the definition of a tree-decomposition allows).

    To combine all decomposition trees $Q_x$ for $x \in X$ into a single decomposition tree $Q$ for the whole graph $G$, we rely on the following claim:
    \begin{clm}\label{clm:attachment}
        For every non-root $x \in X$ there is $p_x \in V(Q_{x'})$ with $\downcl{\mathring{x}} \subseteq W^{x'}_{p_x}$.
    \end{clm}

    \begin{proofofclaim}
        Let $B \coloneq \downcl{\mathring{x}}$, which is a non-empty down-closed chain contained in $L_{x'}$ by (ii).
        If $|L_{x'}| < \tau$, the single bag works.
        Otherwise it suffices to find a node $p$ of $\bar Q_{x'}$ with $B \subseteq \bar W^{x'}_p$, as then $B \subseteq L_{x'}$ as desired.

        We distinguish two cases, depending on the cofinality of $B$.

        If $\cf(B) \neq \omega$, enumerate $B$ increasingly as $(b_i \colon i < \ell)$, so that $\ell > 0$ and $\cf(\ell) = \cf(B) \neq \omega$, and put $U_i \coloneq \downcl{b_i}$.
        The sequence is increasing, each $U_i$ is included in any bag containing $b_i$ (bags are down-closed), and $\bigcup_{i < \ell} U_i = B$.
        By \cref{lem:chains-of-bounded-sets}, $B$ is included in some bag.

        Finally, if $\cf(B) = \omega$ (see \cref{fig:attachment-omega}), then $B$ is not a branch of $T$, as $x$ lies above it, so $B$ is not a maximal chain of $\bar L_{x'}$ by the $\omega$-closed property of $\bar L_{x'}$.
        Hence, some $s \in \bar L_{x'} \setminus B$ is comparable with every element of $B$, and $s$ lies above $B$ because $B$ is down-closed.
        Then by \ref{it:TD1} some bag $\bar W^{x'}_p$ contains $s$, and it is down-closed, so $B \subseteq \downcl{s} \subseteq \bar W^{x'}_p$.
    \end{proofofclaim}

    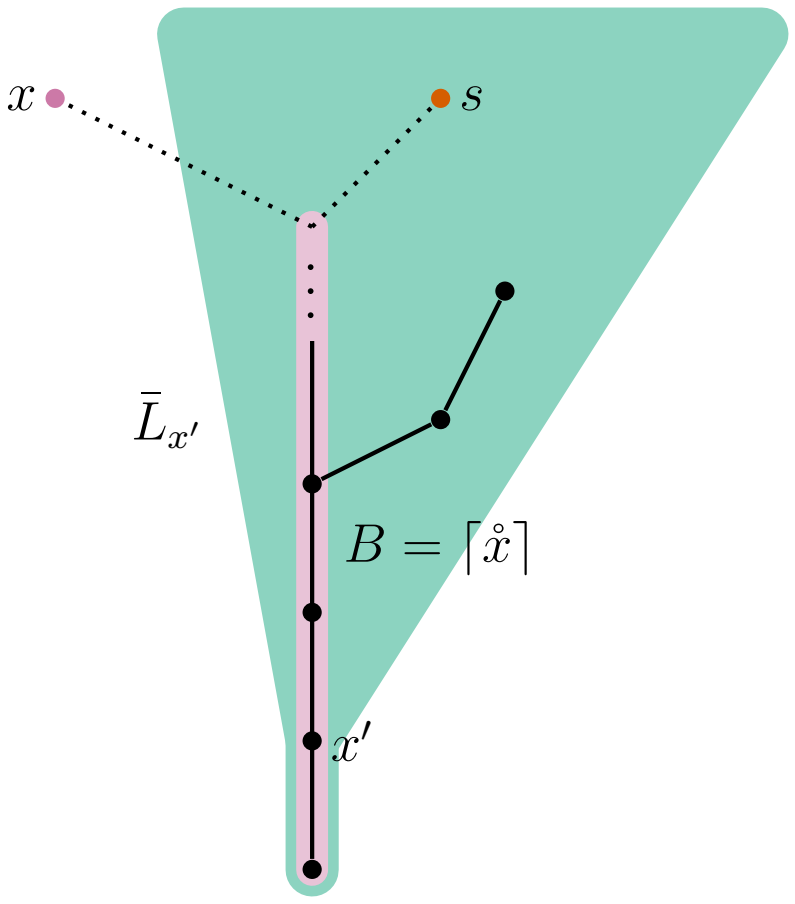
\begin{figure}[htb]
        \centering
        \input{figures/attachment-omega}
        \caption{The case $\cf(B) = \omega$ of \cref{clm:attachment} above.}
        \label{fig:attachment-omega}
    \end{figure}

    Now for every non-root $x \in X$ fix $p_x$ as in \cref{clm:attachment}.
    Let us also pick a root $r_x \in V(Q_x)$ with $x \in W^x_{r_x}$, so that $\downcl{x} \subseteq W^x_{r_x}$ (see \cref{fig:attachment}).
    Let $Q$ be the tree obtained from the forest $\bigsqcup_{x \in X} Q_x$ by adding all edges of the form $p_x r_x$ (one for every non-root $x \in X$), and keep every bag as it is.
    
    \begin{figure}[htb]
        \centering
        \input{figures/attachment}
        \caption{Attaching the decomposition of the lollipop $L_x$ to $L_{x'}$.}
        \label{fig:attachment}
    \end{figure}
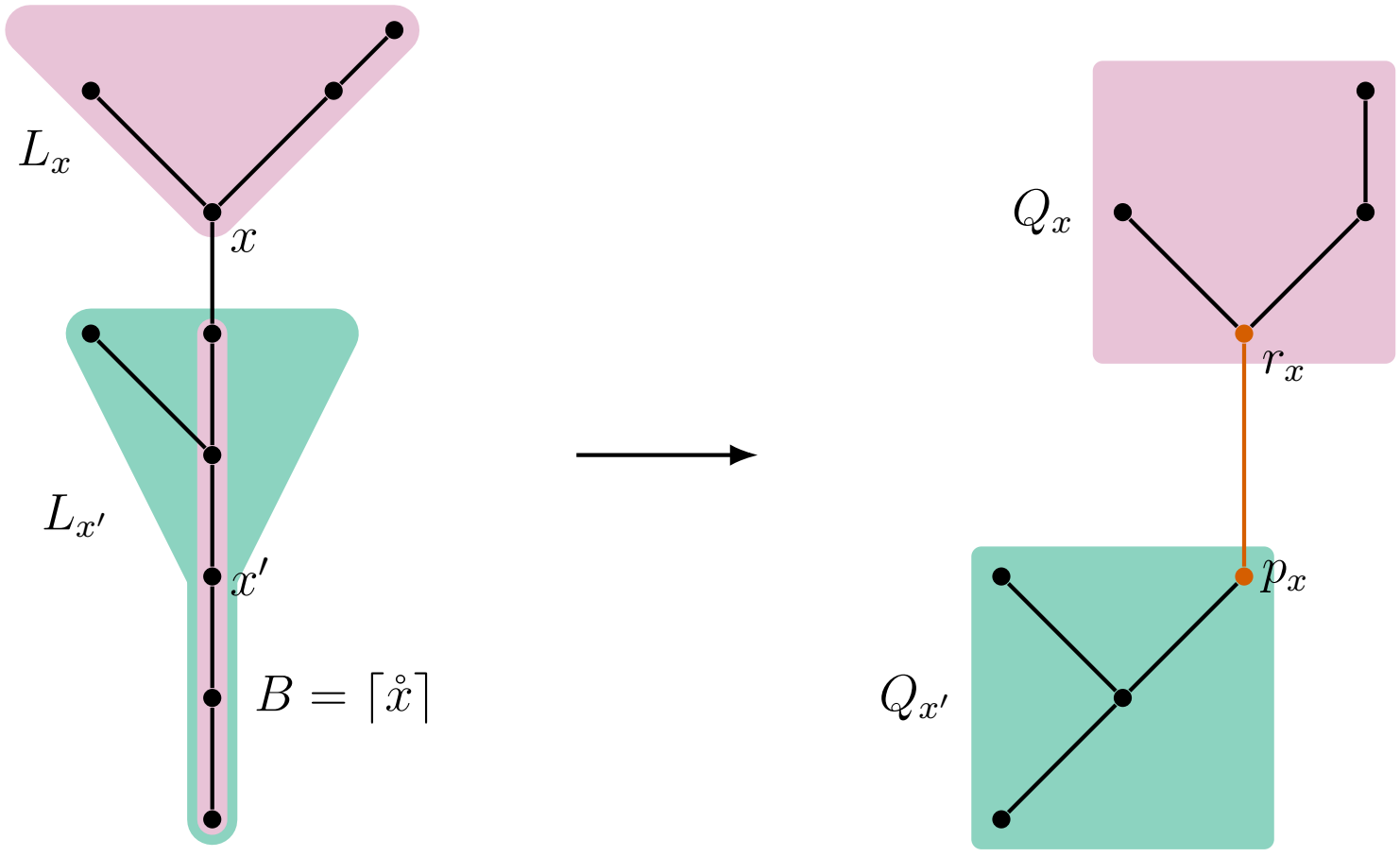

    We claim that $(Q,(W^x_q)_{x \in X, \; q \in V(Q_x)})$ is the desired tree-decomposition of $G$ into parts of size~${<\tau}$.
    First, \ref{it:TD1} is clear.
    For \ref{it:TD2}, note that an edge $vw$ of $G$ with $v <_T w$ lies in $L_{x_w}$, hence in a bag of $Q_{x_w}$.
    Finally, for \ref{it:TD3a} consider any vertex $v$ of $G$.
    By (i), the lollipops containing $v$ are $L_{x_v}$ and the $L_x$ with $x >_T v$.
    For any such $x$, the predecessor $x'$ is then comparable with $v$ in $T$.
    If $x' \leq_T v$, then $x' \leq_T x_v \leq_T x'$ by (i), so $x' = x_v$, and otherwise $x' >_T v$.
    Moreover, $v \in \downcl{\mathring{x}} \subseteq W^{x'}_{p_x}$ and $v \in \downcl{x} \subseteq W^x_{r_x}$.
    Thus the nodes of $Q$ containing $v$ are the non-empty connected sets $Q_x(v)$ for these $x$, linked by the edges $p_x r_x$ down to $Q_{x_v}(v)$ in finitely many steps. This is a connected subtree of $Q$, so we see that \ref{it:TD3a}  is satisfied.

    Finally, all bags are down-closed in $T$ and of size $< \tau$ by the choice of $(Q_x, \cW_x)$.
\end{proof}

\begin{proof}[Proof of \cref{thm:unobstructed-implies-small}]
    Recall the claim of \cref{thm:unobstructed-implies-small}:
    \begin{quote}
        \textit{Let $\tau$ be a regular uncountable cardinal.\\
        Then every $\tau$-unobstructed graph $G$ satisfies $\tw(G) \leq \tau$.}
    \end{quote}
    First, we may assume that $G$ is connected, by adding a new node with an empty bag and connecting it to one node in each of the trees of the tree-decompositions of the components.
    Then by \cref{lem:reduction_to_T-graphs_part1}, $G$ has a normal partition tree $(T, \cV)$ with bags of size $< \tau$.
    The $T$-graph $\dot{G}$ is a minor of $G$ and hence $\tau$-unobstructed, so by \cref{thm_mainimplication} it has a tree-decomposition into bags of size $< \tau$, and then so has $G$ by \cref{lem:reduction_to_T-graphs_part2}.
\end{proof}

\section{Proof of the lollipop decomposition theorem}\label{sec:lollipop-proof}

We now turn to the proof of the  lollipop decomposition theorem. We distinguish the cases whether $\kappa = |G|$ is regular or singular.

\subsection{The regular case}

\begin{lemma}\label{lem:S-stationary}
    Let $\kappa$ be a regular uncountable cardinal and $G$ be a graph such that $V(G) = \kappa$ and $G$ contains no type~II $\kappa$-obstruction as a subgraph.
    Then, the set
    \[
        S \coloneq \set{i < \kappa}{\cf(i) = \omega \text{ and some } j \geq i \text{ has cofinally many neighbours in } i}
    \]
    is not stationary in $\kappa$.
\end{lemma}

\begin{proof}
    The proof is similar to \cite{bowler2015colouring}*{p.5, second case}.
    For convenience, we provide the full details.
    Suppose for a contradiction that $S$ is stationary in $\kappa$.
    Let us fix for each $s \in S$ an $f(s) \geq s$ such that $f(s)$ has cofinally many neighbours in $s$.
    The set
    \[
        C = \set{i < \kappa}{f(s) < i \text{ for all } s \in S \cap i}
    \]
    is club in $\kappa$ by \ref{S4}, so the intersection $S' \coloneq S \cap C$ is stationary in $\kappa$.
    Let $(c_i \colon i < \kappa)$ be an enumeration of $S'$ in increasing order.
    Then for every $c_i$ we have that $d_i \coloneq f(c_i) \in [c_i, c_{i + 1})$ has cofinally many neighbours in $c_i$.
    So after swapping each $c_i$ with $d_i$ in the order of $\kappa$, we get a new well-order on $V(G)$ in order type $\kappa$ in which the stationary set $S'$ consists of cofinality-$\omega$ ordinals only.
    By design, the new vertices at positions in $S'$ now each have cofinally many neighbours below them, witnessing that $G$ contains a type~II $\kappa$-obstruction, a contradiction.
\end{proof}

\begin{proof}[Proof of \cref{thm:lollipop}, for regular $\kappa$]
    Let $\tau$, $G$, $T$ and $\kappa \coloneq |G| \geq \tau$ be as in \cref{thm:lollipop}, and suppose that $\kappa$ is regular.
    First, $|T| = \kappa$ as $T = V(G)$.
        For clarity, we will write $\leq_T$ for the tree order on $T$.
        As $|T| = \kappa$, $\kappa \geq \tau$ and $T$ has no $\tau$ chains (\cref{rem:no-tau-chains}), there exists by \cref{fact:wellorder} a well-order $\leq^*$ on $T$ in order type $\kappa$ extending $\leq_T$ (i.e.\ $\forall t, t' \in T \colon t \leq_T t' \then t \leq^* t'$).
        We identify $(T, \leq^*) = \kappa$, so in particular $V(G) = T = \kappa$.
        Consider
        \[
            S \coloneq \set{i < \kappa}{\cf_{\leq^*}(i) = \omega \text{ and some } j \geq^* i \text{ has $\leq^*$-cofinally many neighbours in } \downcl{\mathring{i}}_{\leq^*}}.
        \]

        As $G$ is type~II $\tau$-unobstructed and $\kappa \geq \tau$, it contains no type~II $\kappa$-obstruction.
        Therefore, \cref{lem:S-stationary} implies that $S$ is not stationary.

        Thus, there is a club $D \subseteq \kappa$ avoiding $S$.
        As $0 \notin S$, we may assume that $0 \in D$.
        Enumerate $D$ as $(d_i \colon i < \kappa)$ in $\leq^*$-increasing order.
        This sequence is continuous as $D$ is club and $d_0 = 0$.
    For all $i < \kappa$ let $T_i \coloneq \downcl{\mathring{d_i}}_{\leq^*}$.
    Now we have a continuous increasing sequence $(T_i \colon i < \kappa)$ of down-closed subsets of $T$ of size $< \kappa$ with $T = \bigcup_{i < \kappa} T_i$.
    Together with $T_0 = \downcl{\mathring{d_0}}_{\leq^*} = \emptyset$ and $\kappa$ being a limit, this implies
    \begin{align}\label{eq-T-slices-induction-start}
        T = \bigsqcup_{i < \kappa} T_{i + 1} \setminus T_i.
    \end{align}

    Let
    \[
        X \coloneq \set{t \in T}{\text{$t$ is a $\leq_T$-minimal element of $T_{i + 1} \setminus T_i$ for some $i < \kappa$}}
    \]
    and denote by $\leq_X$ the restriction of $\leq_T$ to $X$.

    Our next goal is to show that $X$ is a graph-theoretic tree (see \cref{clm:graph-theoretic} below).
    To this end we need the following technical claim, which gives a sufficient condition for an element to belong to $S$.

    \begin{clm}\label{clm:sandwich}
        Let $(c_n \colon n < \omega)$ be a strictly increasing sequence in $\kappa$.
        Let $t^* \in T$ and let $(t_n \colon n < \omega)$ be a $\leq_T$-cofinal sequence in $\downcl{\mathring{t^*}}_T$.
        Assume that for all $n < \omega$
        \begin{equation}\label{eq-sandwich-sandwich-lemma}
            c_n \leq^* t_n \leq^* c_{n + 1}.
        \end{equation}

        Let $c^* \coloneq {\sup}_{\leq^*} \set{c_n}{n < \omega}$.
        Then $c^* \in S$.
    \end{clm}

    \begin{proofofclaim}
        As $(c_n \colon n < \omega)$ is $\leq^*$-strictly increasing and $\leq^*$-cofinal in $c^*$, we have that $\cf(c^*) = \omega$.
        This establishes the first property of the set $S$.

        We now claim that $t^* \geq^* c^*$ and that $N(t^*) \cap \downcl{\mathring{c^*}}_{\leq^*} \subseteq \downcl{\mathring{c^*}}_{\leq^*}$ is $\leq^*$-cofinal.
        This will establish the second property of the set $S$, hence implying that $c^* \in S$.

        For all $n < \omega$ we have by \cref{eq-sandwich-sandwich-lemma} that $t^* \geq_T t_n \geq^* c_n$, so $t^* \geq^* c_n$ as $\leq^*$ extends $\leq_T$.
        As $c^* = {\sup}_{\leq^*} \set{c_n}{n < \omega}$, this proves $t^* \geq^* c^*$.

        Now we prove that $N(t^*) \cap \downcl{\mathring{c^*}}_{\leq^*} \subseteq \downcl{\mathring{c^*}}_{\leq^*}$ is $\leq^*$-cofinal.
        Let $x <^* c^*$.
        We have to show that there exists an element $y \in N(t^*) \cap \downcl{\mathring{c^*}}_{\leq^*}$ with $y \geq^* x$.
        By definition of $c^*$, there exists $n < \omega$ with $c_n \geq^* x$.
        By \cref{eq-sandwich-sandwich-lemma} we have $t_n \geq^* c_n$.
        As $t_n \in \downcl{\mathring{t^*}}_{\leq_T}$ and $G$ is a $T$-graph, there exists $y \in N(t^*) \cap \downcl{\mathring{t^*}}_{\leq_T}$ with $y \geq_T t_n$, so $y \geq^* t_n$.
        We now have an element $y \in N(t^*) \cap \downcl{\mathring{t^*}}_{\leq_T}$ with $y \geq^* t_n \geq^* c_n \geq^* x$.

        Thus, we are done, once we can show that $y \in \downcl{\mathring{c^*}}_{\leq^*}$.
        We have $y \in \downcl{\mathring{t^*}}_{\leq_T}$, i.e.\ $y <_T t^*$.
        As $(t_n \colon n < \omega)$ is a $\leq_T$-cofinal sequence in $\downcl{\mathring{t^*}}_{\leq_T}$, there exists $m < \omega$ such that $t_m \geq_T y$.
        By \cref{eq-sandwich-sandwich-lemma} we get $y \leq_T t_m \leq^* c_{m + 1} <^* c^*$, so $y <^* c^*$ as claimed.
    \end{proofofclaim}

    \begin{clm}\label{clm:graph-theoretic}
       The order-tree $X$ is graph-theoretic, i.e.\ there is no $\omega + 1$ chain in the order $\leq_X$.
    \end{clm}

    \begin{proofofclaim}
        Assume for a contradiction that there exists a $t^* \in X$ such that $\downcl{t^*}_X$ has order type $\omega + 1$ (see \cref{fig:slices}).
        Let $(t_n \colon n < \omega)$ be a $\leq_X$-strictly increasing enumeration of $\downcl{\mathring{t^*}}_X$.
        For all $n < \omega$, $t_n \in T$, so by \cref{eq-T-slices-induction-start} there exists $i_n < \kappa$ with $t_n \in T_{i_n + 1} \setminus T_{i_n}$.

        It is clear that $(i_n \colon n < \omega)$ is strictly increasing.
            We claim that $(t_n \colon n < \omega)$ is $\leq_T$-cofinal in $\downcl{\mathring{t^*}}_T$.
        Let $t \in \downcl{\mathring{t^*}}_T$.
        By \cref{eq-T-slices-induction-start} there exists $i < \kappa$ such that $t \in T_{i + 1} \setminus T_i$.
        Now $(T_{i + 1} \setminus T_i) \cap \downcl{\mathring{t^*}}_T \neq \emptyset$.
        The $\leq_T$-minimal element of $(T_{i + 1} \setminus T_i) \cap \downcl{t}$ is also a $\leq_T$-minimal element of $T_{i + 1} \setminus T_i$.
        So there exists $n < \omega$ with $t_n \in (T_{i + 1} \setminus T_i) \cap \downcl{\mathring{t^*}}_X$.
        Then $t_{n + 1} \in \downcl{\mathring{t^*}}_X \setminus T_{i + 1}$, so $t <_T t_{n + 1}$ as desired.

        We will get a contradiction by showing that $D \cap S \neq \emptyset$.
        We want to apply \cref{clm:sandwich} to $(d_{i_n} \colon n < \omega)$, $t^*$ and $(t_n \colon n < \omega)$.
        First, $(d_{i_n} \colon n < \omega)$ is a $\leq^*$-strictly increasing sequence.
        Next, $t^* \in T$ and $(t_n \colon n < \omega)$ is $\leq_T$-cofinal in $\downcl{\mathring{t^*}}_T$.
        Finally, for all $n < \omega$, we have that $t_n \in T_{i_n + 1} \setminus T_{i_n} = \downcl{\mathring{d_{i_n + 1}}}_{\leq^*} \setminus \downcl{\mathring{d_{i_n}}}_{\leq^*}$ implies $d_{i_n} \leq^* t_n \leq^* d_{i_n + 1} \leq^* d_{i_{n + 1}}$ as $i_n + 1 \leq i_{n + 1}$.
        Hence, $d^* \coloneq \sup_{\leq^*} \set{d_{i_n}}{n < \omega} \in S$.

        As $D$ is club, we also have $d^* \in D$.
        Hence $d^* \in D \cap S$, contradicting the assumption $D \cap S = \emptyset$.
    \end{proofofclaim}

    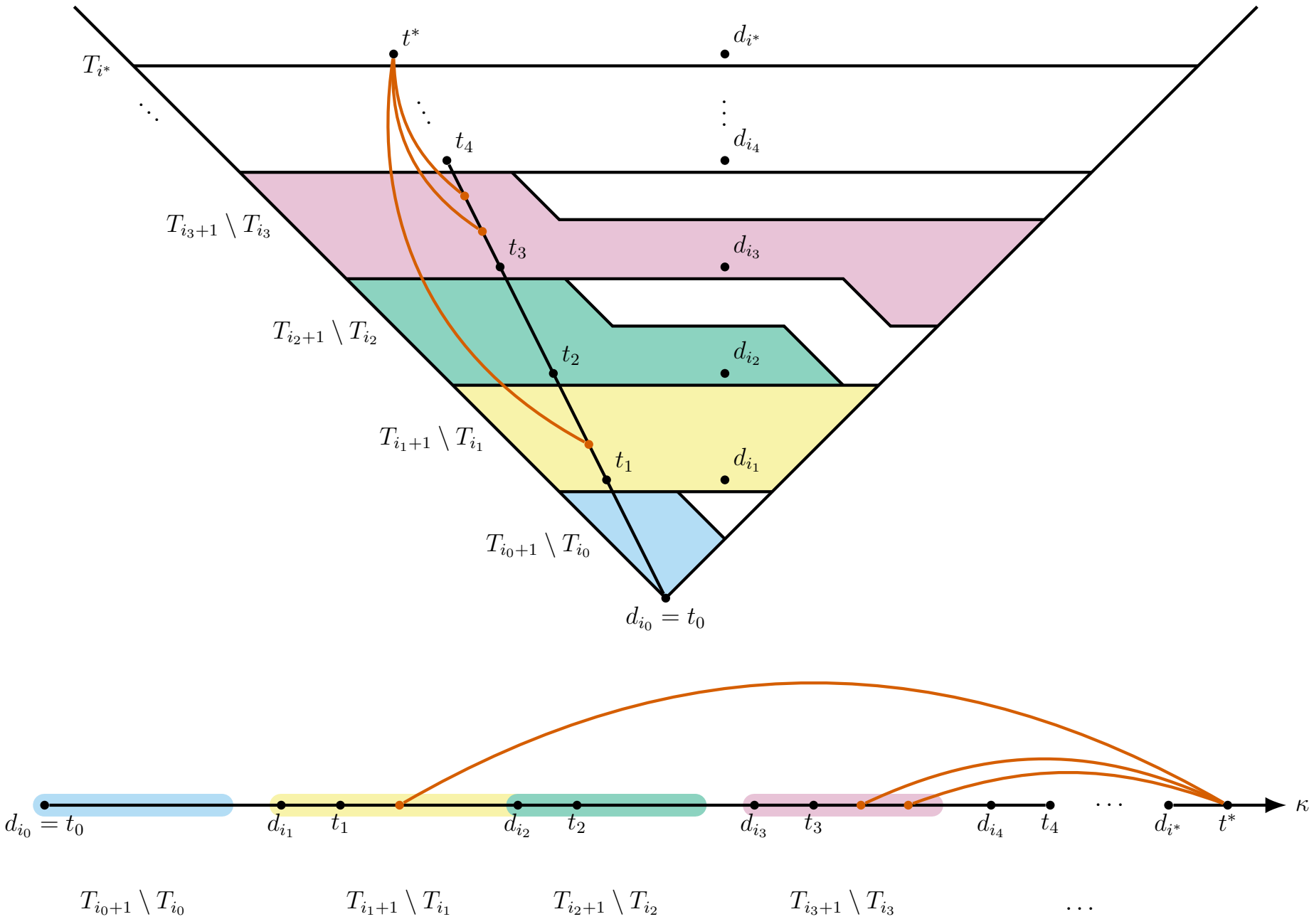
\begin{figure}[htb]
        \centering
        \input{figures/slices}
        \caption{The situation in \cref{clm:graph-theoretic} in the tree order $\leq_T$ and in the well-order $\leq^*$.}
        \label{fig:slices}
    \end{figure}

    Now it is straightforward to define the desired lollipop decomposition.
    For all $x \in X$, there exists $i_x < \kappa$ such that $x \in T_{i_x + 1} \setminus T_{i_x}$ by \cref{eq-T-slices-induction-start}.
    For all $x \in X$ let $W_x \coloneq \upcl{x}_{\leq_T} \cap T_{i_x + 1}$.
    The set $\set{W_x}{x \in X}$ is a partition of $T$.
    Define $L_x \coloneq \downcl{W_x}$ (see \cref{fig:slice-lollipops}).
    Then, $(L_x \colon x \in X)$ is a lollipop decomposition of $T$.
    Clearly, since for every $x \in X$ the set $T_{i_x + 1}$ has size $< \kappa$, also $|L_x| \leq |T_{i_x + 1}| < \kappa$.\qedhere

    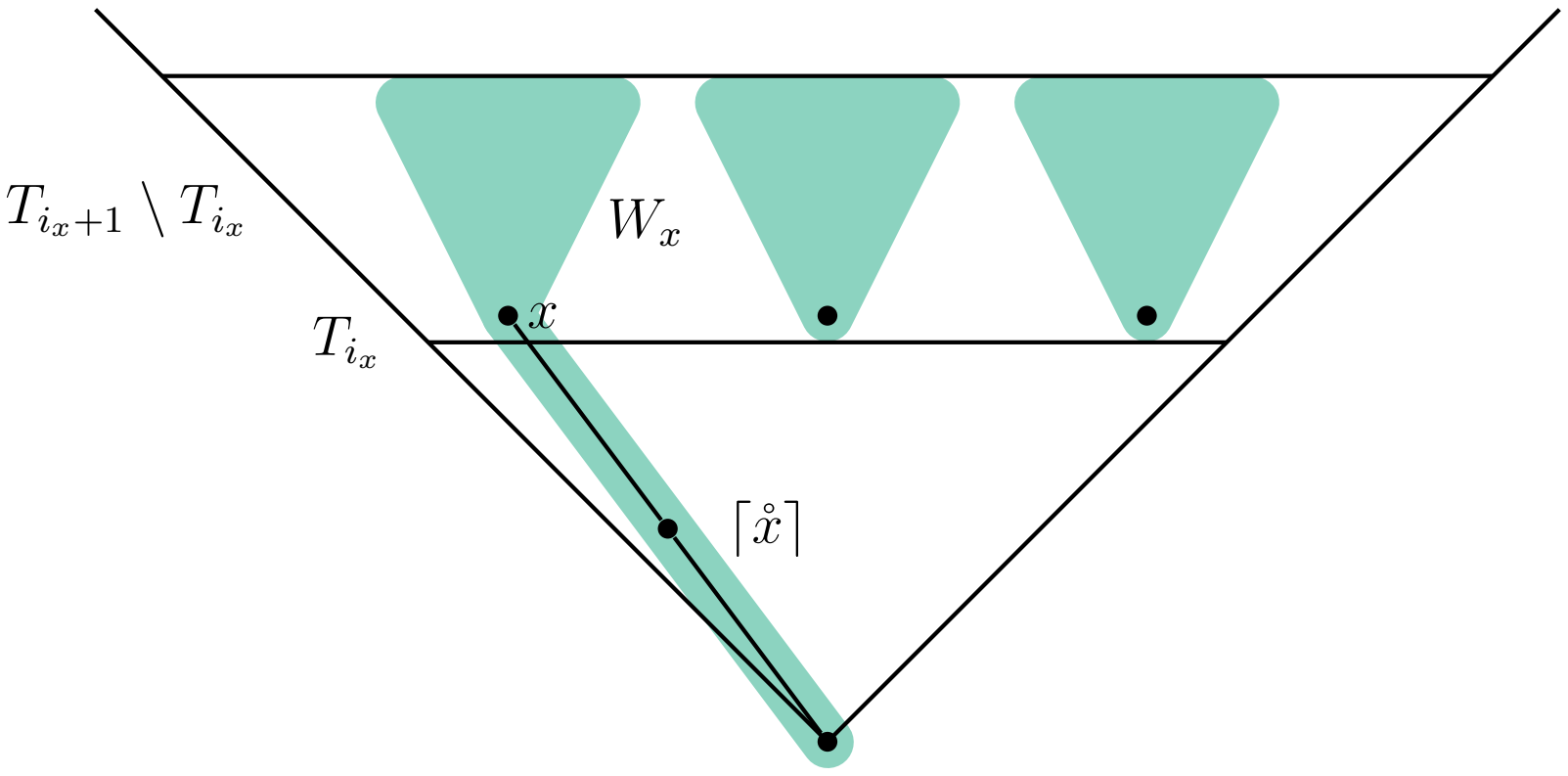
\begin{figure}[htb]
        \centering
        \input{figures/slice-lollipops}
        \caption{A lollipop decomposition $L_x = \downcl{W_x}$ that consists of $W_x$, a ``component'' of $T_{i_x + 1} \setminus T_{i_x}$ with the  $\leq_T$-minimal element $x$, and
        its stick $\downcl{\mathring{x}}$.}
        \label{fig:slice-lollipops}
    \end{figure}
\end{proof}

\subsection{The singular case}

This section is a typical singular compactness argument with the same structure as \cite{bowler2015colouring}.

\begin{lemma}[$\omega$-closed union lemma]\label{closed_union_lemma}
    Let $T$ be an order tree, and let $(S_i \colon i < \omega_1)$ be an increasing sequence of $\omega$-closed subsets of $T$.
    Then $S = \bigcup_{i < \omega_1} S_i$ is $\omega$-closed as well.
\end{lemma}

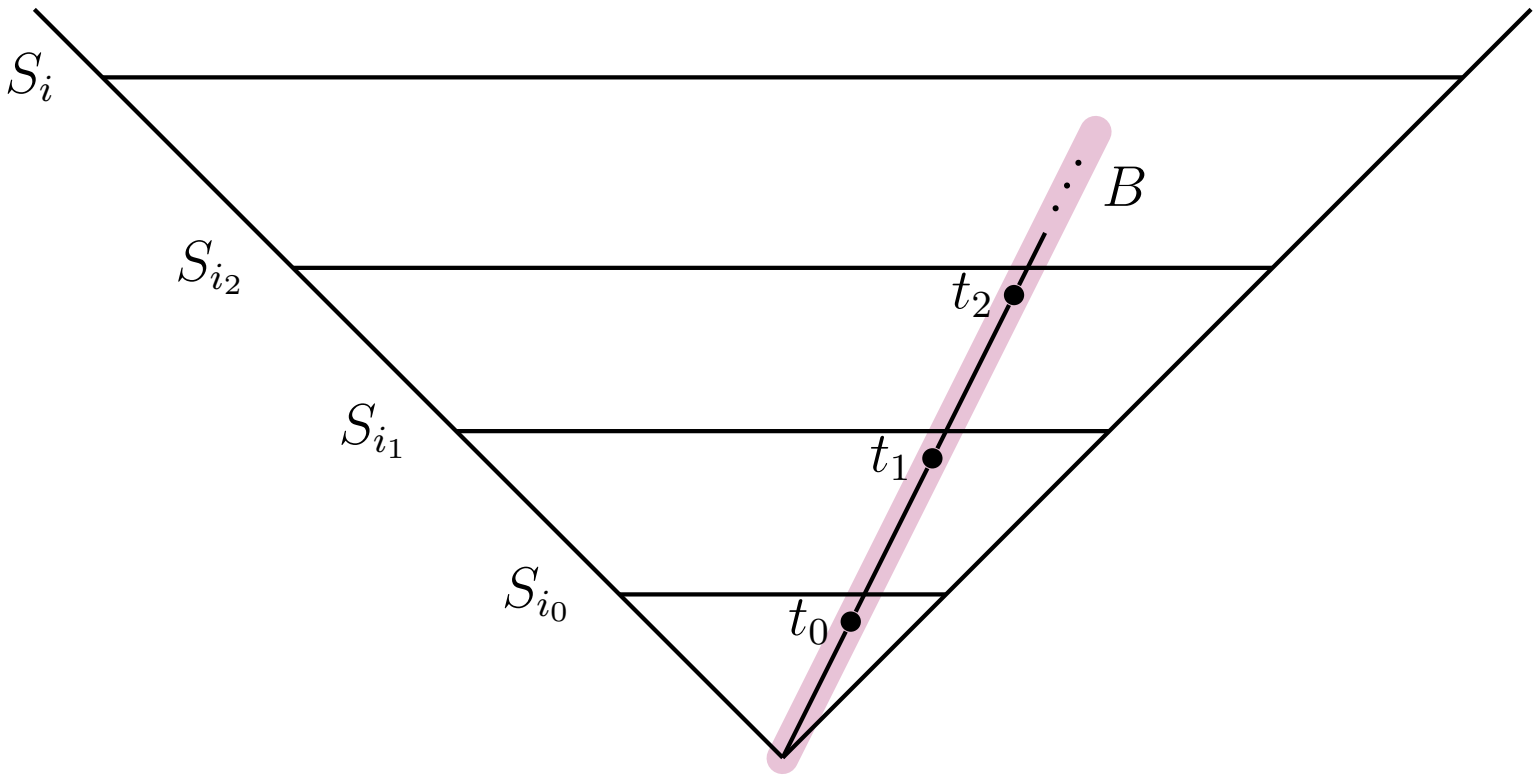
\begin{figure}[htb]
    \centering
    \input{figures/closed-union}
    \caption{A cofinality-$\omega$ branch $B$ of $S = \bigcup_{i < \omega_1} S_i$ has a cofinal sequence $(t_n \colon n < \omega)$, and each $t_n$ already lies in some $S_{i_n}$.}
    \label{fig:closed-union}
\end{figure}

\begin{proof}
    As all $(S_i \colon i < \omega_1)$ are $\omega$-closed, they are in particular down-closed subsets of $T$.
    Hence, $S \subseteq T$ is down-closed as well.

    We are left to show that every cofinality-$\omega$ branch of $S$ is already a branch of $T$.
    Let $B$ be a cofinality-$\omega$ branch of $S$.
    Let $(t_n \colon n < \omega)$ be a cofinal sequence in $B$.
    As $B \subseteq S = \bigcup_{i < \omega_1} S_i$, we can choose for every $n < \omega$ an $i_n < \omega_1$ such that $t_n \in S_{i_n}$ (see \cref{fig:closed-union}).
    Let $i \coloneq \sup \set{i_n}{n < \omega}$.
    As $i_n < \omega_1$ for all $n < \omega$ and $\cf(\omega_1) = \omega_1 > \omega$, we have $i < \omega_1$.
    Hence, $B = \bigcup_{n < \omega} \downcl{t_n} \subseteq \bigcup_{n < \omega} S_{i_n} \subseteq S_i$.
    Thus, $B$ is a cofinality-$\omega$ branch of $S_i$.
    As $S_i$ is $\omega$-closed, this implies that $B$ is a branch of $T$ as claimed.
\end{proof}

\begin{lemma}[$\omega$-closed decomposition lemma]\label{closed-decomposition-lemma}
    Let $\tau$ be a regular uncountable cardinal.
    Let $G$ be a $\tau$-unobstructed $T$-graph of singular size $\kappa \coloneq |G| > \tau$.
    Then there exists a continuous increasing sequence $(T_i \colon i < \cf(\kappa))$ of $\omega$-closed subsets of $T$ of size $< \kappa$ with $T = \bigcup_{i < \cf(\kappa)} T_i$.
\end{lemma}

\begin{proof}
    First, $|T| = \kappa$ as $T = V(G)$.
    So we can enumerate $T$ as $(t_i \colon i < \kappa)$.
    Since $\kappa > \tau$, we can fix a continuous increasing sequence $(\kappa_i \colon i < \cf(\kappa))$ of cardinals with limit $\kappa$, where $\kappa_0 > \cf(\kappa)$ is uncountable and $\kappa_0 \geq \tau$.
    We will recursively build a family
    \[
        (S_{i, j} \colon i < \cf(\kappa),\ j < \omega_1)
    \]
    of $\omega$-closed subsets of $T$, where $S_{i, j}$ is of size $\kappa_i$.
    This will be done by a nested recursion on $i$ and $j$ as follows.
    When we come to choose $S_{i, j}$, we assume that we have already chosen all $S_{i', j'}$ with $j' < j$, or with both $j' = j$ and $i' < i$.
    Whenever we have just selected $S_{i, j}$, we immediately fix an arbitrary enumeration $(t^k_{i, j} \colon k < \kappa_i)$ of $S_{i, j}$.
    For all $i < \cf(\kappa)$ and $j < \omega_1$ we impose the following conditions on this construction (see \cref{fig:singular-recursion}).
    \begin{enumerate}[label=(\arabic*)]
        \item\label{it-1-singular-closed-decomposition-lemma} $\set{t_k}{k < \kappa_i} \subseteq S_{i, 0}$,
        \item\label{it-2-singular-closed-decomposition-lemma} $\bigcup \set{S_{i', j'}}{i' \leq i, j' \leq j} \subseteq S_{i, j}$ and
        \item\label{it-3-singular-closed-decomposition-lemma} $\set{t^k_{i', j}}{k < \kappa_i} \subseteq S_{i, j + 1}$ for all $i'$ with $i < i' < \cf(\kappa)$.
    \end{enumerate}

    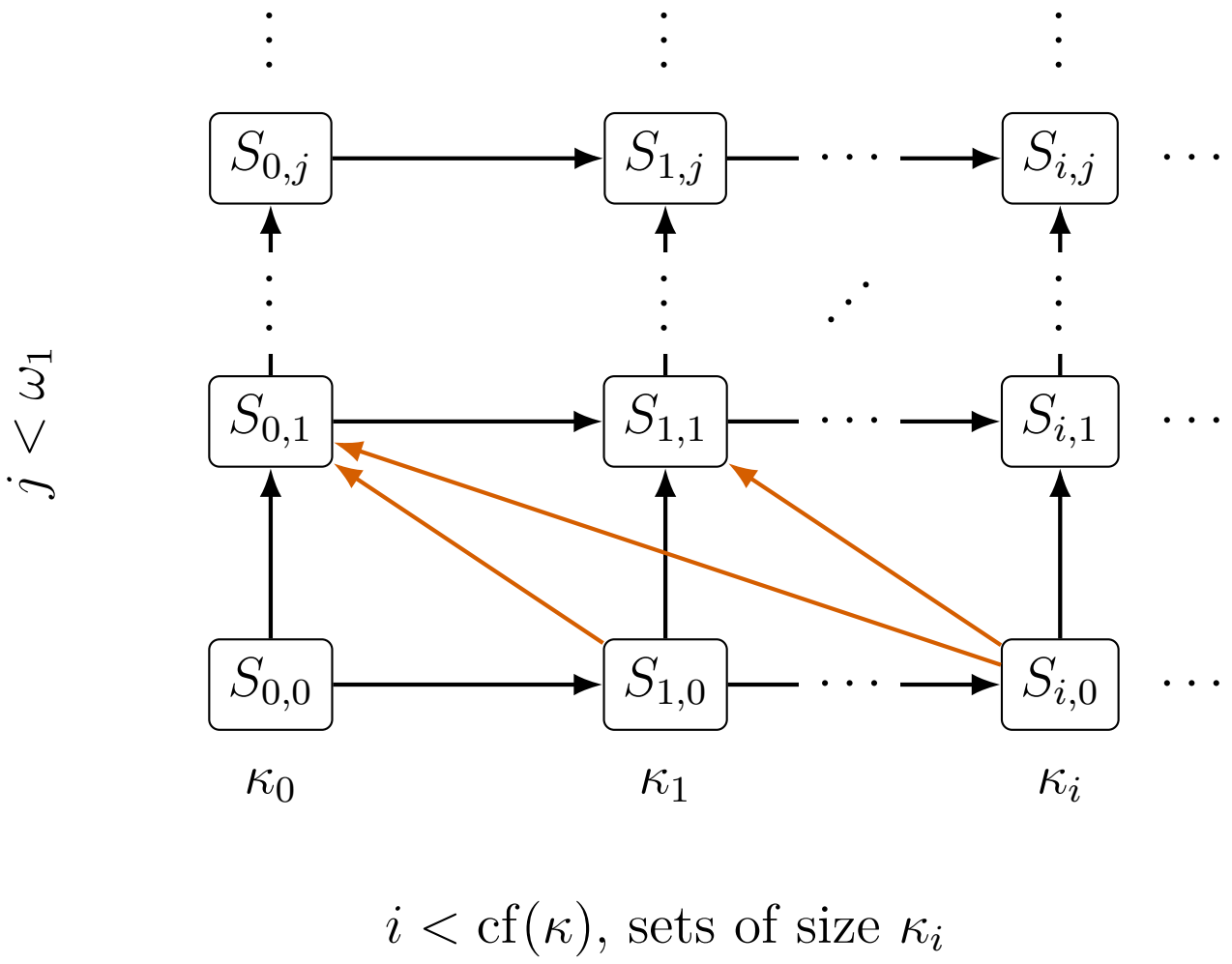
\begin{figure}[htb]
        \centering
        \input{figures/singular-recursion}
        \caption{Diagram to visualise the nested recursion.
        Black arrows belong to \ref{it-2-singular-closed-decomposition-lemma}, and orange arrows belong to \ref{it-3-singular-closed-decomposition-lemma}.}
        \label{fig:singular-recursion}
    \end{figure}

    Let $i < \cf(\kappa)$ and $j < \omega_1$.
    The three conditions specify some set $U \subseteq T$ which must appear in $S_{i, j}$.
    Since $\kappa_i \geq \kappa_0 > \cf(\kappa)$, we have that $U$ is of size $\kappa_i$.
    Since $\kappa_i \geq \kappa_0 \geq \tau$, we can apply \cref{closure_lemma} to $U$ and obtain $S_{i, j}$ such that $U \subseteq S_{i, j}$, $|S_{i, j}| = |U| = \kappa_i$ and $S_{i, j}$ is $\omega$-closed.
    This completes our recursive construction.

    We claim that
    \begin{enumerate}[label=(\arabic*)]
        \setcounter{enumi}{3}
        \item\label{it-4-singular-closed-decomposition-lemma} $S_{\ell, j} \subseteq \bigcup_{i < \ell} S_{i, j + 1}$ for all limits $\ell < \cf(\kappa)$ and all $j < \omega_1$.
    \end{enumerate}
    Indeed, since $\kappa_\ell = \sup \set{\kappa_i}{i < \ell}$ by continuity of our cardinal sequence, it follows that $S_{\ell, j} = \set{t^k_{\ell, j}}{k < \kappa_\ell} = \bigcup_{i < \ell} \set{t^k_{\ell, j}}{k < \kappa_i} \subseteq \bigcup_{i < \ell} S_{i, j + 1}$ by \ref{it-3-singular-closed-decomposition-lemma}.

    Now for all $i < \cf(\kappa)$, the set $T_i \coloneq \bigcup_{j < \omega_1} S_{i, j}$ is $\omega$-closed by \cref{closed_union_lemma} and $|T_i| = |\bigcup_{j < \omega_1} S_{i, j}| \leq \aleph_1 \cdot \kappa_i = \kappa_i < \kappa$ which shows $|T_i| < \kappa$ and $T_i$ is $\omega$-closed.
    Further, the sequence $(T_i \colon i < \cf(\kappa))$ is continuous by \ref{it-4-singular-closed-decomposition-lemma}, increasing by \ref{it-2-singular-closed-decomposition-lemma} and $T = \bigcup_{i < \cf(\kappa)} T_i$ by \ref{it-1-singular-closed-decomposition-lemma}.
\end{proof}

\begin{proof}[Proof of \cref{thm:lollipop}, for singular $\kappa$]
    By \cref{closed-decomposition-lemma}, there exists a continuous increasing sequence $(T_i \colon i < \cf(\kappa))$ of $\omega$-closed subsets of $T$, where all $T_i$ have size $< \kappa$ and their union is $T$. We may assume that $T_0 = \emptyset$.

    We then define the slices, the tree $X$, and the pieces $W_x$ from this sequence exactly as in the regular case. We will show below that $X$ is again a graph-theoretic tree without increasing $\omega+1$ chains.
    Then, as before, $(L_x \colon x \in X)$ is a lollipop decomposition of $T$ into lollipops of size $|L_x| \leq |T_{i_x + 1}| < \kappa$.

    So it remains to prove that $X$ has no $\omega + 1$ chain, and this is where the $\omega$-closedness of the subtrees $T_i$ is used.

    Suppose for a contradiction that $t_0 <_T t_1 <_T \cdots <_T t^*$ is an $\omega + 1$ chain in $X$, and write $i_n$ or $i_{t^*}$ for the index in $\cf(\kappa)$ with $t_n \in T_{i_n + 1} \setminus T_{i_n}$ or $t^* \in T_{i_{t^*} + 1} \setminus T_{i_{t^*}}$, respectively.

    As in \cref{clm:graph-theoretic} of the regular case (whose argument used only that the $T_i$ are down-closed), we know that $i_n < i_{n + 1}$ and $i_n < i_{t^*}$ for all $n \in \mathbb{N}$.
    Hence $\ell \coloneq \sup_n i_n$ is a limit ordinal with $\ell \leq i_{t^*} < \cf(\kappa)$, and $i_n + 1 < \ell$ for all $n \in \mathbb{N}$.

    Let $C \coloneq \bigcup_n \downcl{t_n}$.
    Then $C$ is a down-closed chain in $T$ of cofinality $\omega$, as the $t_n$ are strictly increasing and cofinal in it, and $C \subseteq \downcl{\mathring{t^*}}$.
    Since $\downcl{t_n} \subseteq T_{i_n + 1} \subseteq T_\ell$ for every $n$, we have $C \subseteq T_\ell$.
    But $t^* \notin T_\ell$, because $T_\ell \subseteq T_{i_{t^*}}$ and $t^* \notin T_{i_{t^*}}$.

    So we are in the situation where $C$ is a cofinality-$\omega$ chain of $T_\ell$, and $t^* \in T$ lies above it.
    Since $T_\ell$ is $\omega$-closed, we conclude that some $s \in T_\ell$ lies above $C$ as well.
    By continuity we have $T_\ell = \bigcup_{j < \ell} T_j$, so $s \in T_j$ for some $j < \ell$, and then $C \subseteq \downcl{\mathring{s}} \subseteq T_j$ as $T_j$ is down-closed.
    In particular $t_n \in T_j$ and hence $i_n < j$ for all $n$, so $\ell = \sup_n i_n \leq j < \ell$, a contradiction.
\end{proof}

\bibliographystyle{plain}
\bibliography{reference}

\end{document}

%% file: tikzstyle.tex
\usepackage{tikz}
\usetikzlibrary{arrows.meta, backgrounds, fit}

\definecolor{okorange}{RGB}{230,159,0}
\definecolor{okskyblue}{RGB}{86,180,233}
\definecolor{okgreen}{RGB}{0,158,115}
\definecolor{okyellow}{RGB}{240,228,66}
\definecolor{okblue}{RGB}{0,114,178}
\definecolor{okvermillion}{RGB}{213,94,0}
\definecolor{okpurple}{RGB}{204,121,167}
\colorlet{oktintorange}{okorange!45}
\colorlet{oktintskyblue}{okskyblue!45}
\colorlet{oktintgreen}{okgreen!45}
\colorlet{oktintyellow}{okyellow!45}
\colorlet{oktintblue}{okblue!45}
\colorlet{oktintvermillion}{okvermillion!45}
\colorlet{oktintpurple}{okpurple!45}

\tikzset{
    vertex/.style={circle, fill, inner sep=1.5pt},
    edge/.style={draw=black, line width=0.8pt},
    arrow/.style={edge, -{Latex[length=2mm]}},
    highlight/.style={line width=6pt, line cap=round, line join=round, shorten <=-0.1pt, oktintpurple},
    hull/.style={highlight, line width=10pt, oktintgreen},
    box/.style={draw=black, rounded corners=2pt, inner sep=4pt, align=center},
    region/.style={box, draw=none, fill=oktintskyblue},
    every picture/.append style={transform shape},
}

%% file: figures/obstructions.tex
\begin{tikzpicture}[scale=0.9]
    % Type I: the neighbourhoods of three vertices of B, overlapping but pairwise
    % distinct, inside the smaller side A; the middle one is set off to the left, so
    % that their sides do not line up
    \node[box, inner sep=0pt, fit={(-0.2, 0.2) (0.4, 1.2)}] (na) {};
    \node[box, inner sep=0pt, fit={(-0.3, -0.5) (0.3, 0.5)}] (nb) {};
    \node[box, inner sep=0pt, fit={(-0.2, -1.2) (0.4, -0.2)}] (nc) {};
    \node[box, fit={(-0.4, 1.5) (0.5, -1.5)}] (abox) {};

    % The larger side B, of which three vertices are drawn; each takes the colour
    % of its neighbourhood, as the two correspond one to one
    \node[box, fit={(2.6, 1.9) (3.4, -1.9)}] (bbox) {};
    \node[vertex, fill=okblue] (b1) at (3, 1.2) {};
    \node[vertex, fill=okpurple] (b2) at (3, 0.4) {};
    \node[vertex, fill=okorange] (b3) at (3, -0.4) {};
    \node[rotate=90] at (3, -1.2) {${\cdots}$};

    % Each vertex of B sends its countably many edges into its own neighbourhood,
    % so the whole cone is shaded rather than any single edge drawn; each
    % neighbourhood is shaded together with its cone, and the tints multiply, so
    % that the overlaps show (the blend mode needs a scope of its own inside the
    % background layer)
    \begin{scope}[on background layer]
        \begin{scope}[blend mode=multiply, rounded corners=2pt]
            \fill[oktintblue] (na.north west) -- (na.north east) -- (b1.center) -- (na.south east) -- (na.south west) -- cycle;
            \fill[oktintpurple] (nb.north west) -- (nb.north east) -- (b2.center) -- (nb.south east) -- (nb.south west) -- cycle;
            \fill[oktintorange] (nc.north west) -- (nc.north east) -- (b3.center) -- (nc.south east) -- (nc.south west) -- cycle;
        \end{scope}
    \end{scope}

    % The names of the two sides, each directly below its side
    \node[anchor=north] at (abox.south) {$A$};
    \node[anchor=north] at (bbox.south) {$B$};

    % Type II: the well-order on kappa
    \begin{scope}[shift={(5, 0)}]
        \draw[arrow] (0, 0) -- (8, 0);
        \node[fill=white] at (7, 0) {${\cdots}$};

        % The vertices of G; those of the stationary set S are marked
        \node[vertex] (v0) at (0, 0) {};
        \node[vertex] (v1) at (1, 0) {};
        \node[vertex] (v2) at (2, 0) {};
        \node[vertex, fill=okvermillion] (s) at (3, 0) {};
        \node[vertex] (v4) at (4, 0) {};
        \node[vertex] (v5) at (5, 0) {};
        \node[vertex, fill=okvermillion] (s2) at (6, 0) {};

        % The lower neighbours of s and of s', cofinal below them
        \draw[edge, okvermillion] (s) to[bend right=45] (v0);
        \draw[edge, okvermillion] (s) to[bend right=35] (v1);
        \draw[edge, okvermillion] (s) to[bend right=25] (v2);
        \draw[edge, okvermillion] (s2) to[bend right=45] (v1);
        \draw[edge, okvermillion] (s2) to[bend right=35] (v2);
        \draw[edge, okvermillion] (s2) to[bend right=25] (v4);
        \draw[edge, okvermillion] (s2) to[bend right=15] (v5);

        \node[anchor=north] at (v0) {$0$};
        \node[anchor=north] at (s) {$s$};
        \node[anchor=north] at (s2) {$s'$};
        \node[anchor=west] at (8, 0) {$\kappa$};
    \end{scope}
\end{tikzpicture}

%% file: figures/T-graph.tex
\begin{tikzpicture}[scale=0.8]
    % The part of the order tree T below the first limit height
    \node[vertex] (r) at (0, 0) {};
    \node[vertex] (a) at (-2, 1) {};
    \node[vertex] (b) at (0, 1) {};
    \node[vertex] (c) at (2, 1) {};
    \node[vertex] (aa) at (-2.5, 2) {};
    \node[vertex] (ab) at (-1.5, 2) {};
    \node[vertex] (ba) at (-0.5, 2) {};
    \node[vertex] (bb) at (0.5, 2) {};
    \node[vertex] (ca) at (1.5, 2) {};
    \node[vertex] (cb) at (2.5, 2) {};
    \node[vertex] (aaa) at (-2.5, 3) {};
    \node[vertex] (bba) at (0.5, 3) {};
    \node[vertex] (cba) at (2.5, 3) {};

    \draw[edge] (r) -- (a);
    \draw[edge] (r) -- (b);
    \draw[edge] (r) -- (c);
    \draw[edge] (a) -- (aa);
    \draw[edge] (a) -- (ab);
    \draw[edge] (b) -- (ba);
    \draw[edge] (b) -- (bb);
    \draw[edge] (c) -- (ca);
    \draw[edge] (c) -- (cb);
    \draw[edge] (aa) -- (aaa);
    \draw[edge] (bb) -- (bba);
    \draw[edge] (cb) -- (cba);

    % Two points of limit height; each branch below them ends in an ellipsis, as
    % a point of limit height has no lower neighbour in T
    \node[vertex, fill=okgreen] (alim) at (-2.5, 5) {};
    \node[vertex, fill=okgreen] (clim) at (2.5, 5) {};
    \node[vertex] (clima) at (2.5, 6) {};
    \draw[edge] (aaa) -- (-2.5, 4.7);
    \draw[edge] (cba) -- (2.5, 4.7);
    \draw[edge] (clim) -- (clima);
    \node[rotate=90, fill=white] at (-2.5, 4.5) {${\cdots}$};
    \node[rotate=90, fill=white] at (2.5, 4.5) {${\cdots}$};

    \begin{scope}[on background layer]
        % The level of the points at limit height
        \draw[edge, okgreen, dashed] (-3.5, 5) -- (3.5, 5);
    \end{scope}
    \node[anchor=west] at (3.5, 5) {points of limit height};

    \node[anchor=north] at (r) {$r$};

    % The edges of G, which always join comparable points
    \draw[edge, okvermillion] (alim) to[bend right=25] (aaa);
    \draw[edge, okvermillion] (alim) to[bend right=30] (aa);
    \draw[edge, okvermillion] (alim) to[bend right=50] (a);
    \draw[edge, okvermillion] (clim) to[bend left=30] (cba);
    \draw[edge, okvermillion] (clim) to[bend left=40] (cb);
    \draw[edge, okvermillion] (clima) to[bend left=50] (c);
    \draw[edge, okvermillion] (r) to[bend left=25] (ab);
    \draw[edge, okvermillion] (b) to[bend right=45] (bba);
\end{tikzpicture}

%% file: figures/normal-partition-tree.tex
\begin{tikzpicture}[scale=0.85]
    % The graph G
    \node[vertex] (v0) at (0, 0) {};
    \node[vertex] (v1) at (0, 1) {};
    \node[vertex] (v2) at (0, 2) {};
    \node[vertex] (u) at (1.5, 2) {};
    \draw[edge] (v0) -- (v1) -- (v2);
    \draw[edge] (v1) -- (u);

    % The part at limit height
    \node[vertex] (w0) at (0, 4) {};
    \node[vertex] (w1) at (0.5, 4.5) {};
    \node[vertex] (w2) at (-0.5, 4.5) {};
    \node[vertex] (w3) at (0, 5) {};
    \node[vertex] (w4) at (1.5, 5) {};
    \node[vertex] (w5) at (1, 4) {};
    \draw[edge] (w0) -- (w2) -- (w3) -- (w1) -- (w5);
    \draw[edge] (w2) -- (w1);
    \draw[edge] (w1) -- (w4);

    % The edges continuing above V_{t_2}, which end below the limit part
    \draw[edge] (v2) -- (0, 3.5);
    \node[rotate=90, fill=white] at (0, 3.3) {${\cdots}$};

    % The edges reaching back cofinally from that part
    \draw[edge, okvermillion] (w1) to[bend left=10] (v2);
    \draw[edge, okvermillion] (w5) to[bend left=15] (v1);
    \draw[edge, okvermillion] (w4) to[bend left=20] (v0);
    \draw[edge, okvermillion] (u) to[bend left=20] (v0);

    \begin{scope}[on background layer]
        \node[region, fit={(v0)}] (v0bag) {};
        \node[region, fit={(v1)}] (v1bag) {};
        \node[region, fit={(v2)}] (v2bag) {};
        \node[region, fit={(u)}] (ubag) {};
        \node[region, fit={(w0) (w1) (w2) (w3) (w4) (w5)}] (wbag) {};
    \end{scope}

    \node[anchor=east] at (v0bag.west) {$V_{t_0}$};
    \node[anchor=east] at (v1bag.west) {$V_{t_1}$};
    \node[anchor=east] at (v2bag.west) {$V_{t_2}$};
    \node[anchor=west] at (ubag.east) {$V_{t'}$};
    \node[anchor=east] at (wbag.west) {$V_{t_\omega}$};

    \draw[arrow] (3.5, 2.5) -- node[anchor=south] {$\cdot / \cV$} (5, 2.5);

    % The contraction minor, which is a T-graph
    \begin{scope}[shift={(6.5, 0)}]
        \node[vertex] (s0) at (0, 0) {};
        \node[vertex] (s1) at (0, 1) {};
        \node[vertex] (s2) at (0, 2) {};
        \node[vertex] (su) at (1.5, 2) {};
        \node[vertex] (sw) at (0, 4) {};
        \draw[edge] (s0) -- (s1) -- (s2);
        \draw[edge] (s1) -- (su);
        \draw[edge] (s2) -- (0, 3.5);
        \node[rotate=90, fill=white] at (0, 3.3) {${\cdots}$};

        \draw[edge, okvermillion] (sw) to[bend left=20] (s2);
        \draw[edge, okvermillion] (sw) to[bend left=25] (s1);
        \draw[edge, okvermillion] (sw) to[bend left=30] (s0);
        \draw[edge, okvermillion] (su) to[bend left=20] (s0);

        \node[anchor=east] at (s0) {$t_0$};
        \node[anchor=east] at (s1) {$t_1$};
        \node[anchor=east] at (s2) {$t_2$};
        \node[anchor=west] at (su) {$t'$};
        \node[anchor=east] at (sw) {$t_\omega$};
    \end{scope}
\end{tikzpicture}

%% file: figures/slices.tex
\begin{tikzpicture}[scale=0.55]
    % Order tree
    \draw[edge] (0, 0) -- (-10, 10);
    \draw[edge] (0, 0) -- (10, 10);

    % T_{i_n} and T_{i^*}
    \draw[edge] (-1.8, 1.8) -- (1.8, 1.8);
    \draw[edge] (-3.6, 3.6) -- (3.6, 3.6);
    \draw[edge] (-5.4, 5.4) -- (3, 5.4) -- (3.8, 4.6) -- (4.6, 4.6);
    \draw[edge] (-7.2, 7.2) -- (7.2, 7.2);
    \draw[edge] (-9, 9) -- (9, 9);

    % T_{i_n + 1}
    \draw[edge] (0.2, 1.8) -- (1, 1);
    \draw[edge] (-1.7, 5.4) -- (-0.9, 4.6) -- (2, 4.6) -- (3, 3.6);
    \draw[edge] (-2.6, 7.2) -- (-1.8, 6.4) -- (6.4, 6.4);

    % d_{i_n}
    \node[vertex] (t0) at (0, 0) {};
    \node[vertex] (d1) at (1, 2) {};
    \node[vertex] (d2) at (1, 3.8) {};
    \node[vertex] (d3) at (1, 5.6) {};
    \node[vertex] (d4) at (1, 7.4) {};
    \node[vertex] (dstar) at (1, 9.2) {};
    \node[rotate=90] at (1, 8.2) {${\cdots}$};

    % Chain below t^*
    \node[vertex] (ts) at (-4.6, 9.2) {};
    \node[vertex] (t1) at (-1, 2) {};
    \node[vertex] (t2) at (-1.9, 3.8) {};
    \node[vertex] (t3) at (-2.8, 5.6) {};
    \node[vertex] (t4) at (-3.7, 7.4) {};
    \draw[edge] (t0) -- (t4);
    \node[vertex, fill=okvermillion] (y1) at (-1.3, 2.6) {};
    \node[vertex, fill=okvermillion] (y2) at (-3.1, 6.2) {};
    \node[vertex, fill=okvermillion] (y3) at (-3.4, 6.8) {};
    \node[rotate=-63.4] at (-4.1, 8.2) {${\cdots}$};

    % Lower neighbours of t^*
    \draw[edge, okvermillion] (ts) to[bend right=25] (y3);
    \draw[edge, okvermillion] (ts) to[bend right=30] (y2);
    \draw[edge, okvermillion] (ts) to[bend right=35] (y1);

    \begin{scope}[on background layer]
        % Slices
        \fill[oktintskyblue] (0, 0) -- (-1.8, 1.8) -- (0.2, 1.8) -- (1, 1) -- cycle;
        \fill[oktintyellow] (-1.8, 1.8) -- (-3.6, 3.6) -- (3.6, 3.6) -- (1.8, 1.8) -- cycle;
        \fill[oktintgreen] (-3.6, 3.6) -- (-5.4, 5.4) -- (-1.7, 5.4) -- (-0.9, 4.6) -- (2, 4.6) -- (3, 3.6) -- cycle;
        \fill[oktintpurple] (-5.4, 5.4) -- (-7.2, 7.2) -- (-2.6, 7.2) -- (-1.8, 6.4) -- (6.4, 6.4) -- (4.6, 4.6) -- (3.8, 4.6) -- (3, 5.4) -- cycle;
    \end{scope}

    % Node labels
    \node[anchor=north] at (t0) {$d_{i_0} = t_0$};
    \node[anchor=south west] at (t1) {$t_1$};
    \node[anchor=south west] at (t2) {$t_2$};
    \node[anchor=south west] at (t3) {$t_3$};
    \node[anchor=south west] at (t4) {$t_4$};
    \node[anchor=south west] at (ts) {$t^*$};

    \node[anchor=south west] at (d1) {$d_{i_1}$};
    \node[anchor=south west] at (d2) {$d_{i_2}$};
    \node[anchor=south west] at (d3) {$d_{i_3}$};
    \node[anchor=south west] at (d4) {$d_{i_4}$};
    \node[anchor=south west] at (dstar) {$d_{i^*}$};

    % Slice labels
    \node[anchor=east] at (-1.1, 0.9) {$T_{i_0 + 1} \setminus T_{i_0}$};
    \node[anchor=east] at (-2.9, 2.7) {$T_{i_1 + 1} \setminus T_{i_1}$};
    \node[anchor=east] at (-4.7, 4.5) {$T_{i_2 + 1} \setminus T_{i_2}$};
    \node[anchor=east] at (-6.5, 6.3) {$T_{i_3 + 1} \setminus T_{i_3}$};
    \node[rotate=-45, anchor=north east] at (-8.3, 8.1) {${\cdots}$};
    \node[anchor=east] at (-9.2, 9) {$T_{i^*}$};

    % Well-order
    \begin{scope}[shift={(-10.5, -3.5)}]
        % Order line
        \node[vertex] (u0) at (0, 0) {};
        \node at (18, 0) {${\cdots}$};

        % d_{i_n}
        \node[vertex] (e1) at (4, 0) {};
        \node[vertex] (e2) at (8, 0) {};
        \node[vertex] (e3) at (12, 0) {};
        \node[vertex] (e4) at (16, 0) {};
        \node[vertex] (estar) at (19, 0) {};

        % Chain below t^*
        \node[vertex] (u1) at (5, 0) {};
        \node[vertex] (u2) at (9, 0) {};
        \node[vertex] (u3) at (13, 0) {};
        \node[vertex] (u4) at (17, 0) {};
        \node[vertex] (us) at (20, 0) {};
        \draw[edge] (u0) -- (u4);
        \draw[arrow] (estar) -- (21, 0);
        \node[vertex, fill=okvermillion] (z1) at (6, 0) {};
        \node[vertex, fill=okvermillion] (z2) at (13.8, 0) {};
        \node[vertex, fill=okvermillion] (z3) at (14.6, 0) {};

        % Lower neighbours of t^*
        \draw[edge, okvermillion] (us) to[bend right=20] (z3);
        \draw[edge, okvermillion] (us) to[bend right=25] (z2);
        \draw[edge, okvermillion] (us) to[bend right=30] (z1);

        \begin{scope}[on background layer]
            % Slices
            \draw[highlight, oktintskyblue] (u0.center) -- (3, 0);
            \draw[highlight, oktintyellow] (e1.center) -- (e2.center);
            \draw[highlight, oktintgreen] (e2.center) -- (11, 0);
            \draw[highlight, oktintpurple] (e3.center) -- (15, 0);
        \end{scope}

        % Node labels
        \node[anchor=north] at (u0) {$d_{i_0} = t_0$};
        \node[anchor=north] at (e1) {$d_{i_1}$};
        \node[anchor=north] at (e2) {$d_{i_2}$};
        \node[anchor=north] at (e3) {$d_{i_3}$};
        \node[anchor=north] at (e4) {$d_{i_4}$};
        \node[anchor=north] at (estar) {$d_{i^*}$};

        \node[anchor=north] at (u1) {$t_1$};
        \node[anchor=north] at (u2) {$t_2$};
        \node[anchor=north] at (u3) {$t_3$};
        \node[anchor=north] at (u4) {$t_4$};
        \node[anchor=north] at (us) {$t^*$};
        \node[anchor=west] at (21, 0) {$\kappa$};

        % Slice labels
        \node[anchor=south] at (1.5, -2) {$T_{i_0 + 1} \setminus T_{i_0}$};
        \node[anchor=south] at (6, -2) {$T_{i_1 + 1} \setminus T_{i_1}$};
        \node[anchor=south] at (9.5, -2) {$T_{i_2 + 1} \setminus T_{i_2}$};
        \node[anchor=south] at (13.5, -2) {$T_{i_3 + 1} \setminus T_{i_3}$};
        \node[anchor=south] at (17.5, -2) {${\cdots}$};
    \end{scope}
\end{tikzpicture}

%% file: figures/lollipop-decomposition.tex
\begin{tikzpicture}[scale=0.5]
    % The order tree T
    \draw[edge] (0, 0) -- (-7.5, 7.5);
    \draw[edge] (0, 0) -- (7.5, 7.5);

    % The minimal points of the slices
    \node[vertex, fill=okvermillion] (o) at (0, 0) {};
    \node[vertex, fill=okvermillion] (a) at (-1, 2.4) {};
    \node[vertex, fill=okvermillion] (b) at (1, 2.4) {};
    \node[vertex, fill=okvermillion] (c) at (-2.8, 4.4) {};
    \node[vertex, fill=okvermillion] (d) at (-0.8, 4.4) {};
    \node[vertex, fill=okvermillion] (e) at (-2.9, 5.9) {};
    \node[vertex, fill=okvermillion] (f) at (-0.4, 5.9) {};
    \node[vertex, fill=okvermillion] (x) at (3, 4.4) {};

    \begin{scope}[on background layer]
        % The boundaries of the slices
        \draw[edge] (-2, 2) -- (2, 2);
        \draw[edge] (-4, 4) -- (4, 4);
        \draw[edge] (-5.5, 5.5) -- (0, 5.5) -- (1.5, 4);
        \draw[edge] (-7, 7) -- (7, 7);

        % The components, in the colours of their slices
        \filldraw[hull, oktintskyblue] (o.center) -- (-1.2, 1.6) -- (1.2, 1.6) -- cycle;
        \filldraw[hull, oktintpurple] (a.center) -- (-3, 3.6) -- (-0.5, 3.6) -- cycle;
        \filldraw[hull, oktintpurple] (b.center) -- (0.5, 3.6) -- (3, 3.6) -- cycle;
        \filldraw[hull, oktintyellow] (c.center) -- (-3.8, 5.1) -- (-2, 5.1) -- cycle;
        \filldraw[hull, oktintyellow] (d.center) -- (-1.2, 5.1) -- (-0.2, 5.1) -- cycle;
        \filldraw[hull] (e.center) -- (-5, 6.6) -- (-1.8, 6.6) -- cycle;
        \filldraw[hull] (f.center) -- (-1, 6.6) -- (0.4, 6.6) -- cycle;
        \filldraw[hull] (x.center) -- (1.4, 6.6) -- (5.2, 6.6) -- cycle;
    \end{scope}

    \node[anchor=west] at (x) {$t$};
    \node[anchor=east] at (1.6, 5.5) {$W_t$};

    \draw[arrow] (7.8, 4) -- (9.3, 4);

    % The lollipops, with the components as heads
    \begin{scope}[shift={(17, 0)}]
        % The order tree T
        \draw[edge] (0, 0) -- (-7.5, 7.5);
        \draw[edge] (0, 0) -- (7.5, 7.5);

        % The minimal points of the slices
        \node[vertex, fill=okvermillion] (o) at (0, 0) {};
        \node[vertex, fill=okvermillion] (a) at (-1, 2.4) {};
        \node[vertex, fill=okvermillion] (b) at (1, 2.4) {};
        \node[vertex, fill=okvermillion] (c) at (-2.8, 4.4) {};
        \node[vertex, fill=okvermillion] (d) at (-0.8, 4.4) {};
        \node[vertex, fill=okvermillion] (e) at (-2.9, 5.9) {};
        \node[vertex, fill=okvermillion] (f) at (-0.4, 5.9) {};
        \node[vertex, fill=okvermillion] (x) at (3, 4.4) {};

        \begin{scope}[on background layer]
            % The heads, the components on the left
            \filldraw[hull, oktintskyblue] (o.center) -- (-1.2, 1.6) -- (1.2, 1.6) -- cycle;
            \filldraw[hull, oktintpurple] (a.center) -- (-3, 3.6) -- (-0.5, 3.6) -- cycle;
            \filldraw[hull, oktintpurple] (b.center) -- (0.5, 3.6) -- (3, 3.6) -- cycle;
            \filldraw[hull, oktintyellow] (c.center) -- (-3.8, 5.1) -- (-2, 5.1) -- cycle;
            \filldraw[hull, oktintyellow] (d.center) -- (-1.2, 5.1) -- (-0.2, 5.1) -- cycle;
            \filldraw[hull] (e.center) -- (-5, 6.6) -- (-1.8, 6.6) -- cycle;
            \filldraw[hull] (f.center) -- (-1, 6.6) -- (0.4, 6.6) -- cycle;
            \filldraw[hull] (x.center) -- (1.4, 6.6) -- (5.2, 6.6) -- cycle;

            % The sticks, bending at lower apexes, higher ones thinner
            \draw[hull, oktintpurple, line width=9pt] (o.center) -- (a.center);
            \draw[hull, oktintpurple, line width=9pt] (o.center) -- (b.center);
            \draw[hull, oktintyellow, line width=6pt] (o.center) -- (a.center) -- (c.center);
            \draw[hull, oktintyellow, line width=6pt] (o.center) -- (a.center) -- (d.center);
            \draw[hull, line width=3pt] (o.center) -- (a.center) -- (c.center) -- (e.center);
            \draw[hull, line width=3pt] (o.center) -- (a.center) -- (d.center) -- (f.center);
            \draw[hull, line width=3pt] (o.center) -- (b.center) -- (x.center);
        \end{scope}

        \node[anchor=west] at (x) {$t$};
        \node[anchor=east] at (1.6, 5.5) {$L_t$};
    \end{scope}
\end{tikzpicture}

%% file: figures/dominated-ray.tex
\begin{tikzpicture}[scale=0.85]
    % The ray R, ending below x
    \node[vertex] (r) at (0, 0) {};
    \draw[edge] (r) -- (0, 4.2);
    \node[vertex] (r1) at (0, 1) {};
    \node[vertex] (r2) at (0, 2) {};
    \node[vertex] (r3) at (0, 3) {};
    \node[rotate=90, fill=white] at (0, 4) {${\cdots}$};
    \node[vertex] (x) at (0, 4.5) {};

    % The further complete graphs
    \node[rotate=100] at (2.3, -0.2) {${\cdots}$};

    % The edges of x, dominating R
    \draw[edge, okvermillion] (x) to[bend right=30] (r3);
    \draw[edge, okvermillion] (x) to[bend right=35] (r2);
    \draw[edge, okvermillion] (x) to[bend right=40] (r1);
    \draw[edge, okvermillion] (x) to[bend right=45] (r);

    \begin{scope}[on background layer]
        % The nested parts of W_0 along R
        \draw[hull, line width=28pt] (r.center) -- (r3.center);
        \draw[hull, white, line width=22pt] (r.center) -- (r2.center);
        \draw[hull, line width=19pt] (r.center) -- (r2.center);
        \draw[hull, white, line width=13pt] (r.center) -- (r1.center);
        \draw[hull] (r.center) -- (r1.center);

        % The parts of W_0 holding complete graphs
        \filldraw[hull, white, line width=13pt] (r.center) -- (2.6, 1.6) -- (3, 0.6) -- cycle;
        \filldraw[hull] (r.center) -- (2.6, 1.6) -- (3, 0.6) -- cycle;
        \filldraw[hull, white, line width=13pt] (r.center) -- (1.3, 2.7) -- (2.1, 2.2) -- cycle;
        \filldraw[hull] (r.center) -- (1.3, 2.7) -- (2.1, 2.2) -- cycle;

        % The first vertex of R, shared by all parts of W_0
        \draw[hull, white, line width=13pt] (r.center) -- (r.center);
        \draw[hull] (r.center) -- (r.center);

        % The part {x} of W_1
        \draw[hull, oktintpurple] (x.center) -- (x.center);
    \end{scope}

    \node[anchor=west] at (x) {$x$};
    \node[anchor=west] at (0, 2.8) {$R$};
    \node at (1.4, 2) {$K_{\aleph_0}$};
    \node at (2.2, 0.9) {$K_{\aleph_0}$};
\end{tikzpicture}

%% file: figures/lollipop.tex
\begin{tikzpicture}[scale=0.9]
    % T
    \draw[edge] (0, 0) -- (-4.5, 4.5);
    \draw[edge] (0, 0) -- (4.5, 4.5);

    % Stick
    \node[vertex] (r) at (0, 0) {};
    \node[vertex] (c) at (0.5, 1) {};
    \node[vertex, fill=okvermillion] (x) at (1, 2) {};
    \draw[edge] (r) -- (c) -- (x);

    % Head
    \node[vertex] (h1) at (0.5, 3) {};
    \node[vertex] (h2) at (1.5, 3) {};
    \node[vertex] (hl) at (0, 4) {};
    \node[vertex] (hm) at (1, 4) {};
    \node[vertex] (hr) at (2, 4) {};
    \draw[edge] (x) -- (h1) -- (hl);
    \draw[edge] (h1) -- (hm);
    \draw[edge] (x) -- (h2) -- (hr);

    % L_x
    \begin{scope}[on background layer]
        \draw[hull] (r.center) -- (x.center);
        \filldraw[hull] (x.center) -- (hl.center) -- (hr.center) -- cycle;
    \end{scope}

    % Boundary of the head
    \draw[edge, densely dotted] ([shift={(180:6.2pt)}]x.center) -- ([shift={(206.6:5.6pt)}]x.center) arc[start angle=206.6, end angle=333.4, radius=5.6pt];

    % Labels
    \node[anchor=west] at (x) {$x$};
    \node[anchor=east] at (0.5, 1.5) {stick $\downcl{\mathring{x}}$};
    \node[anchor=west] at (2.1, 3.5) {head};
\end{tikzpicture}

%% file: figures/lollipop-decomposition2.tex
\begin{tikzpicture}[scale=0.65]
    % The order tree T
    \node[vertex, fill=okvermillion] (x0) at (0, 0) {};
    \node[vertex, fill=okvermillion] (x1) at (-3, 2) {};
    \node[vertex] (a1) at (-4, 3) {};
    \node[vertex] (a2) at (-2, 3) {};
    \node[vertex, fill=okvermillion] (x2) at (0, 2) {};
    \node[vertex] (b1) at (0, 3) {};
    \node[vertex, fill=okvermillion] (x3) at (3, 2) {};
    \node[vertex, fill=okvermillion] (x4) at (3, 4) {};
    \node[vertex] (c1) at (3, 5) {};

    \draw[edge] (x0) -- (x1);
    \draw[edge] (x1) -- (a1);
    \draw[edge] (x1) -- (a2);
    \draw[edge] (x0) -- (x2) -- (b1);
    \draw[edge] (x0) -- (x3) -- (x4) -- (c1);

    % Lollipops in the tints of their boxes
    \begin{scope}[on background layer]
        % The lollipop of x_0
        \filldraw[hull, oktintskyblue] (x0.center) -- (-1.5, 1) -- (1.5, 1) -- cycle;

        % The lollipops of x_3 and x_4
        \draw[hull, oktintyellow, line width=8pt] (x0.center) -- (x3.center);
        \filldraw[hull, oktintyellow] (x3.center) -- (2.5, 3) -- (3.5, 3) -- cycle;
        \draw[hull, oktintgreen, line width=4pt] (x0.center) -- (x3.center) -- (x4.center);
        \filldraw[hull, oktintgreen] (x4.center) -- (2.5, 5) -- (3.5, 5) -- cycle;

        % The lollipops of x_1 and x_2
        \draw[hull, oktintyellow, line width=4pt] (x0.center) -- (x1.center);
        \filldraw[hull, oktintyellow] (x1.center) -- (a1.center) -- (a2.center) -- cycle;
        \draw[hull, oktintyellow, line width=4pt] (x0.center) -- (x2.center);
        \filldraw[hull, oktintyellow] (x2.center) -- (-0.5, 3) -- (0.5, 3) -- cycle;
    \end{scope}

    \node[anchor=north] at (x0) {$x_0$};
    \node[anchor=east] at (x1) {$x_1$};
    \node[anchor=east] at (x2) {$x_2$};
    \node[anchor=west] at (x3) {$x_3$};
    \node[anchor=west] at (x4) {$x_4$};

    \draw[arrow] (5.5, 2) -- (7, 2);

    % The tree X with the lollipops as bags
    \begin{scope}[shift={(12, 0)}]
        \node[box, fill=oktintskyblue] (l0) at (0, 0) {$L_{x_0}$};
        \node[box, fill=oktintyellow] (l1) at (-3, 2) {$L_{x_1}$};
        \node[box, fill=oktintyellow] (l2) at (0, 2) {$L_{x_2}$};
        \node[box, fill=oktintyellow] (l3) at (3, 2) {$L_{x_3}$};
        \node[box, fill=oktintgreen] (l4) at (3, 4) {$L_{x_4}$};

        \draw[edge] (l0) -- (l1);
        \draw[edge] (l0) -- (l2);
        \draw[edge] (l0) -- (l3);
        \draw[edge] (l3) -- (l4);
    \end{scope}
\end{tikzpicture}

%% file: figures/closed.tex
\begin{tikzpicture}[scale=0.85]
    % A down-closed subtree S of T with a cofinality-omega branch B
    \node[vertex] (p0) at (0, 0) {};
    \node[vertex] (p1) at (0, 1) {};
    \node[vertex] (p2) at (0, 2) {};
    \node[vertex] (p3) at (-1, 1) {};
    \node[vertex] (p4) at (-1.5, 2) {};
    \node[vertex] (p5) at (-0.5, 2) {};
    \node[vertex] (p6) at (0.5, 2.5) {};
    % B ends in its ellipsis below the branching point, which is no vertex
    \draw[edge] (p0) -- (p1) -- (p2) -- (0, 3.2);
    \draw[edge] (p0) -- (p3);
    \draw[edge] (p3) -- (p4);
    \draw[edge] (p3) -- (p5);
    \draw[edge] (p2) -- (p6);

    % Two points of T sitting above B, both missing from S; the dotted lines show
    % only the order, as neither has a lower neighbour
    \node[vertex, fill=okvermillion] (t) at (-1, 4.5) {};
    \node[vertex] (u) at (1.5, 4.5) {};
    \node[vertex] (pabove) at (-1, 5.5) {};
    \draw[edge, dotted] (0, 3.5) -- (t);
    \draw[edge, dotted] (0, 3.5) -- (u);
    \draw[edge] (t) -- (pabove);

    \begin{scope}[on background layer]
        \node[region, fit={(p0) (p4) (p6) (0, 3.5)}] (sbox) {};
        \draw[highlight] (p0.center) -- (0, 3.5);
    \end{scope}
    \node[rotate=90, fill=oktintpurple, inner ysep=0pt] at (0, 3) {${\cdots}$};

    \node[anchor=east] at (sbox.west) {$X$};
    \node[anchor=west] at (0.1, 1) {$B$};
    \node[anchor=east] at (t) {$t$};

    % The same set, after one of the missing points has been added
    \begin{scope}[shift={(6.5, 0)}]
        \node[vertex] (r0) at (0, 0) {};
        \node[vertex] (r1) at (0, 1) {};
        \node[vertex] (r2) at (0, 2) {};
        \node[vertex] (r3) at (-1, 1) {};
        \node[vertex] (r4) at (-1.5, 2) {};
        \node[vertex] (r5) at (-0.5, 2) {};
        \node[vertex] (r6) at (0.5, 2.5) {};
        \draw[edge] (r0) -- (r1) -- (r2) -- (0, 3.2);
        \draw[edge] (r0) -- (r3);
        \draw[edge] (r3) -- (r4);
        \draw[edge] (r3) -- (r5);
        \draw[edge] (r2) -- (r6);

        \node[vertex, fill=okvermillion] (t2) at (-1, 4.5) {};
        \node[vertex] (u2) at (1.5, 4.5) {};
        \node[vertex] (above) at (-1, 5.5) {};
        \draw[edge, dotted] (0, 3.5) -- (t2);
        \draw[edge, dotted] (0, 3.5) -- (u2);
        \draw[edge] (t2) -- (above);

        \begin{scope}[on background layer]
            \node[region, fit={(r0) (r4) (r6) (t2)}] (sbox2) {};
            % The branch through B, which now ends at t
            \draw[highlight] (r0.center) -- (0, 3.5) -- (t2.center);
        \end{scope}
        \node[rotate=90, fill=oktintpurple, inner ysep=0pt] at (0, 3) {${\cdots}$};

        \node[anchor=east] at (sbox2.west) {$X \cup \Set{t}$};
        \node[anchor=west] at (0.1, 1) {$B \cup \Set{t}$};
        \node[anchor=east] at (t2) {$t$};
    \end{scope}
\end{tikzpicture}

%% file: figures/closure.tex
\begin{tikzpicture}[scale=0.85]
    % The down-closure T' of U, a subtree of T
    \node[vertex] (o) at (0, 0) {};
    \node[vertex] (o1) at (0, 0.8) {};
    \node[vertex] (m) at (0, 1.6) {};
    \node[vertex] (m1) at (1, 2.4) {};
    \node[vertex] (m2) at (0, 2.4) {};
    \node[vertex] (m3) at (1.5, 3.2) {};
    \node[vertex] (m4) at (0.5, 3.2) {};
    \draw[edge] (o) -- (o1) -- (m);
    \draw[edge] (m) -- (m1);
    \draw[edge] (m) -- (m2);
    \draw[edge] (m1) -- (m3);
    \draw[edge] (m1) -- (m4);

    % The branch B, of cofinality omega and with no last point
    \node[vertex] (x1) at (-1, 2.4) {};
    \node[vertex] (x2) at (-1, 3.2) {};
    \node[vertex] (x0) at (-0.5, 1.2) {};
    \draw[edge] (m) -- (x1) -- (x2);
    \draw[edge] (o1) -- (x0);
    % B ends in its ellipsis below the branching point, which is no vertex
    \draw[edge] (x2) -- (-1, 4.5);

    % The branch B', likewise
    \node[vertex] (y1) at (2, 1.6) {};
    \node[vertex] (y2) at (2, 2.4) {};
    \node[vertex] (y3) at (2, 3.2) {};
    \node[vertex] (y0) at (2.5, 3.2) {};
    \draw[edge] (o1) -- (y1) -- (y2) -- (y3);
    \draw[edge] (y2) -- (y0);
    \draw[edge] (y3) -- (2, 4.5);

    \begin{scope}[on background layer]
        \node[region, fit={(o) (-1.5, 1.6) (y0) (-1, 5.2) (2.5, 5.2)}] (tprime) {};
        \draw[highlight] (o.center) -- (o1.center) -- (m.center) -- (x1.center) -- (-1, 4.8);
        \draw[highlight] (o.center) -- (o1.center) -- (y1.center) -- (2, 4.8);
    \end{scope}
    \node[rotate=90, fill=oktintpurple, inner ysep=0pt] at (-1, 4.3) {${\cdots}$};
    \node[rotate=90, fill=oktintpurple, inner ysep=0pt] at (2, 4.3) {${\cdots}$};

    \node[anchor=east] at (-1.6, 0.8) {$T'$};
    \node[anchor=west] at (-0.9, 4) {$B$};
    \node[anchor=east] at (1.9, 4) {$B'$};

    % The points of T sitting minimally above each branch; one of each is chosen,
    % and it shares the colour of its branch, as branch and chosen top correspond
    % one to one; the dotted lines show only the order, as the tops have no lower
    % neighbour
    \node[vertex, fill=okvermillion] (tb) at (-1.5, 6) {};
    \node[vertex] (tb1) at (-0.5, 6) {};
    \node[vertex] (tc2) at (1, 6) {};
    \node[vertex] (tc1) at (2, 6) {};
    \node[vertex, fill=okvermillion] (tc) at (3, 6) {};
    \draw[edge, dotted] (-1, 4.8) -- (tb);
    \draw[edge, dotted] (-1, 4.8) -- (tb1);
    \draw[edge, dotted] (2, 4.8) -- (tc2);
    \draw[edge, dotted] (2, 4.8) -- (tc1);
    \draw[edge, dotted] (2, 4.8) -- (tc);
    \node[anchor=south] at (tb) {$t_B$};
    \node[anchor=south] at (tc) {$t_{B'}$};

    % The neighbours of each chosen top, cofinal in its own branch
    \draw[edge, okvermillion] (tb) to[bend right=10] (x2);
    \draw[edge, okvermillion] (tb) to[bend right=30] (x1);
    \draw[edge, okvermillion] (tb) to[bend right=70] (m);
    \draw[edge, okvermillion] (tc) to[bend left=10] (y3);
    \draw[edge, okvermillion] (tc) to[bend left=20] (y1);
    \draw[edge, okvermillion] (tc) to[bend left=50] (o);
\end{tikzpicture}

%% file: figures/attachment-omega.tex
\begin{tikzpicture}[scale=0.85]
    % The chain B, of cofinality omega and without a last element; it ends in its
    % ellipsis below the branching point, which is no vertex
    \node[vertex] (b0) at (0, 0) {};
    \draw[edge] (b0) -- (0, 4.7);
    \node[vertex] (xp) at (0, 1) {};
    \node[vertex] (b2) at (0, 2) {};
    \node[vertex] (b3) at (0, 3) {};
    \node[rotate=90, fill=oktintpurple, inner ysep=0pt] at (0, 4.5) {${\cdots}$};

    % A further part of the head, lying beside B rather than above it
    \node[vertex] (h1) at (1, 3.5) {};
    \node[vertex] (h2) at (1.5, 4.5) {};
    \draw[edge] (b3) -- (h1) -- (h2);

    % The two points of T above B: x outside the head, s inside it; the dotted
    % lines show only the order, as neither has a lower neighbour
    \node[vertex, fill=okpurple] (x) at (-2, 6) {};
    \node[vertex, fill=okvermillion] (sv) at (1, 6) {};
    \draw[edge, dotted] (0, 5) -- (x);
    \draw[edge, dotted] (0, 5) -- (sv);

    \begin{scope}[on background layer]
        % The lollipop \bar L_{x'}: stick below x' and a head grown around x',
        % containing s but not x
        \draw[hull] (b0.center) -- (xp.center);
        \filldraw[hull] (xp.center) -- (-1, 6.5) -- (3.5, 6.5) -- cycle;

        % The chain B, which is the stick of the child lollipop L_x
        \draw[highlight] (b0.center) -- (0, 5);
    \end{scope}

    \node[anchor=east] at (x) {$x$};
    \node[anchor=west] at (sv) {$s$};
    \node[anchor=west] at (xp) {$x'$};
    \node[anchor=west] at (0.1, 2.5) {$B = \downcl{\mathring{x}}$};
    \node[anchor=east] at (-0.7, 3.5) {$\bar L_{x'}$};
\end{tikzpicture}

%% file: figures/attachment.tex
\begin{tikzpicture}[scale=0.85]
    % The chain below x, running through the stick and the head of L_{x'}
    \node[vertex] (b0) at (0, 0) {};
    \node[vertex] (b1) at (0, 1) {};
    \node[vertex] (xp) at (0, 2) {};
    \node[vertex] (b3) at (0, 3) {};
    \node[vertex] (b4) at (0, 4) {};
    \node[vertex] (x) at (0, 5) {};
    \node[vertex] (h1) at (-1, 4) {};
    \node[vertex] (h2) at (-1, 6) {};
    \node[vertex] (h3) at (1, 6) {};
    \node[vertex] (h4) at (1.5, 6.5) {};
    \draw[edge] (b0) -- (b1) -- (xp) -- (b3) -- (b4) -- (x);
    \draw[edge] (b3) -- (h1);
    \draw[edge] (x) -- (h2);
    \draw[edge] (x) -- (h3) -- (h4);

    \begin{scope}[on background layer]
        % The parent lollipop: stick below x' and a head grown around x' and the
        % part of the chain above it
        \draw[hull] (b0.center) -- (xp.center);
        \filldraw[hull] (xp.center) -- (-1, 4) -- (1, 4) -- cycle;

        % The child lollipop, whose stick B runs up through the whole of L_{x'}
        % and is therefore drawn narrower, on top of it
        \draw[highlight] (b0.center) -- (b4.center);
        \filldraw[hull, oktintpurple] (x.center) -- (-1.5, 6.5) -- (1.5, 6.5) -- cycle;
    \end{scope}

    \node[anchor=west] at (xp) {$x'$};
    \node[anchor=north west] at (x) {$x$};
    \node[anchor=east] at (-0.7, 2.5) {$L_{x'}$};
    \node[anchor=east] at (-1, 5.5) {$L_x$};
    \node[anchor=west] at (0.2, 1) {$B = \downcl{\mathring{x}}$};

    \draw[arrow] (3, 3) -- (4.5, 3);

    % The two decomposition trees, joined by the single new edge p_x r_x
    \begin{scope}[shift={(8.5, 0)}]
        \node[vertex] (q1) at (-2, 0) {};
        \node[vertex] (q2) at (-1, 1) {};
        \node[vertex] (q3) at (-2, 2) {};
        \node[vertex, fill=okvermillion] (px) at (0, 2) {};
        \draw[edge] (q1) -- (q2) -- (px);
        \draw[edge] (q2) -- (q3);

        \node[vertex, fill=okvermillion] (rx) at (0, 4) {};
        \node[vertex] (q4) at (-1, 5) {};
        \node[vertex] (q5) at (1, 5) {};
        \node[vertex] (q6) at (1, 6) {};
        \draw[edge] (rx) -- (q4);
        \draw[edge] (rx) -- (q5) -- (q6);

        % The one new edge, joining the child's decomposition to the parent's
        \draw[edge, okvermillion] (px) -- (rx);

        \begin{scope}[on background layer]
            % Each decomposition takes the tint of its lollipop, as the two
            % correspond one to one
            \node[region, fill=oktintgreen, fit={(q1) (q2) (q3) (px)}] (qparent) {};
            \node[region, fill=oktintpurple, fit={(rx) (q4) (q5) (q6)}] (qchild) {};
        \end{scope}

        \node[anchor=west] at (px) {$p_x$};
        \node[anchor=north west] at (rx) {$r_x$};
        \node[anchor=east] at (qparent.west) {$Q_{x'}$};
        \node[anchor=east] at (qchild.west) {$Q_x$};
    \end{scope}
\end{tikzpicture}

%% file: figures/slice-lollipops.tex
\begin{tikzpicture}[scale=0.9]
    % Two consecutive slice boundaries in the order tree T
    \draw[edge] (0, 0) -- (-5.5, 5.5);
    \draw[edge] (0, 0) -- (5.5, 5.5);
    \draw[edge] (-3, 3) -- (3, 3);
    \draw[edge] (-5, 5) -- (5, 5);

    % The chain below the leftmost minimal point, and the minimal points themselves,
    % each one margin above the lower boundary
    \node[vertex] (r) at (0, 0) {};
    \node[vertex] (c) at (-1.2, 1.6) {};
    \node[vertex] (x) at (-2.4, 3.2) {};
    \node[vertex] (x2) at (0, 3.2) {};
    \node[vertex] (x3) at (2.4, 3.2) {};
    \draw[edge] (r) -- (c) -- (x);

    \begin{scope}[on background layer]
        % The ``components'' of the slice: above each minimal point a head grown
        % around it, reaching up to one margin below the upper boundary
        \filldraw[hull] (x.center) -- (-3.2, 4.8) -- (-1.6, 4.8) -- cycle;
        \filldraw[hull] (x2.center) -- (-0.8, 4.8) -- (0.8, 4.8) -- cycle;
        \filldraw[hull] (x3.center) -- (1.6, 4.8) -- (3.2, 4.8) -- cycle;

        % The stick of the leftmost of them, in the colour of its head
        \draw[hull] (r.center) -- (x.center);
    \end{scope}

    \node[anchor=west] at (x) {$x$};
    \node[anchor=west] at (-1.8, 3.9) {$W_x$};
    \node[anchor=west] at (-0.9, 1.6) {$\downcl{\mathring{x}}$};
    \node[anchor=east] at (-3.2, 3) {$T_{i_x}$};
    \node[anchor=east] at (-4.2, 4) {$T_{i_x + 1} \setminus T_{i_x}$};
\end{tikzpicture}

%% file: figures/closed-union.tex
\begin{tikzpicture}[scale=0.9]
    % The order tree T, with the nested down-closed sets S_{i_n} inside it
    \draw[edge] (0, 0) -- (-5.5, 5.5);
    \draw[edge] (0, 0) -- (5.5, 5.5);
    \draw[edge] (-1.2, 1.2) -- (1.2, 1.2);
    \draw[edge] (-2.4, 2.4) -- (2.4, 2.4);
    \draw[edge] (-3.6, 3.6) -- (3.6, 3.6);
    \draw[edge] (-5, 5) -- (5, 5);

    \node[anchor=east] at (-1.4, 1.2) {$S_{i_0}$};
    \node[anchor=east] at (-2.6, 2.4) {$S_{i_1}$};
    \node[anchor=east] at (-3.8, 3.6) {$S_{i_2}$};
    \node[anchor=east] at (-5.2, 5) {$S_i$};

    % The cofinality-omega branch, each of whose points is caught earlier;
    % the ellipsis closes off the chain, so nothing sticks out above it
    \node[vertex] (t0) at (0.5, 1) {};
    \node[vertex] (t1) at (1.1, 2.2) {};
    \node[vertex] (t2) at (1.7, 3.4) {};
    \draw[edge] (0, 0) -- (t0) -- (t1) -- (t2) -- (2.2, 4.4);
    \node[rotate=63.4, fill=oktintpurple, inner ysep=0pt] at (2.1, 4.2) {${\cdots}$};

    \begin{scope}[on background layer]
        \draw[highlight] (0, 0) -- (2.3, 4.6);
    \end{scope}

    \node[anchor=east] at (t0) {$t_0$};
    \node[anchor=east] at (t1) {$t_1$};
    \node[anchor=east] at (t2) {$t_2$};
    \node[anchor=west] at (2.2, 4.2) {$B$};
\end{tikzpicture}

%% file: figures/singular-recursion.tex
\begin{tikzpicture}[scale=0.9]
    % One column for every i and one row for every j
    \node[box] (s00) at (0, 0) {$S_{0, 0}$};
    \node[box] (s10) at (3, 0) {$S_{1, 0}$};
    \node[box] (si0) at (6, 0) {$S_{i, 0}$};

    \node[box] (s01) at (0, 2) {$S_{0, 1}$};
    \node[box] (s11) at (3, 2) {$S_{1, 1}$};
    \node[box] (si1) at (6, 2) {$S_{i, 1}$};

    \node[box] (s0j) at (0, 4) {$S_{0, j}$};
    \node[box] (s1j) at (3, 4) {$S_{1, j}$};
    \node[box] (sij) at (6, 4) {$S_{i, j}$};

    % Everything chosen earlier is contained in the next set
    \draw[arrow] (s00) -- (s10);
    \draw[arrow] (s10) -- (si0);
    \node[fill=white] at (4.4, 0) {${\cdots}$};
    \node at (7, 0) {${\cdots}$};
    \draw[arrow] (s01) -- (s11);
    \draw[arrow] (s11) -- (si1);
    \node[fill=white] at (4.4, 2) {${\cdots}$};
    \node at (7, 2) {${\cdots}$};
    \draw[arrow] (s0j) -- (s1j);
    \draw[arrow] (s1j) -- (sij);
    \node[fill=white] at (4.4, 4) {${\cdots}$};
    \node at (7, 4) {${\cdots}$};

    \node[rotate=45] at (4.4, 2.9) {${\cdots}$};

    \draw[arrow] (s00) -- (s01);
    \draw[arrow] (s01) -- (s0j);
    \node[rotate=90, fill=white] at (0, 2.9) {${\cdots}$};
    \node[rotate=90] at (0, 4.9) {${\cdots}$};
    \draw[arrow] (s10) -- (s11);
    \draw[arrow] (s11) -- (s1j);
    \node[rotate=90, fill=white] at (3, 2.9) {${\cdots}$};
    \node[rotate=90] at (3, 4.9) {${\cdots}$};
    \draw[arrow] (si0) -- (si1);
    \draw[arrow] (si1) -- (sij);
    \node[rotate=90, fill=white] at (6, 2.9) {${\cdots}$};
    \node[rotate=90] at (6, 4.9) {${\cdots}$};

    % The later columns hand their first kappa_i elements back
    \draw[arrow, okvermillion] (s10) -- (s01);
    \draw[arrow, okvermillion] (si0) -- (s11);
    \draw[arrow, okvermillion] (si0) -- (s01);

    % Bottom labels
    \node[anchor=north] at (0, -0.5) {$\kappa_0$};
    \node[anchor=north] at (3, -0.5) {$\kappa_1$};
    \node[anchor=north] at (6, -0.5) {$\kappa_i$};

    % The two axes
    \node[anchor=north] at (3, -1.5) {$i < \cf(\kappa)$, sets of size $\kappa_i$};
    \node[rotate=90, anchor=south] at (-1.5, 2) {$j < \omega_1$};
\end{tikzpicture}

%% file: reference.bib
@article{halin1966graphen,
  title={Graphen ohne unendliche {W}ege},
  author={Halin, Rudolf},
  journal={Mathematische Nachrichten},
  volume={31},
  number={1-2},
  pages={111--123},
  year={1966},
  publisher={Wiley Online Library}
}

@article{seymour1993excluding,
  title={Excluding infinite trees},
  author={Seymour, Paul D. and Thomas, Robin},
  journal={Transactions of the American Mathematical Society},
  volume={335},
  number={2},
  pages={597--630},
  year={1993}
}

@inproceedings{halin1967unterteilungen,
  title={Unterteilungen vollst{\"a}ndiger {G}raphen in {G}raphen mit unendlicher chromatischer {Z}ahl},
  author={Halin, Rudolf},
  booktitle={Abhandlungen aus dem Mathematischen Seminar der Universit{\"a}t Hamburg},
  volume={31},
  number={3},
  pages={156--165},
  year={1967},
  organization={Springer}
}

@article{pitz2021obstruction,
  title={A new obstruction for normal spanning trees},
  author={Pitz, Max},
  journal={Bulletin of the London Mathematical Society},
  volume={53},
  number={4},
  pages={1220--1227},
  year={2021},
  doi={10.1112/blms.12495}
}

@book{jech2003settheory,
  author    = {Jech, Thomas},
  title     = {Set Theory},
  series    = {Springer Monographs in Mathematics},
  edition   = {The third millennium edition, revised and expanded},
  publisher = {Springer},
  address   = {Berlin},
  year      = {2003}
}

@article{albrechtsen2024linked,
  title={Linked tree-decompositions into finite parts},
  author={Albrechtsen, Sandra and Jacobs, Raphael W. and Knappe, Paul and Pitz, Max},
  journal={arXiv preprint arXiv:2405.06753},
  year={2024}
}

@article{jung1969wurzelbaume,
  title={Wurzelb{\"a}ume und unendliche {W}ege in {G}raphen},
  author={Jung, Heinz A.},
  journal={Mathematische Nachrichten},
  volume={41},
  number={1-3},
  pages={1--22},
  year={1969},
  publisher={Wiley Online Library}
}

@article{pitz2021proof,
  title={{Proof of Halin’s normal spanning tree conjecture}},
  author={Pitz, Max},
  journal={Israel Journal of Mathematics},
  volume={246},
  number={1},
  pages={353--370},
  year={2021},
  publisher={Springer}
}

@article{bowler2015colouring,
  title={The colouring number of infinite graphs},
  author={Bowler, N. and Carmesin, J. and Komj{\'a}th, P. and Reiher, Chr.},
  journal={Combinatorica},
   volume={39},
  pages={1225--1235},
  year={2019},
}

@article{krizthomas1990,
  title = {Clique-sums,  tree-decompositions and compactness},
  volume = {81},
  ISSN = {0012-365X},
  url = {http://dx.doi.org/10.1016/0012-365X(90)90150-G},
  DOI = {10.1016/0012-365x(90)90150-g},
  number = {2},
  journal = {Discrete Mathematics},
  publisher = {Elsevier BV},
  author = {Kříž,  Igor and Thomas,  Robin},
  year = {1990},
  month = apr,
  pages = {177–185}
}

@article{brochetdiestel1994normaltreeorders,
    author = {J.-M. Brochet and R. Diestel},
    title = {{N}ormal tree orders for infinite graphs},
    journal = {Transactions of the American Mathematical Society},
    year = {1994},
    volume = {345},
    pages = {871-895},
}

@article{pitz2024applications,
  title={Applications of order trees in infinite graphs},
  author = {M. Pitz}, 
  journal={Order},
  volume={41},
  number={1},
  pages={65--81},
  year={2024},
  publisher={Springer}
}

@book{diestel2025book,
  title = {Graph Theory},
  ISBN = {9783662701072},
  ISSN = {2197-5612},
  url = {http://dx.doi.org/10.1007/978-3-662-70107-2},
  DOI = {10.1007/978-3-662-70107-2},
  series = {Graduate Texts in Mathematics},
  publisher = {Springer Berlin Heidelberg},
  author = {Diestel,  Reinhard},
  year = {2025}
}

@book{pitzbook,
  author    = {Pitz, Max},
  title     = {Infinite Graphs},
  series    = {Graduate Texts in Mathematics},
  publisher = {Springer},
  note      = {To appear},
}

@unpublished{BLPSsingular,
  author = {Bowler, Nathan and Lorenz, Nicola and Pitz, Max and Stegemann, Jacob},
  title  = {A duality theorem for infinite tree-width at singular cardinals of countable cofinality},
  note   = {In preparation},
  year   = {2026},
}
